\documentclass[a4paper,11pt]{article}
\usepackage[a4paper,margin=28mm]{geometry}

\usepackage{lmodern,amssymb,amsmath,amsthm,booktabs,microtype}
\usepackage[hidelinks,hyperfootnotes=false,pdfauthor={Liming Tang and Xiaomin Tang},pdftitle={Loewy series of a family of restricted Kac modules for the special odd Hamiltonian Lie superalgebra}]{hyperref}
\newtheorem{theorem}{Theorem}[section]
\newtheorem{lemma}[theorem]{Lemma}
\newtheorem{proposition}[theorem]{Proposition}
\newtheorem{corollary}[theorem]{Corollary}
\newtheorem*{latticecor}{Corollary}
\theoremstyle{definition}
\newtheorem{example}[theorem]{Example}
\newcommand{\F}{\mathbb F}
\newcommand{\g}{\mathfrak g}
\newcommand{\h}{\mathfrak h}
\newcommand{\pp}{\mathfrak p}
\newcommand{\Z}{\mathbb Z}
\newcommand{\ad}{\operatorname{ad}}
\newcommand{\rad}{\operatorname{rad}}
\newcommand{\soc}{\operatorname{soc}}
\newcommand{\im}{\operatorname{im}}
\newcommand{\Span}{\operatorname{span}}
\newcommand{\Hom}{\operatorname{Hom}}
\newcommand{\End}{\operatorname{End}}
\newcommand{\Ext}{\operatorname{Ext}}
\newcommand{\diver}{\operatorname{div}}
\newcommand{\tr}{\operatorname{tr}}
\newcommand{\Der}{\operatorname{Der}}
\newcommand{\SHO}{\operatorname{SHO}}
\newcommand{\LL}{\operatorname{LL}}

\newcommand{\xx}[1]{\partial_{x_{#1}}}
\newcommand{\dd}[1]{\partial_{\xi_{#1}}}
\newcommand{\eps}{\varepsilon}
\newcommand{\ubar}[1]{\underline{#1}}

\newcommand{\sll}{\mathfrak{sl}}
\newcommand{\calH}{\mathcal H}
\newcommand{\calP}{\mathcal P}
\newcommand{\calT}{\mathcal T}
\newcommand{\calQ}{\mathcal Q}
\allowdisplaybreaks[2]
\newcommand{\bb}{\overline B}
\newcommand{\bp}{\overline P}
\newcommand{\dif}{\mathrm d}
\newcommand{\Lie}{\mathcal L}
\newcommand{\HH}{\mathsf H}
\newcommand{\FF}{\mathsf F}
\newcommand{\LLL}{\mathsf P}
\newcommand{\cD}{\mathcal D}
\newcommand{\cE}{\mathcal E}
\newcommand{\cR}{\mathcal R}
\newcommand{\cZ}{\mathcal Z}
\newcommand{\wh}[1]{\widehat u_{#1}}
\newcommand{\one}{\mathbf 1}
\newcommand{\rk}{\operatorname{rank}}
\numberwithin{equation}{section}
\AtBeginDocument{\lefthyphenmin=3\relax\righthyphenmin=3\relax}

\usepackage{titlesec}
\titleformat{\section}{\normalfont\bfseries\large}{\thesection.}{.65em}{}
\titleformat{\subsection}{\normalfont\itshape}{\thesubsection.}{.55em}{}
\titlespacing*{\section}{0pt}{2.1ex plus .5ex minus .2ex}{1.1ex}
\titlespacing*{\subsection}{0pt}{1.7ex plus .4ex minus .3ex}{.7ex}
\begin{document}
\pagestyle{plain}
\begin{center}
{\large\bfseries Loewy series of a family of restricted Kac modules for the special odd Hamiltonian Lie superalgebra\par}
\vspace{12pt}
{\normalsize Liming Tang$^{a}$\qquad Xiaomin Tang$^{b,*}$\par}
\vspace{5pt}
{\footnotesize\itshape
$^a$School of Mathematical Sciences, Harbin Normal University, Harbin, China\par
$^b$School of Mathematics and Statistics, Heilongjiang University, Harbin, China\par}
\end{center}
\begingroup
\renewcommand{\thefootnote}{}
\footnotetext{\hspace{-1em}$^*$Corresponding author.\enspace
\href{mailto:limingtang@hrbnu.edu.cn}{\texttt{limingtang@hrbnu.edu.cn}} (L.~Tang), 
\href{mailto:tangxm@hlju.edu.cn}{\texttt{tangxm@hlju.edu.cn}} (X.~Tang).}
\endgroup
\vspace{4pt}\hrule\vspace{7pt}
\noindent\textbf{Abstract}\par\nobreak\smallskip
\noindent Let $\g=\SHO(n,n;\mathbf 1)$ over an algebraically closed field of
characteristic $p>3$, with $n\ge3$. We determine the radical and socle
series of the restricted Kac modules $K(-r\eps_1)$ for $0\le r<p$,
including the parities, dimensions and multiplicities of their simple
constituents. The two series agree in reverse order except when $r=2$
and $n\ge4$, or $r=p-1$ and $n=p$. We describe the submodule lattices
by subspace parameters, compute sums and intersections, and decide
when the lattice is distributive. The construction
uses functions, vector fields and quotients of differential forms.
We also compute the first extensions of the simple heads by the
trivial module. For consecutive heads in the range $n\le r\le p-2$
we give a recursion on integral weight spaces and construct a second
independent even extension in rank three.
\par\medskip\noindent{\itshape Keywords}\quad Modular Lie superalgebra, special odd Hamiltonian Lie superalgebra, restricted Kac module, Loewy series, submodule lattice, first extension.
\par\smallskip\noindent{\itshape 2020 Mathematics Subject Classification}\quad 17B50, 17B10, 17B66.
\par\vspace{8pt}\hrule\vspace{8pt}
\setcounter{tocdepth}{2}
\begingroup
\makeatletter
\small
\setlength{\baselineskip}{11.45pt}
\renewcommand*\l@section[2]{%
  \addvspace{2pt}\begingroup\bfseries
  \@dottedtocline{1}{0pt}{1.65em}{#1}{#2}\endgroup\nobreak}

\renewcommand*\l@subsection[2]{%
  \@dottedtocline{2}{1.65em}{2.4em}{#1}{#2}}
\noindent{\large\bfseries\contentsname}\par\nobreak\vspace{4pt}
\@starttoc{toc}
\makeatother
\endgroup
\par\vspace{1em}

\clearpage
\section{Introduction}

Let $\F$ be an algebraically closed field of characteristic $p>3$.
Liu and Zhang \cite{LZ} studied finite-dimensional odd Hamiltonian
Lie superalgebras over $\F$. Liu and He \cite{LH} constructed the
special odd Hamiltonian Lie superalgebras and proved the simplicity
of the second derived algebra. For each of the three special odd
Hamiltonian series, Tang and Liu \cite{TLaut} embedded its
automorphism group into the automorphism group of the underlying
superalgebra. They subsequently proved that the simple special
odd Hamiltonian Lie superalgebra can be generated by one element
\cite{TLgen}.

We consider the simple algebra $\g=\SHO(n,n;\mathbf1)$ of height
one, where $n\ge3$, with the principal grading of \cite{LW}.
The grading determines the subalgebra from which we induce.
For the related Cartan types $W$ and $S$, Yang, Tang and Chen
\cite{YTC} proved that every grading by an abelian group without
$p$-torsion is isomorphic to a standard grading.
Here we keep the grading of $\g$ fixed and allow all submodules
of the induced supermodule, including those which need not be
homogeneous for the principal grading.

Induction from the nonnegative subalgebra relates the structure
of a Kac module to the character of its simple quotient. For the
Witt and special series, see the work of Shu and Zhang \cite{SZ},
Yao and Shu \cite{YSW} and Shu and Yao \cite{SY}. Duan \cite{Duan}
determined the composition factors of Kac modules for the special
Lie superalgebra at character height one. In the Hamiltonian
series, Yao and Shu \cite{YSH} studied restricted representations.
For $H(2,1;\mathbf t)$, Zhang and Chen \cite{ZC} proved simplicity
of the generalized reduced Kac modules at character height zero.
Yao \cite{Yao} classified the simple modules of the Zassenhaus
superalgebras at character height one. For a simple subalgebra of
the Zassenhaus superalgebra, Yao and Zhou \cite{YZ} treated heights
at most one and gave a simplicity criterion for generalized
restricted Kac modules.

For the odd Hamiltonian series, Yuan and Liu \cite{YL} studied
restricted Kac modules, and Liu, Yuan and Wang \cite{LYW} obtained
character formulas for simple modules. Liu, Wang and Yuan \cite{LWY}
determined the composition factors for the contact series of odd
type. Wang, Yuan and Liu \cite{WYL} determined the socles and
characterized simplicity for the special contact series of odd type.
For the special odd Hamiltonian series, Yuan, Liu and Wang
\cite{YLW} characterized irreducibility in terms of typical weights
and obtained partial information on the composition factors.

For a reducible Kac module, the multiplicity of a simple constituent
does not specify the layers in which it occurs. To determine those
layers one must decide which simple submodules of a quotient lift
to submodules of the original module. This question is closely
related to rigidity. For type~I Lie superalgebras in characteristic
zero, Su and Zhang \cite{SuZ} proved that the generalized Jantzen
filtration of a Kac module is its unique Loewy filtration.
In prime characteristic, Li, Shu and Yao \cite{LSY} obtained
Loewy length formulas for baby Verma modules of reductive Lie
algebras at $p$-characters of standard Levi form under the Vogan
conjecture. For $\g$ we approach the lifting question by comparing
the two filtrations inside explicit modules of functions, vector
fields and differential forms.

For the Witt algebra $W(1,1)$, Boe, Nakano and Wiesner
\cite{BNW} computed first extensions between simple modules.
In the super setting Wang and Liu \cite{WLcoh} used weight
decompositions to determine the first cohomology of
$\mathfrak{sl}(2,1)$ with coefficients in reduced Kac modules
and simple modules. For consecutive heads in our family one
must also determine which cocycles remain nontrivial after
passing from forms to the image of the differential.

We study the family of highest weights $-r\eps_1$ for $0\le r<p$.
Our aim is to recover the submodules and their inclusions from the
radical and socle series. In particular, a repeated constituent
can give a family of intermediate submodules, so it is necessary
to retain the maps between layers as well as the multiplicities.

We first consider the actions of $\g$ on functions and vector
fields. The invariant pairings on these modules allow us to pass
from submodules to quotients. To treat the other weights we use
multiplication by the odd symplectic form together with the de Rham
differential. The relation of these two operators to the odd
Laplacian was studied in odd symplectic geometry by
\v{S}evera \cite{Sev} and Khudaverdian and Voronov \cite{KV}.
In prime characteristic one must also take account of the truncation
of the coefficient algebra and of the $p$-th powers of even
differentials. We compute the images and kernels of the differential
on the resulting quotients. For two-forms we determine how the
submodule of exact forms lies in the kernel by constructing a map
to the adjoint module in rank three.

We then turn to first extensions. For the trivial target we
compare the classes arising from the second radical layer with
those detected by restriction to the inducing subalgebra. For
consecutive heads we separate the equations for a cocycle by
principal degree and integral weight. In rank three we also
examine how an extension on the constant forms lifts to the
differential images.

\section{Preliminaries}\label{sind}

Throughout the paper $u$ denotes the restricted enveloping
superalgebra and the $p$-character is zero. All modules are
finite-dimensional supermodules and all submodules are
$\Z_2$-graded. We impose no compatibility with an auxiliary
$\Z$-grading. Morphisms are even. An underline on $\Hom$ or $\Ext$
includes both parities. For homogeneous elements we use
\[
 X(\Pi v)=(-1)^{|X|}\Pi(Xv),\qquad
 (X\phi)(v)=-(-1)^{|X||\phi|}\phi(Xv).
\]
All dimensions are total dimensions unless otherwise indicated.
Put $[n]=\{1,\ldots,n\}$ and let $[P]$ denote the indicator of a
condition $P$. Write $d=(2p)^n$ and $b=(d-2^n)/2$.

For a module $D$, let $\rad D$ be the intersection of its maximal
submodules and $\soc D$ the sum of its simple submodules. Starting
with $\rad^0 D=D$ and $\soc^0D=0$, put
\[
 \rad^{i+1}D=\rad(\rad^i D),\qquad
 \soc^{i+1}D/\soc^iD=\soc(D/\soc^iD).
\]
The Loewy length $\LL(D)$ is the least $a$ with $\rad^aD=0$.
We call $D$ rigid if $\rad^jD=\soc^{a-j}D$ for $0\le j\le a$.
We list radical layers from the head down and socle layers from
the socle up.
\subsection{The special odd Hamiltonian Lie superalgebra}
Write $V$ for the space of constant vector fields. Put
\[
 A=\F[x_1,\ldots,x_n]/(x_1^p,\ldots,x_n^p)\otimes
       \Lambda(\xi_1,\ldots,\xi_n),\qquad W=\Der_{\F} A .
\]
The $x_i$ are even and the $\xi_i$ odd. All odd derivatives are left
derivatives. Ordinary powers at height one are identified with divided
powers by $x_i^{(r)}=x_i^r/r!$ for $0\le r<p$. Give each variable
degree one and each partial derivative degree $-1$. Set
\begin{align*}
 \Delta_i&=\xx i\dd i,\qquad \Delta=\sum_i\Delta_i,\\
 D(f)&=\sum_i\big((\xx i f)\dd i+(-1)^{|f|}(\dd i f)\xx i\big),\\
 \diver\left(\sum_i (a_i\xx i+b_i\dd i)\right)
 &=\sum_i\big(\xx i a_i+(-1)^{|b_i|}\dd i b_i\big).
\end{align*}
The parity of $D(f)$ is $|f|+1$ and its principal degree is
$\deg f-2$. For homogeneous $f,h$, applying the left product rule
first to $\dd i(fh)$ and then to $\xx i$ gives the cross terms
\[
 \sum_i\big((\dd i f)(\xx i h)+(-1)^{|f|}(\xx i f)(\dd i h)\big)
 =(-1)^{|f|}D(f)h.
\]
The two coefficients in the divergence of $D(f)$ both contribute
$(-1)^{|f|}\Delta_i f$ for the $i$-th pair. Evaluating the bracket
on $\xi_i$ and $x_i$ gives $\xx i(D(f)h)$ and
$(-1)^{|f|+|h|+1}\dd i(D(f)h)$, respectively. Hence
\begin{align}
 [D(f),D(h)]&=D(D(f)h),&\diver D(f)&=2(-1)^{|f|}\Delta f,\label{ham}\\
 \Delta(fh)&=(\Delta f)h+(-1)^{|f|}f\Delta h+(-1)^{|f|}D(f)h.
 \label{bv}
\end{align}
We have $\Delta^2=0$, $\ker D=\F1$ and $[\Delta,D(f)]=0$
in the super sense whenever $\Delta f\in\F$. Indeed, applying
$\Delta$ to \eqref{bv} and using $\Delta^2=0$ yields
$[\Delta,D(f)]=D(\Delta f)$.

Let $m=np$, $t=\prod_i x_i^{p-1}\,\xi_1\cdots\xi_n$, and let
$\int a$ denote the coefficient of $t$ in $a$. Set
\begin{equation}\label{spaces}
 M=\ker\int,\quad B=\Delta A,\quad Z=\ker\Delta,\quad
 C=\Delta M,\quad E=\Delta^{-1}(\F1).
\end{equation}
The pairings $\int ab$ between complementary monomials are perfect.
A coordinate derivative cannot produce $t$. Thus, for a coordinate
derivative $c$ and homogeneous $a$, the equality $\int c(ab)=0$ gives
\[
 \int (ca)b=-(-1)^{|c||a|}\int a(cb).
\]
Applying this identity to the coefficients of $Y$ and then to the
two derivatives in each $\Delta_i$ yields
\begin{equation}\label{parts}
 \int Y(a)=-\int (\diver Y)a,\qquad
 \int (\Delta a)b=(-1)^{|a|}\int a\Delta b .
\end{equation}

\begin{lemma}\label{derived}
For $S=D(Z)$ one has $[S,S]=D(B)$ and $\g=S^{(2)}=D(C)$.
The translations belong to $\g$ and $\dim\g=(d-2^n)/2-2$.
\end{lemma}
\begin{proof}
For homogeneous $f,h\in Z$, the product identity \eqref{bv}
reduces to $D(f)h=(-1)^{|f|}\Delta(fh)$. Thus
\[
 [S,S]\subseteq D(B),\qquad
 D\Delta(x^\alpha\xi_I)=[D(x^\alpha),D(\xi_I)]\in[S,S],
\]
where $\xi_I$ denotes the product in increasing order.
The two factors $x^\alpha$ and $\xi_I$ are both in $Z$, and their
products span $A$. This proves the first equality. For the second,
\eqref{parts} gives $\int(\Delta a)(\Delta b)=(-1)^{|a|}\int a\Delta^2 b=0$.
Hence $B B\subseteq M$, and the same product identity gives
$[D(B),D(B)]\subseteq D\Delta M$.

For $j\ne i$,
\[
 x_i=\Delta(x_i^2\xi_i/2),\quad
 \xi_i=\Delta(x_j\xi_j\xi_i),\quad
 M=\sum_\partial\partial A .
\]
Indeed, for $w=x^\alpha\xi_I\ne t$,
\[
 w=\begin{cases}
 \xx i(x_i w/(\alpha_i+1)) & \alpha_i<p-1,\\
 \dd j(\xi_jw)&j\notin I .
 \end{cases}
\]
The displayed primitives of $x_i$ and $\xi_i$ belong to $M$.
Thus $V\subseteq D(C)\subseteq D(B)$. For each coordinate derivative
$\partial$ we have
$[\partial,D(\Delta a)]=D(\partial\Delta a)
=(-1)^{|\partial|}D\Delta(\partial a)$ by \eqref{ham}.
Summing over $\partial$ proves the reverse inclusion,
\[
 V\subseteq D(C),\qquad
 D\Delta M=\sum_{\partial\in\{\xx i,\dd i\}_{i=1}^n}
 [\partial,D(\Delta A)]\subseteq[D(B),D(B)] .
\]
Tensor the one-pair decompositions
\[
 \F[x]/(x^p)\otimes\Lambda(\xi)=
 \F x^{p-1}\oplus\F\xi\oplus\bigoplus_{a=1}^{p-1}
 (\F x^a\xi\xrightarrow{\Delta}\F x^{a-1}),\quad
 \Delta(x^a\xi)=a x^{a-1}.
\]
Each arrow has nonzero coefficient, so the corresponding two-term
complex is contractible. A tensor product containing such a factor
is contractible as well, using the inverse arrow on that factor
with the tensor product sign. Thus each pair contributes exactly
the two classes $x_i^{p-1}$ and $\xi_i$, giving
\begin{equation}\label{homology}
 Z/B=\bigoplus_{I\subseteq[n]}\F[z_I],
 \qquad z_I=\prod_{i\notin I}x_i^{p-1}\prod_{i\in I}\xi_i .
\end{equation}
Since $A=M\oplus\F t$, we have $B=C+\F\Delta t$. The terms of
$\Delta t$ are distinct nonzero monomials of degree $m-2$, whereas
$C$ has degrees at most $m-3$. This sum is therefore direct.
Rank and nullity for $\Delta$, followed by $\ker D=\F1$, give
\[
 d=2\dim B+2^n,\qquad \dim C=b-1,\qquad
 1=\Delta(x_1\xi_1)\in C,\qquad \dim D(C)=b-2 .\qedhere
\]
\end{proof}

We use simplicity of the second derived algebra from \cite{LH}.
For completeness, if $X=D(f)$ is even and $Y=X^p$, then
\[
 [Y,D(h)]=(\ad X)^pD(h)=D(Yh).
\]
Writing $Y=\sum_i(a_i\xx i+b_i\dd i)$ and evaluating at
$h=x_j,\xi_j$ gives
\[
 \xx j b_i=\xx i b_j,\qquad \dd i a_j=-\dd j a_i,\qquad
 \xx j a_i=-\dd i b_j .
\]
These are precisely the equations $H_Y=0$ in \eqref{closed}.
Lemma~\ref{closedlemma} gives $Y\in D(A)$, since each $Y_i$ there
is odd. To check closure under the $p$-map it suffices, by the
restricted sum formula, to take the even spanning elements
$X=D\Delta(x^\alpha\xi_I)$ with $x^\alpha\xi_I\in M$ and $|I|$ even.
Assign $x_i,\xi_i$ degrees $e_i,-e_i$ in $\Z^n$. Both $D$ and
$\Delta$ preserve multidegrees. Hence $X$ has degree
$w=\alpha-\one_I$. Since $D(A)$ has support in $[-1,p-1]^n$,
the following implication holds in $\Z^n$ before reduction modulo $p$.
\[
 X^p\ne0\ \Longrightarrow\ pw\in[-1,p-1]^n
 \ \Longrightarrow\ w=0 .
\]
In the last case write $s_i=x_i\xi_i$ and
$f=\Delta(\prod_{i\in I}s_i)$. The $s_i$ generate an exterior
algebra. For $c_i=\partial_{s_i}f$ one has $\xx i f=\xi_i c_i$
and $\dd i f=x_i c_i$. Each $c_i$ is even. Hence
\[
 Xs_i=0,\quad Xx_i=-c_i x_i,\quad X\xi_i=c_i\xi_i,\qquad
 c_i=\partial_{s_i} f,\quad Xc_i=0 .
\]
Thus $X^p x_i=-c_i^p x_i$ and $X^p\xi_i=c_i^p\xi_i$.
For $|I|>2$ each $c_i$ has positive exterior degree, so $c_i^p=0$. For $|I|=2$ the field is a signed
difference of toral fields. The empty product gives zero. The
restricted sum formula now gives $\g_{\bar0}^{[p]}\subseteq\g_{\bar0}$.

\subsection{Highest weights and restricted Kac modules}
The space $V$ is spanned by $D(x_i)=\dd i$ and $D(\xi_i)=-\xx i$.
It is abelian of dimension $(n\mid n)$. On $A_1$, in the order
$(x_1,\ldots,x_n,\xi_1,\ldots,\xi_n)$, the quadratic Hamiltonians in
$\g_0$ act by the matrices
\begin{equation}\label{spe}
 \begin{pmatrix}A_0&B_0\\ C_0&-A_0^t\end{pmatrix},
 \qquad \tr A_0=0,\quad B_0^t=B_0,\quad C_0^t=-C_0 .
\end{equation}
Indeed $Z_2=C_2$ by \eqref{homology}, and $\Delta$ imposes precisely
the indicated trace condition. The two simple $\sll_n$-summands of
$A_1$ are joined in both directions by the off-diagonal blocks.
Consequently $A_1$ and $V\simeq\Pi A_1$ are simple.

Use $h_i=D(x_i\xi_i)$ in the ambient algebra, and
$\h=\Span\{h_i-h_{i+1}:1\le i<n\}$.
Define $\eps_i(\sum a_j h_j)=a_i$ on $\sum a_j=0$. Thus $\sum_i\eps_i=0$ on $\h$.
The positive part consists of $\g_{>0}$ together with the span of
$D(x_i\xi_j)$ for $i<j$ and $D(x_ix_j)$ for $i\le j$.
To see the weight convention on the $\g_0$-module $V$, use
\eqref{ham} to compute
\[
 [D(x_i\xi_j),D(x_1)]=-\delta_{j1}D(x_i),\qquad
 [D(x_ix_j),D(x_1)]=0,\qquad
 [h_i,D(x_1)]=-\delta_{i1}D(x_1).
\]
The first bracket vanishes for $i<j$. Thus $D(x_1)$ is an odd
highest vector of weight $-\eps_1$ in $V$.

\begin{lemma}\label{labelunique}
For this positive system, a restricted simple $\g_0$-module is
determined by its highest weight and highest parity.
\end{lemma}
\begin{proof}
Give $x_i,\xi_i$ auxiliary degrees $c_i=n+1-i,-c_i$. Then
\begin{align*}
 \deg' D(x_i\xi_j)&=c_i-c_j=j-i,\\
 \deg' D(x_i x_j)&=c_i+c_j>0,\qquad
 \deg' D(\xi_i\xi_j)=-c_i-c_j<0\quad(i\ne j),\\
 \g_0&=\mathfrak n_0^-\oplus\h\oplus\mathfrak n_0^+,\qquad
 \mathfrak n_0^\pm=\bigoplus_{\pm a>0}(\g_0)'_a .
\end{align*}
Write $R_\pm=u(\mathfrak n_0^\pm)$ and $\mathfrak a_\pm=\ker\eps_{R_\pm}$,
where $\eps_{R_\pm}$ is the augmentation. For an even homogeneous
field $X$ we have $X^{[p]}=X^p$ on $A$. Hence $\deg' X^{[p]}=p\deg' X$
whenever $X^{[p]}\ne0$. In particular, both $\mathfrak n_0^\pm$
are restricted subalgebras and the defining relations of $R_\pm$
are homogeneous.

By the restricted Poincar\'e--Birkhoff--Witt (PBW) theorem
\cite{WZ}, ordered monomials in a homogeneous basis form a basis
of $R_\pm$ when the exponents of the even basis elements are
less than $p$ and those of the odd ones are at most one.
All nonconstant monomials have strictly positive degree in $R_+$
and strictly negative degree in $R_-$. Since their degrees are bounded,
\[
 \mathfrak a_\pm=\bigoplus_{j\ge1}(R_\pm)'_{\pm j},\qquad
 \mathfrak a_\pm^s\subseteq\bigoplus_{j\ge s}(R_\pm)'_{\pm j}=0
 \quad(s\gg0).
\]
For a simple module $H$, take $s$ maximal with $\mathfrak a_+^sH\ne0$.
Then $0\ne\mathfrak a_+^sH\subseteq H^{\mathfrak n_0^+}$.
The latter space is $\h$-stable. The commuting operators
$h_i-h_{i+1}$ satisfy $T^p-T=0$ and are therefore simultaneously
diagonalizable. Choose a nonzero homogeneous weight vector $v$
in this space of weight $\lambda$ and parity $e$.
Let $\F_\lambda$ be the one-dimensional $\h$-module of weight
$\lambda$, extended trivially across $\mathfrak n_0^+$. Induction
gives a surjection
\[
 Z_e(\lambda)=u(\g_0)\otimes_{u(\h+\mathfrak n_0^+)}\Pi^e\F_\lambda
 \longrightarrow H,\qquad 1\otimes\Pi^e1\longmapsto v .
\]
Ordering the negative generators first identifies $Z_e(\lambda)$
with $R_-\otimes\Pi^e\F_\lambda$ as an $R_-$-module. Hence the
quotient by $\mathfrak a_-Z_e(\lambda)$ is one-dimensional.

For $T\le Z_e(\lambda)=Z'$,
\begin{align*}
 T\not\subseteq\mathfrak a_- Z'
 &\Longrightarrow Z'=T+\mathfrak a_-Z'=T+\mathfrak a_-^j Z'=T
       \quad(j\gg0),\\
 \sum_{T\subsetneq Z'}T&\subseteq\mathfrak a_- Z'\subsetneq Z',\qquad
 H\simeq Z'\Big/\sum_{T\subsetneq Z'}T .
\end{align*}
The maximal submodule is graded, since
\[
 \sum_{T\subsetneq Z'}T
 =\{w:u(\g_0)w\subseteq\mathfrak a_-Z'\}
 =\bigoplus_j\{w\in Z'_j:u(\g_0)w\subseteq\mathfrak a_-Z'\}.
\]
Since $\mathfrak n_0^+$ is graded, the invariant space is the
direct sum of its homogeneous components. If $w$ is a nonzero
vector of fixed degree and parity in $H^{\mathfrak n_0^+}$, then
\[
 H=u(\mathfrak n_0^-)u(\h)w\ \Longrightarrow\
 0=\max\deg' H\le\deg' w\le0\ \Longrightarrow\ w\in\F v .
 \qedhere
\]
\end{proof}

Write $V=\g_{-1}$, $\pp=\g_{\ge0}$ and set
\[
 K(U)=u(\g)\otimes_{u(\pp)}U,\qquad L(U)=K(U)/\rad K(U),
 \qquad \g_{>0}U=0 .
\]
Here $U$ is simple over $u(\g_0)$. For the positive system fixed above, the simple inducing modules $U_r$ constructed in
Section~\ref{forms} have highest weight $-r\eps_1$ and highest
parity $r\bmod 2$ for $0\le r<p$. Put
\[
 K_r=K(-r\eps_1)=K(U_r),\quad L_r=L(U_r),\quad U_0=L_0=\F,\quad U_1=V,\quad
 0\le r<p .
\]
We fix the parity of the inducing module throughout. Changing it
changes every layer by the same parity shift. The symbol $L_p$ is
reserved for the simple module constructed at the endpoint in
Lemma~\ref{fibre} and Proposition~\ref{top3}. Its highest weight and parity are
\[
 -((p-1)\eps_1+\eps_2)=\eps_1-\eps_2,\qquad \bar1.
\]
In particular the index $p$ does not mean reduction to $L_0$.

Place $U$ in degree zero. Write $\mathfrak n=\g_{>0}$ and
$R=u(V)$. Order a homogeneous basis of $\g$ by placing $V$ first,
then $\g_0$ and finally $\mathfrak n$. The restricted PBW theorem
gives the multiplication isomorphism of superspaces
\begin{equation}\label{factorization}
 R\otimes u(\g_0)\otimes u(\mathfrak n)
 \xrightarrow{\ \sim\ }u(\g),\qquad c\otimes b'\otimes a\longmapsto cb'a .
\end{equation}
Grouping the last two factors gives an isomorphism of right
$u(\pp)$-modules $R\otimes u(\pp)\simeq u(\g)$. Tensoring over
$u(\pp)$ with $U$, and using that $V$ is abelian and
$(\xx i)^{[p]}=0$, gives
\begin{equation}\label{PBW}
 K(U)=R\otimes U,\quad
 R=u(V)\simeq\F[\xx1,\ldots,\xx n]/((\xx i)^p)_{i=1}^n
      \otimes\Lambda(\dd1,\ldots,\dd n).
\end{equation}
The basis monomials $\partial_x^\alpha\partial_{\xi_I}$ have
degree $-|\alpha|-|I|$, with $0\le\alpha_i<p$ and $I\subseteq[n]$.
Thus, writing $R_{-j}$ for the degree $-j$ part of $R$, we get
\[
 \dim K(U)=p^n2^n\dim U=d\dim U,\qquad
 R_{-m}=\F\Omega,\qquad
 \Omega=\prod_i(\xx i)^{p-1}\prod_i\dd i .
\]
Let $P:K(U)\to U$ be the degree-zero projection. Under \eqref{PBW}
it is $\eps_R\otimes\mathrm{id}_U$, where $\eps_R:R\to\F$ denotes
the augmentation. For $0\le j\le m$ define
\[
 F_j:R_{-j}\otimes U\longrightarrow
 \ubar{\Hom}_{\F}\big(u(\mathfrak n)_j,U\big),\qquad
 F_j(v)(a)=P(av).
\]

\begin{proposition}\label{rank}
The unique maximal proper submodule and the simple head satisfy
\begin{align}
 \rad K(U)&=\bigoplus_{j=0}^m\ker F_j,&
 \dim L(U)_{-j}&=\operatorname{rank} F_j.\label{radtest}
\end{align}
The socle is simple and equals $u(\g)(\Omega\otimes U)$.
In particular
\begin{equation}\label{simple}
 K(U)\text{ is simple}\quad\Longleftrightarrow\quad F_m\ne0 .
\end{equation}
\end{proposition}

\begin{proof}
For $\mathfrak a=\bigoplus_{j>0}R_{-j}$ and $H\le K(U)$,
\[
 \mathfrak a^{m+1}=0,\qquad \ker P=\mathfrak a K(U),\qquad
 P(H)\in\{0,U\}.
\]
Indeed, $P$ is $\g_0$-linear, so $P(H)$ is a submodule of $U$
even when $H$ is not homogeneous for the principal grading.
If $P(H)=U$, substitution of $K(U)=H+\mathfrak a K(U)$ and
$\mathfrak a H\subseteq H$ gives
\[
 K(U)=H+\mathfrak a K(U)=H+\mathfrak a^j K(U)
 =H\quad(j=m+1).
\]
It follows that every proper submodule is contained in $\ker P$.
Conversely, the set of vectors $w$ satisfying $P(u(\g)w)=0$ is a
submodule contained in $\ker P$. It is therefore the unique maximal
proper submodule.

To compute it, write $c=\eps_R(c)1+c'$ with $c'\in\mathfrak a$.
Since $c'K(U)\subseteq\ker P$ and $P$ is $\g_0$-linear, we have
\begin{equation}\label{projrule}
 P(cb'aw)=\eps_R(c)P(b'aw)=\eps_R(c)b'P(aw)
\end{equation}
for $c\in R$, $b'\in u(\g_0)$, $a\in u(\mathfrak n)$ and $w\in K(U)$.
Combining \eqref{factorization} with \eqref{projrule} gives
\[
 P(u(\g)w)=0\quad\Longleftrightarrow\quad P(u(\mathfrak n)w)=0.
\]
For $w=\sum_{i=0}^m w_{-i}$ and homogeneous $a\in u(\mathfrak n)_j$,
the vector $aw_{-i}$ has degree $j-i$. Thus
\[
 P(aw)=
 \begin{cases}
 F_j(w_{-j})(a)&0\le j\le m,\\
 0&j>m .
 \end{cases}
\]
This proves $\rad K(U)=\bigoplus_j\ker F_j$ without assuming that
a submodule respects the principal grading. In particular
$L(U)_{-j}\simeq(R_{-j}\otimes U)/\ker F_j$ as superspaces, which
proves the rank formula.

For the socle, multiplication by each generator of $R$ takes
distinct surviving basis monomials to distinct monomials up to sign.
A monomial killed by every $\xx i$ and $\dd i$ must have
$\alpha_i=p-1$ for all $i$ and $I=[n]$. Consequently
\[
 K(U)^V=\{w:\mathfrak a w=0\}=\F\Omega\otimes U .
\]
The line $R_{-m}$ is stable under the adjoint action of $\g_0$,
which preserves degree. The induced action on $\F\Omega\otimes U$
is the tensor product action. Tensoring with the dual of this line
recovers $U$, so $K(U)^V$ is simple over $\g_0$.

For $0\ne H\le K(U)$ choose $s$ maximal with $\mathfrak a^sH\ne0$.
Then $0\ne\mathfrak a^sH\subseteq H^V$, and $H^V$ is $\g_0$-stable
since $[\g_0,V]\subseteq V$. Hence $H^V=K(U)^V$. It follows that
$u(\g)(\Omega\otimes U)$ is contained in every nonzero submodule,
so it is simple and equals the socle. Applying this to the radical
and using \eqref{radtest} in degree $-m$ yields
\[
 \rad K(U)\ne0
 \ \Longleftrightarrow\ \F\Omega\otimes U\subseteq\rad K(U)
 \ \Longleftrightarrow\ F_m=0 .\qedhere
\]
\end{proof}
The same factorization recovers the inducing module from the
simple quotient. In the grading of \eqref{radtest} one has
\begin{equation}\label{highestinv}
 L(U)^{\mathfrak n}=L(U)_0=U.
\end{equation}
Indeed, $F_0(v)(1)=v$, so $U$ embeds in $L(U)$ and is annihilated
by $\mathfrak n$. The invariant subspace is graded, since each
homogeneous $X\in\mathfrak n$ sends distinct degrees to distinct
degrees. If $0\ne w\in (L(U)^{\mathfrak n})_{-i}$ has fixed parity and $i>0$, then
\[
 u(\g)w=R\,u(\g_0)w
 \subseteq\bigoplus_{j\ge i}L(U)_{-j}\subsetneq L(U),
\]
contrary to simplicity. Conversely, the augmentation ideal of
$u(\mathfrak n)$ is nilpotent by the positive grading. Thus for
any simple restricted module $S$, the space $S^{\mathfrak n}$ is
nonzero and contains a simple $\g_0$-submodule $U$. Induction gives
$K(U)\twoheadrightarrow S$ and hence $L(U)\simeq S$.
Equation \eqref{highestinv} proves uniqueness up to even isomorphism.

For completeness, this description also gives a multiplicity
formula for an arbitrary inducing module $U$ as above. Let
$S_\mu=L(U_\mu)$ run through the simple modules, with parity changes
included whenever distinct. Set $R^j=\rad^jK(U)$. Given the grading
of $R^j$, let $\mathcal D^j_{\mu,b}$ be the space of even maps
$T:R^j\to S_\mu$ of degree $b$ whose components satisfy
\begin{equation}\label{linear}
 T_a:(R^j)_a\longrightarrow (S_\mu)_{a+b},\qquad
 T_{a+r}X|_{(R^j)_a}=X|_{(S_\mu)_{a+b}}T_a
       \quad(X\in\g_r).
\end{equation}
For any even module map $T$, projecting $T|_{(R^j)_a}$ onto
$(S_\mu)_{a+b}$ gives such a family, since the action of $\g_r$
shifts both degrees by $r$. Conversely, summing the components
over $b$ recovers $T$. There are only finitely many nonzero shifts.
The kernel of each nonzero map to a simple module is maximal,
and every maximal submodule arises as such a kernel. Therefore
\begin{align*}
 R^{j+1}&=\bigcap_{\mu,b}\ \bigcap_{T\in\mathcal D^j_{\mu,b}}\ker T,\\
 [R^j/R^{j+1}:S_\mu]
 &=\dim\Hom_{u(\g)}(R^j,S_\mu)=\sum_b\dim\mathcal D^j_{\mu,b}.
\end{align*}
The first equality shows inductively that $R^{j+1}$ is graded.
For the multiplicity we used semisimplicity of the quotient and
$\End_{u(\g)}(S_\mu)=\F$ for even endomorphisms.
\section{Kac modules on functions and vector fields}\label{sfun}
We first realize $K_0$ and $K_1$ on the coefficient algebra and
its derivations. In both cases translations determine the socle.
The other layers are obtained by passing to orthogonal complements
in the same module.

\subsection{The function module}
The function $t$ has parity $n$ modulo two. It is killed by
$\g_{>0}$ by degree. For $X\in\g_0$, $Xt$ is a scalar multiple
of $t$, and its coefficient is $\int Xt=-\int(\diver X)t=0$.
Thus $1\mapsto\Pi^nt$ is an even map from the trivial $\pp$-module.
For $0\le\alpha_i<p$ and $I\subseteq[n]$,
\[
 \partial_x^\alpha\partial_{\xi_I}t
 =\pm\prod_{i=1}^n\frac{(p-1)!}{(p-1-\alpha_i)!}
            x^{(p-1)\one-\alpha}\xi_{I^c}.
\]
The coefficients are nonzero, and the monomials on the right
run through a basis of $A$. The induced map is therefore onto.
Both spaces have dimension $d$ by \eqref{PBW}, giving
\begin{equation}\label{K0}
 K_0\simeq\Pi^n A,
 \qquad (K_0)_{-j}\simeq\Pi^n A_{m-j}.
\end{equation}
Equations \eqref{ham} and \eqref{parts} yield
$[\Delta,X]=0$ and $\int X(ab)=0$ for $X\in\g$. The first identity
makes $B,Z,E$ stable, and the second makes $M$ stable and hence
also $C=\Delta M$. The second identity also says that the pairing
$(a,b)\mapsto\int ab$ is invariant of parity $n$. A vector $b'$
annihilates $\Delta M$ precisely when $\Delta b'$ annihilates $M$.
Thus
\begin{equation}\label{orthA}
 (\F1)^\perp=M,\qquad C^\perp=(\Delta M)^\perp
          =\Delta^{-1}(\F1)=E .
\end{equation}

We use the following notation for trivial modules and their
parity changes in the filtrations below.
\begin{equation}\label{Tdef}
 \calT=\bigoplus_{I\subseteq[n]}\Pi^{|I|}\F\oplus\Pi^{n-1}\F\oplus\Pi\F,
 \quad\calQ'=\Pi\calT\oplus(\Pi\F)^{\oplus n},
 \quad\calQ=\calQ'\oplus\F .
\end{equation}

\begin{lemma}\label{middleA}
There are isomorphisms
\[
 C/\F1\simeq\Pi\g,\qquad M/E\simeq\g,\qquad E/C\simeq\calT.
\]
A basis of $E/C$ is given by the classes of $z_I$, $\Delta t$ and
$q=x_1\xi_1$.
\end{lemma}

\begin{proof}
For $X\in\g$,
\begin{align*}
 [X,D(a)]&=D(Xa),\qquad \Delta Xa=(-1)^{|X|}X\Delta a,\\
 X((-1)^{|a|}\Pi D(a))&=(-1)^{|X|+|a|}\Pi D(Xa),\\
 [X,(-1)^{|a|}D\Delta a]&=(-1)^{|X|+|a|}D\Delta(Xa).
\end{align*}
Hence the even maps
\[
 C\longrightarrow\Pi\g,\quad a\longmapsto(-1)^{|a|}\Pi D(a),
 \qquad M\longrightarrow\g,\quad a\longmapsto(-1)^{|a|}D(\Delta a)
\]
are onto with kernels $\F1$ and $E$, respectively. Using $\Delta q=1$
and \eqref{homology} gives
\[
 E=Z\oplus\F q=C\oplus\F\Delta t\oplus\bigoplus_I\F z_I\oplus\F q
 \subset M .
\]
If $f\in C$, $e\in E$, then $\int fe=0$ by \eqref{orthA}. Thus
\[
 D(f)e=(-1)^{|f|}\Delta(fe)-f\Delta e\in\Delta M+C=C,\qquad
 (|z_I|,|\Delta t|,|q|)=(|I|,n-1,1)\pmod 2 .\qedhere
\]
\end{proof}

\begin{theorem}\label{lattice}
The radical filtration of $A$ is
\begin{equation}\label{Aseries}
 A\supset M\supset E\supset C\supset\F1\supset0.
\end{equation}
Its reverse is the socle filtration. Apart from $0,\F1,M,A$, the
submodules of $A$ are exactly the inverse images in $E$ of the
graded subspaces of $E/C$, with grading here taken modulo two.
\end{theorem}
\begin{proof}
For $0\ne H\le A$ choose $0\ne a\in H$ and a monomial of maximal degree
in $a$. Write
\[
 c=[x^\alpha\xi_I]a\ne0,\qquad s=\deg a=|\alpha|+|I|,
 \qquad \partial^\nu=\partial_x^\alpha\partial_{\xi_I}.
\]
Here $\nu=(\alpha,\one_I)$ refers to the coordinates
$(y_1,\ldots,y_{2n})=(x_1,\ldots,x_n,\xi_1,\ldots,\xi_n)$.
The first equality below follows since every other monomial
is killed by $\partial^\nu$. If $s>0$, choose $j$ with $\nu_j>0$
and omit one derivative in $y_j$. Then
\[
 \partial^\nu a=\pm c\alpha!\ne0,\qquad
 \partial^{\nu-e_j}a\in A_0+A_1,\qquad
 [y_j]\partial^{\nu-e_j}a=\pm c\alpha!\ne0 .
\]
Thus $H$ contains $1$. When $H\not\subseteq\F1$ we can take $s>0$
and subtract the constant term of $\partial^{\nu-e_j}a$ to obtain a
nonzero element of $H\cap A_1$. Since $A_1\subseteq C$ and
$C/\F1$ is simple, the same argument applied also to $H^\perp$ gives
\begin{align*}
 H\ne0&\Longrightarrow\F1\subseteq H,\\
 H\not\subseteq\F1&\Longrightarrow
 (H\cap C)/\F1\supseteq ((H\cap A_1)+\F1)/\F1\ne0
 \Longrightarrow C\subseteq H,\\
 H\subsetneq A&\Longrightarrow H^\perp\supseteq\F1
                              \Longrightarrow H\subseteq M,\\
 H\subsetneq M&\Longrightarrow H^\perp\supsetneq\F1
                              \Longrightarrow H\subseteq E.
\end{align*}
By \eqref{orthA}, $M=(\F1)^\perp$, $E=C^\perp$. For $\pi_E:E\to E/C$,
\[
 [C,E]=\{\pi_E^{-1}(T):T\le\calT\text{ graded}\},\qquad
 \rad E=\pi_E^{-1}\Big(\bigcap_{T\text{ maximal}} T\Big)=C.
\]
In particular $M$ and $E$ are the unique maximal submodules
of $A$ and $M$, respectively. Inside $C$, every proper submodule
is contained in $\F1$, which itself is proper. For the socle
series we use the following general fact. If a finite-dimensional
module $D$ carries a nondegenerate invariant pairing of parity $e$,
then for $H\subseteq D$ the pairing identifies
$D/H^\perp\simeq\Pi^e H^*$. Under this identification the annihilator
of $\rad H$ in $H^*$ is the socle of $H^*$, since duality interchanges
simple quotients with simple submodules. Hence
\[
 (\rad H)^\perp/H^\perp=\soc(D/H^\perp).
\]
Applying this identity successively to $H=\rad^j A$ and using
\eqref{orthA} gives
\[
 (\rad A,\rad M,\rad E,\rad C)=(M,E,C,\F1),\qquad
 (\rad^j A)^\perp=\soc^j A=\rad^{5-j} A .\qedhere
\]
\end{proof}

By \eqref{homology}, the classes $z_I$ have degree at most $m-n$,
while $B$ has degree at most $m-2$. Hence $E_{m-1}=0$.
The derivatives $\xx i t,\dd i t$ are nonzero multiples of the
$2n$ distinct monomials of degree $m-1$. Since $\g_0 t=0$, the map
\[
 V\longrightarrow\Pi^n(M/E)_{m-1},\qquad
 X\longmapsto X(\Pi^n t)+\Pi^n E
\]
is an even $\g_0$-isomorphism. This component is killed by $\g_{>0}$
because $M$ has no component of higher degree. Lemma~\ref{middleA}
and induction now give
\[
 K(V)\twoheadrightarrow\Pi^n(M/E),\qquad L_1\simeq\Pi^n\g .
\]

The radicals of the pairing restricted to $C\times M$ are
$C\cap M^\perp=\F1$ and $M\cap C^\perp=E$. Thus
$\Pi\g\simeq C/\F1\simeq\Pi^n(M/E)^*\simeq\Pi^n\g^*$, which gives
\begin{equation}\label{adjdual}
 \g^*\simeq\Pi^{n+1}\g .
\end{equation}
This proves the first column of \eqref{layers}.

\begin{corollary}\label{grade}
In $K_0$ the graded middle layer has ordinary dimension polynomial
\[
 \sum_{j\ge0}\dim(\rad^2 K_0/\rad^3 K_0)_{-j}\,s^j
  =s^2+s^{m-2}+s^n(1+s^{p-2})^n .
\]
The highest degrees of the two adjoint factors are $-1$ and $-3$.
\end{corollary}

\begin{proof}
The degree shifts in \eqref{K0} are
\[
 m-\deg(\Delta t)=2,\quad m-\deg q=m-2,\quad
 m-\deg z_I=n+(p-2)|I|.
\]
Thus $\sum_I s^{m-\deg z_I}=s^n(1+s^{p-2})^n$. Moreover
\[
 \begin{aligned}
 Z_{m-1}=0 &\quad\Longrightarrow\quad C_{m-3}=\Delta A_{m-1}\ne0,\\
 \max\deg(M/E)&=m-1,\qquad\max\deg(C/\F1)=m-3 .
 \end{aligned}\qedhere
\]
\end{proof}

\subsection{Vector fields and the normalizer}\label{sw}
For generalized reduced Verma modules, mixed products and invariant
forms are studied in \cite{ZZ}. Here we work directly with the
supercommutator action on $W$. The component $W_{m-1}=tV$
is killed by $\g_{>0}$. For homogeneous $X\in\g_0$ and $a\in V$,
\[
 [X,ta]=(-1)^{n|X|}t[X,a],\qquad
 X\cdot\Pi^n(ta)=\Pi^n(t[X,a]).
\]
Thus $a\mapsto\Pi^n(ta)$ defines an even $\pp$-map from $V$
with trivial $\g_{>0}$-action. For $c\in V$ one has
$[c,fa]=c(f)a$ because $[V,V]=0$. The derivatives of $t$
therefore generate every coefficient in every coordinate direction.
The induced map $K(V)\to\Pi^n W$ is onto, and
$\dim K(V)=2nd=\dim W$ by \eqref{PBW}. It follows that
\begin{equation}\label{K1}
 K_1\simeq\Pi^n W,\qquad (K_1)_{-j}\simeq\Pi^n W_{m-1-j}.
\end{equation}
The lowest component of $W$ is $V\subseteq\g$. The submodule
$u(\g)V$ is a nonzero ideal of the simple superalgebra $\g$, so
$u(\g)V=\g$. Proposition~\ref{rank} then gives $\soc W=\g$.
The divergence identity
\[
 \diver[X,Y]=X(\diver Y)-(-1)^{|X||Y|}Y(\diver X)
\]
shows that $\diver:W\to M$ is a $\g$-map. It is onto because every
monomial in $M$ is a coordinate derivative. Consequently
\begin{equation}\label{WR}
 \rad W=\diver^{-1}(E),\qquad W/\rad W\simeq\g.
\end{equation}
Indeed the composite $W\to M\to M/E$ is a simple quotient and
Proposition~\ref{rank} gives uniqueness.

For coordinate fields $a,b$ and homogeneous coefficients $f,h$
define the bilinear pairings
\begin{align*}
 \omega(fa,hb)&=(-1)^{|a||h|}fh\,\omega(a,b),\\
 \omega(\xx i,\dd j)&=\delta_{ij},\qquad
 \omega(\dd j,\xx i)=-\delta_{ij},\\
 \omega(\xx i,\xx j)&=\omega(\dd i,\dd j)=0,\qquad
 \langle Y,Z'\rangle=\int\omega(Y,Z').
\end{align*}
The form on $W$ is perfect, superskew and of parity $n+1$. For any
$Y\in W$ we have
\begin{equation}\label{pair}
 \omega(Y,D(f))=Y(f),\qquad
 \langle Y,D(f)\rangle=-\int(\diver Y)f .
\end{equation}
For $X\in\g$ the identity
\[
 X\omega(Y,D(f))=\omega([X,Y],D(f))
          +(-1)^{|X||Y|}\omega(Y,[X,D(f)])
\]
follows from the commutator rule on functions. The $D(f)$ include
all coordinate derivatives, and the Leibniz rule extends the equality
to every second argument. Integration gives invariance. In particular,
by \eqref{orthA}, \eqref{WR} and \eqref{pair},
\begin{equation}\label{gperp}
 \g^\perp=\diver^{-1}(E)=\rad W .
\end{equation}

Write ${\mathsf{Eu}}=\sum_i(x_i\xx i+\xi_i\dd i)$ and
$N=N_W(\g)=\{Y:[Y,\g]\subseteq\g\}$. We first analyze degree zero.

\begin{lemma}\label{matrix}
In $W_0/\g_0$ the invariant space is the image of
$\F {\mathsf{Eu}}+\F D(q)$, where $q=x_1\xi_1$. Every nonzero
$\g_0$-submodule meets this space. Furthermore
\[
 N_0=\g_0+\F {\mathsf{Eu}}+\F D(q),\qquad W_0/N_0\ \text{is simple}.
\]
\end{lemma}

\begin{proof}
Use the quotient coordinates
\[
 \operatorname{diag}(A_0,D_0)\mapsto(H,c)=(A_0+D_0^t,\tr A_0),
 \qquad \begin{pmatrix}0&U\\K&0\end{pmatrix},
 \quad U^t=-U,\ K^t=K .
\]
For $\tr T=0$ the even action is $T\cdot(H,c)=([T,H],0)$.
For $B_0^t=B_0$ and $C_0^t=-C_0$, take the same order in both
off-diagonal blocks. We have
\[
 \left[\begin{pmatrix}A_0&0\\0&D_0\end{pmatrix},
        \begin{pmatrix}0&B_0\\ C_0&0\end{pmatrix}\right]
 =\begin{pmatrix}0&A_0B_0-B_0D_0\\D_0C_0-C_0A_0&0\end{pmatrix}.
\]
Writing $B'=A_0B_0-B_0D_0$ and $C'=D_0C_0-C_0A_0$, we obtain
$2U'=B'-(B')^t$ and $2K'=C'+(C')^t$. For the bracket of two odd
matrices we take the sum of the two products. This gives
\begin{align}
 2U'&=HB_0-B_0H^t,&2K'&=H^tC_0-C_0H,\label{oddb}\\
 (H',c')&=(2B_0K,\tr(B_0K)),&
 (H'',c'')&=(2UC_0,\tr(UC_0)).\label{blocks}
\end{align}
The odd weights $\pm(\eps_i+\eps_j)$ are nonzero on $\h$. Therefore
\[
 (W_0/\g_0)^{\g_0}=\{(aI,c)\}
 =\Span\{(2I,n),(0,-1)\}=\Span\{\bar {\mathsf{Eu}},\overline{D(q)}\}.
\]
Moreover
\begin{align*}
 [{\mathsf{Eu}},\g_s]&=s\g_s,\qquad [\Delta,D(q)]=0,\qquad [D(q),D(Z)]\subseteq D(Z),\\
 \g_0+\F {\mathsf{Eu}}+\F D(q)&\subseteq N_0\subseteq\{Y\in W_0:[Y,\g_0]\subseteq\g_0\}
 =\g_0+\F {\mathsf{Eu}}+\F D(q).
\end{align*}
Let $0\ne M'\le W_0/\g_0$, $S_{ij}=E_{ij}+E_{ji}$, $A_{ij}=E_{ij}-E_{ji}$.
By \eqref{blocks},
\begin{align*}
 K_{ij}\ne0&\Longrightarrow \tr(S_{ij}K)=2K_{ij}\ne0,\qquad
            1\le\rk(S_{ij}K)\le2<n,\\
 U_{ij}\ne0&\Longrightarrow\tr(UA_{ij})=-2U_{ij}\ne0,\qquad
            1\le\rk(UA_{ij})\le2<n.
\end{align*}
Thus a nonzero odd class produces $H\notin\F I$. Conversely
\[
 (\forall B_0,\ HB_0=B_0H^t)\Longrightarrow H=H^t,\quad
 [H,E_{ii}]=[H,S_{ij}]=0\Longrightarrow H\in\F I .
\]
If $M'$ is contained in the invariant space there is nothing to
prove for the intersection assertion. Otherwise, the preceding
calculation produces a nonscalar $H$. Conversely a nonscalar $H$
produces a nonzero odd class by \eqref{oddb}, so we can also obtain
a pair $(H',c')$ of nonzero trace by \eqref{blocks}.

To isolate a matrix unit, note that the roots $\eps_i-\eps_j$
are distinct on the traceless diagonal subalgebra. Indeed the
difference of two such roots has coefficients in $[-2,2]$.
If it vanishes there, all coefficients are equal modulo $p$, hence
equal as integers because $p>3$. Their integral sum is zero, so
all are zero. We can therefore project to any nonzero off-diagonal
component. If $H$ is diagonal, first take
$[E_{ij},H]=(H_{jj}-H_{ii})E_{ij}\ne0$. This gives
\begin{align*}
 (H,c)\in M',\ H\notin\F I
 &\Longrightarrow (E_{ij},0)\in M'\quad\text{for some }i\ne j\\
 &\Longrightarrow (\sll_n,0)\subset M',
 \qquad [E_{ij},E_{ji}]=E_{ii}-E_{jj},\quad [E_{ij},E_{jk}]=E_{ik}.
\end{align*}
For $(H',c')\in M'$ of nonzero trace from \eqref{blocks} we get
\[
 \begin{cases}
 (I,0)\in(\sll_n,0)\subseteq M',&p\mid n,\\
 (H',c')-(H'-\tfrac{\tr H'}n I,0)=(\tfrac{\tr H'}n I,c')\in M',
       &p\nmid n .
 \end{cases}
\]
Thus $M'\cap(W_0/\g_0)^{\g_0}\ne0$. In the quotient by the invariant space the preimage of a nonzero
submodule contains a class with nonscalar $H$, hence contains
$(\sll_n,0)$. When $p\mid n$ this last space already contains
$(I,0)$. For $D_{ij}=E_{ii}-E_{jj}$, $i\ne j$,
\begin{align*}
 D_{ij}S_{ij}-S_{ij}D_{ij}&=2A_{ij},&
 D_{ij}A_{ij}-A_{ij}D_{ij}&=2S_{ij},\\
 E_{ji}A_{ij}-A_{ij}E_{ij}&=2E_{jj},&
 E_{ii}S_{ij}&=E_{ij}.
\end{align*}
Hence \eqref{oddb} yields all odd classes. By \eqref{blocks},
\[
 \Span\{B_0 K:B_0^t=B_0,\ K^t=K\}
 \supseteq\Span\{E_{ii}^2,E_{ii}S_{ij}:i\ne j\}=\mathfrak{gl}_n .
\]
This gives simplicity modulo invariants.
\end{proof}

For a homogeneous field $Y=\sum_i(a_i\xx i+b_i\dd i)$ of parity $y$,
put $\alpha_Y(c)=\omega(c,Y)$ for each coordinate derivative $c$.
Thus $\alpha_Y(\xx i)=b_i$ and
$\alpha_Y(\dd i)=(-1)^{y+1}a_i$. For coordinate derivatives $b,c$
define the defect
\begin{equation}\label{closed}
 H_Y(b,c)=b\alpha_Y(c)-(-1)^{|b||c|}c\alpha_Y(b).
\end{equation}
In particular $H_{D(f)}=0$ and
$H_{{\mathsf{Eu}}}(\xx i,\dd j)=-2\delta_{ij}$, with the two same-parity blocks
zero. Define $Y_i=x_i^{p-1}\dd i$.

\begin{lemma}\label{closedlemma}
If $H_Y=0$ then $Y\in D(A)+\sum_i\F Y_i$. The sum is direct between
$D(A)$ and the space spanned by the $Y_i$.
\end{lemma}

\begin{proof}
Let $c=\dd i$. Since $2c\alpha_Y(c)=0$, put $f_i=\xi_i\alpha_Y(c)$.
The field $Y'=Y-D(f_i)$ satisfies
\[
 \alpha_{Y'}(c)=\alpha_Y(c)-c f_i=0,\qquad
 c\alpha_{Y'}(a)=(-1)^{|a|}a\alpha_{Y'}(c)=0 .
\]
Once a component has been set equal to zero, the second equality
shows that the remaining coefficients are independent of that
coordinate. Consequently the next primitive can be chosen
independently of all coordinates already treated. After eliminating
the odd coordinates, write for $c=\xx i$
\[
 \alpha_Y(c)=\sum_{r=0}^{p-1}x_i^r h_r,\quad
 f_i=\sum_{r=0}^{p-2}\frac{x_i^{r+1}}{r+1}h_r,\quad
 \alpha_{Y-D(f_i)}(c)=x_i^{p-1}h_{p-1}.
\]
For $a\ne c$,
\[
 a h_{p-1}=[x_i^{p-1}]\,c\alpha_{Y-D(f_i)}(a)=0,\qquad
 \alpha_{Y-D(f_i)-h_{p-1}Y_i}(c)=0 .
\]
Since $h_{p-1}$ is independent of $x_i$ as well, it is a scalar.
The correction $h_{p-1}Y_i$ affects just the $i$-th component and
is closed. Repeating the argument for each remaining even coordinate
leaves a field with all coefficients zero. Directness follows from
\[
 D(f)=\sum_i d_iY_i\ \Longrightarrow\
 d_i=[x_i^{p-1}]\xx i f=0\quad(1\le i\le n).\qedhere
\]
\end{proof}

\begin{proposition}\label{normal}
One has
\begin{align}
 N&=D(E)\oplus\F {\mathsf{Eu}}\oplus\bigoplus_i\F Y_i,&
 N/\g&\simeq\calQ,\label{normform}\\
 (W/\g)^V&=(W_0+N)/\g,&\soc(W/\g)&=N/\g.\label{soc2}
\end{align}
Moreover $N\subseteq N^\perp$, and
\begin{equation}\label{invar}
 (W/N)^V=(W_0+N)/N\ \oplus\ (D(A_3)+N)/N .
\end{equation}
\end{proposition}

\begin{proof}
For coordinate derivatives $a,b,c$,
\begin{equation}\label{derivdefect}
 H_{[a,Y]}(b,c)=(-1)^{|a|(|b|+|c|)}aH_Y(b,c),\qquad
 \diver[a,Y]=a\diver Y .
\end{equation}
For $\deg Y>0$, Lemma~\ref{closedlemma} yields
\begin{align*}
 [V,Y]\subseteq\g&\Longrightarrow VH_Y=0=V(\diver Y)
 \Longrightarrow H_Y=0=\diver Y\\
 &\Longrightarrow Y\in D(Z)+\sum_i\F Y_i .
\end{align*}
On generators $z=x_j,\xi_j$,
\begin{align*}
 [Y_i,D(f)]z&=Y_i(D(f)z)-(-1)^{|f|+1}D(f)(Y_i z)=D(Y_i f)z,\\
 [\Delta,Y_i]&=(p-1)x_i^{p-2}(\dd i)^2=0,\\
[Y_i,S]&\subseteq S\Longrightarrow [Y_i,\g]\subseteq\g .
\end{align*}
To see that these fields exhaust the normalizer, take homogeneous
$Y\in N$. In degree $-1$ we have $Y\in V$, and degree zero is
covered by Lemma~\ref{matrix}. In positive degree $[V,Y]\subseteq\g$
gives the description above. Conversely, $D(Z)=S$ normalizes
$S^{(2)}$, and $E=Z+\F q$. Thus every displayed summand of $N$
normalizes $\g$. The sum is direct by Lemma~\ref{closedlemma} and
$H_{{\mathsf{Eu}}}\ne0$. For translation invariants modulo $\g$,
the same positive-degree argument applies, whereas every element
of $W_0$ brackets with $V$ into $\g$. We obtain
\begin{align*}
 N/\g&\simeq\Pi(E/C)\oplus\F\bar {\mathsf{Eu}}\oplus\bigoplus_i\F\bar Y_i,\\
 (W/\g)^V&=(W_0+N)/\g,\qquad ((W/\g)^V)^{\g_0}=N/\g .
\end{align*}
For simple $H\le W/\g$, $H^V\ne0$. Again by Lemma~\ref{matrix},
\begin{align*}
 \g_0H^V=0&\Longrightarrow H^V\subseteq N/\g,\\
 \g_0H^V\ne0&\Longrightarrow 0\ne\g_0H^V\subseteq W_0/\g_0
 \Longrightarrow H^V\cap(N/\g)\ne0 .
\end{align*}
Thus $\soc(W/\g)=N/\g$. By \eqref{pair} and degree,
\[
 \langle N,D(E)\rangle=-\int(\diver N)E=0,\qquad
 \langle {\mathsf{Eu}},Y_i\rangle=\langle Y_i,Y_j\rangle
 =\langle {\mathsf{Eu}},{\mathsf{Eu}}\rangle=0 .
\]
It remains to compute the invariants modulo $N$. The normalizer
is graded, so we can take $Y$ homogeneous. Suppose $[V,Y]\subseteq N$
and $\deg Y>0$. The only summand of $N$ with nonzero defect is
$\F{\mathsf{Eu}}$. Thus every component outside the paired diagonal
has all its coordinate derivatives zero by \eqref{derivdefect}.
Its positive degree forces it to vanish. We obtain
\begin{align*}
 H_{[a,Y]}&\in\F H_{{\mathsf{Eu}}}\quad(a\in V),\\
 H_Y(\xx i,\xx j)&=H_Y(\dd i,\dd j)=0,\qquad
 H_Y(\xx i,\dd j)=\delta_{ij}h_i'.
\end{align*}
For $a$ outside the $i$-th pair the cross equations give
\[
 a h_i'=(-1)^{|a|}(\xx i\dd i-\dd i\xx i)\alpha_Y(a)=0.
\]
For $a$ in the $i$-th pair choose $j\ne i$. The two diagonal
entries of $H_{[a,Y]}$ belonging to $i$ and $j$ are equal, and
\eqref{derivdefect} gives the same sign on both. Hence
$a h_i'=a h_j'=0$ in this case as well. Each $h_i'$ is therefore
constant and vanishes by positive degree. Also
$a(\diver Y)=\diver[a,Y]\in\F$ for every $a\in V$. It follows that
\begin{align*}
 H_Y=0,\quad V(\diver Y)\subseteq\F
 &\Longrightarrow Y=D(f)+\sum_i c_iY_i,\quad \Delta f\in A_0+A_1\\
 &\Longrightarrow Y\in D(A_3)+N .
\end{align*}
For the last implication write $f=\sum f_j$ by degree. Only
$\Delta f_3$ can contribute to the linear part, so $f-f_3\in E$.
Conversely $[V,D(A_3)]\subseteq D(A_2)\subseteq N$ and
$[V,W_0]\subseteq\g$. The degrees $1,0$ are distinct.
\end{proof}

\subsection{The layers of the vector field module}
The lower-degree summand in \eqref{invar} will generate one simple
module. The other summand belongs to a Hamiltonian subquotient.

\begin{lemma}\label{hamcentral}
Inside $N^\perp/N$ the submodule
$\calH=(D(M)+N)/N$ is simple, isomorphic to $\Pi\g$, and
nondegenerate for the induced pairing.
\end{lemma}

\begin{proof}
Equations \eqref{pair} and \eqref{normform} imply
\[
 \langle N,D(M)\rangle=-\int(\diver N)M=0,\qquad
 D(M)\cap N=D(E),\qquad
 \calH\simeq\Pi(M/E)\simeq\Pi\g .
\]
For homogeneous $f,h\in M$,
\begin{align*}
 \langle D(f),D(h)\rangle
 &=-\int(\diver D(f))h=-2(-1)^{|f|}\int(\Delta f)h,\\
 \{f\in M:\langle D(f),D(M)\rangle=0\}
 &=\{f\in M:\Delta f\in M^\perp\}=E,\\
 \calH\cap\calH^\perp&=(D(E)+N)/N=0 .
 \qedhere
\end{align*}
\end{proof}

Let $\calP$ be the submodule generated in $W/N$ by $(W_0+N)/N$.
For $Y\in W_0$, $\diver Y$ is constant, so $Y$ is orthogonal to
$D(M)$ by \eqref{pair}. It is orthogonal to ${\mathsf{Eu}},Y_i$ by degree.
It follows that $\calP\subseteq N^\perp/N$ and
$\calP\perp\calH$.

\begin{proposition}\label{central}
The module $\calP$ is simple and
\begin{equation}\label{decomp}
 N^\perp/N=\calP\ \mathbin{\perp}\ \calH=\soc(W/N).
\end{equation}
\end{proposition}

\begin{proof}
Write $G_0=(W_0+N)/N$ and $G_1=(D(A_3)+N)/N$.
By \eqref{invar}, $(W/N)^V=G_0\oplus G_1$. On $G_1$ take
representatives of degree one. Their divergences are well defined
since $\diver N\subseteq\F$ and $\diver W_1\subseteq A_1$. The kernel
on $D(A_3)$ is $D(Z_3)=D(A_3)\cap N$, and $\Delta A_3=A_1$ by
the primitives in Lemma~\ref{derived}. Hence by Lemma~\ref{matrix},
\[
 G_0=W_0/N_0,\quad \dim G_0=2n^2-1,\qquad
 G_1\xrightarrow[\sim]{\diver} A_1,\quad \dim G_1=2n.
\]
Thus $G_0,G_1$ are simple and $G_0\not\simeq G_1$. Hence
\begin{align*}
 0\ne H\le W/N &\Longrightarrow 0\ne H^V\subseteq G_0\oplus G_1\\
 &\Longrightarrow G_0\subseteq H\ \text{or}\ G_1\subseteq H\\
 &\Longrightarrow\calP\subseteq H\ \text{or}\ \calH\subseteq H .
\end{align*}
Here $u(\g)G_1=\calH$ by Lemma~\ref{hamcentral}, as $G_1$
is nonzero and contained in $\calH$. In particular, a nonzero
submodule of $\calP$ must contain $\calP$, since
$\calP\cap\calH\subseteq\calH^\perp\cap\calH=0$. This proves
simplicity of $\calP$.

To compute the pairing put
\[
 H_i=x_i\xx i,\qquad
 D_i(f)=(\xx i f)\dd i+(-1)^{|f|}(\dd i f)\xx i .
\]
For $f,h\in C$ and $i\ne j$, \eqref{pair} gives
\begin{align}
 X_i(f)&=[H_i,D(f)]=D(H_i f)-D_i(f),\qquad [X_i(f)]\in\calP,\label{commw}\\
 \diver X_i(f)&=H_i(\diver D(f))-D(f)(1)=0,\notag\\
 \langle X_i(f),D(H_jh)\rangle&=\langle D(H_if),X_j(h)\rangle
       =\langle D_i(f),D_j(h)\rangle=0 .\notag
\end{align}
Thus
\begin{align*}
 \langle X_i(f),X_j(h)\rangle
 &=-\langle D(H_i f),D(H_j h)\rangle\\
 &=2(-1)^{|f|}\int(\Delta H_i f)H_j h .
\end{align*}
Take $f=\Delta a$, $h=\Delta b$ for
\[
 a=x_1^2x_2^2x_3^2\xi_1\xi_2\xi_3,\qquad
 b=\prod_{i=1}^3x_i^{p-2}\prod_{i=4}^n x_i^{p-1}\,\xi_1\cdots\xi_n .
\]
Both $a,b$ belong to $M$. Since $|f|=|\Delta_1a|=\bar0$ and
$[\Delta,H_i]=\Delta_i$, integration by parts gives
\begin{align*}
 \langle X_1(f),X_2(h)\rangle
 &=2\int(\Delta_1\Delta a)H_2\Delta b
 =-2\int(\Delta_1a)\Delta(H_2\Delta b)\\
 &=-2\sum_{l\ne2}\int(\Delta_1a)(\Delta_2\Delta_l b).
\end{align*}
The exterior supports are $\{2,3\}$ and $[n]\setminus\{2,l\}$.
They are disjoint precisely when $l=3$. With left derivatives,
\[
 \Delta_1 a=2x_1x_2^2x_3^2\xi_2\xi_3,\qquad
 \Delta_2\Delta_3 b=-(p-2)^2x_1^{p-2}(x_2x_3)^{p-3}
              \xi_1\prod_{i=4}^n x_i^{p-1}\xi_i .
\]
Their product is $-2(p-2)^2t$, so
$\langle X_1(f),X_2(h)\rangle=4(p-2)^2\ne0$.
The pairing on $N^\perp/N$ is nondegenerate since
$(N^\perp)^\perp=N$. The nonzero pairing just computed and
simplicity give $\calP\cap\calP^\perp=0$. Thus
\begin{align*}
 N^\perp/N&=(\calP\oplus\calH)\perp D',\\
 D'\ne0&\Longrightarrow\calP\subseteq D'\ \text{or}\ \calH\subseteq D'
 \Longrightarrow D'\cap(\calP\oplus\calH)\ne0 ,
\end{align*}
a contradiction. Hence $\soc(W/N)=\calP\oplus\calH=N^\perp/N$.
\end{proof}

\begin{theorem}\label{Wseries}
The radical series of the vector field module is
\begin{equation}\label{wseries}
 W\supset\g^\perp\supset N^\perp\supset N\supset\g\supset0 .
\end{equation}
The reverse series is its socle series.
\end{theorem}

\begin{proof}
From \eqref{soc2}, \eqref{decomp} and the perfect pairing,
\begin{align*}
 (\soc W,\soc^2 W,\soc^3W)&=(\g,N,N^\perp),\\
 (\rad W,\rad^2 W,\rad^3W)&=(\g^\perp,N^\perp,N).
\end{align*}
By \eqref{normform},
\[
 \g N\subseteq\g,\qquad N\cap\soc W=\soc N=\g,\qquad
 N/\g\simeq\Pi(E/C)\oplus\F\bar {\mathsf{Eu}}\oplus\bigoplus_i\F\bar Y_i .
\]
Consequently
\[
 \rad N\subseteq\g,\qquad \rad N=0\ \Longrightarrow\ N=\soc N=\g,
 \qquad N/\g\simeq\calQ\ne0 .
\]
It follows that
\[
 \rad^4 W=\rad N=\g,\quad\rad^5 W=\rad\g=0,\qquad
 \soc^j W=(\rad^j W)^\perp=\rad^{5-j}W .
 \qedhere
\]
\end{proof}

The lowest principal degree of $\calP$ is zero, with
$\calP_0=W_0/N_0$. The pairing on $W$ couples degree $r$ with
degree $m-2-r$. By Proposition~\ref{central},
\[
 \calP_{m-2}\simeq\Pi^{n+1}(W_0/N_0)^*.
\]
In the matrix description of Lemma~\ref{matrix}, take the functional
$\ell$ extracting the $(1,1)$-entry of the lower symmetric block.
It has parity one. The positive odd upper blocks cannot produce a
lower block. For $i<j$, the action of $D(x_i\xi_j)$ on a lower
symmetric matrix $K$ is $E_{ji}K+KE_{ij}$, whose $(1,1)$-entry
vanishes. Since $\xi_1\xx1$ has weight $2\eps_1$, the functional
$\ell$ is a highest vector of weight $-2\eps_1$. Thus $L_2=\Pi^n\calP$
has an even highest vector in degree $-1$ of $K_1$. In particular
its inducing module is $\Pi(W_0/N_0)^*$, so that
\[
 U_2\simeq\Pi(W_0/N_0)^*,\qquad L_2\simeq L\big(\Pi(W_0/N_0)^*\big).
\]
The other middle summand $\Pi^n\calH\simeq\Pi L_1$ has highest
degree $-2$, since the highest degree in $\g$ is $m-5$ and
$\diver$ on $D(M)$ followed by $D$ lowers vector field degree by two.

The pairing identifies $\g^\perp/N^\perp$ with
$\Pi^{n+1}(N/\g)^*$. Substitution in \eqref{K1} gives the second
column of \eqref{layers}. Finally
\[
 \dim\calP=2nd-2\dim N-\dim\g
           =2nd-3\dim\g-2(2^n+n+3),
\]

which yields the formula for $\ell_2$ in \eqref{sizes}.

The factor of highest weight $-2\eps_1$ also provides a link
between the vector field module and the two-forms studied below.
We first construct the relevant quotient of $K_2$ inside a parity
change of $W$.
Write $N'=N\cap\ker\diver$ and $J=u(\g)(N^\perp)_{m-2}$.
Since $\diver D(q)=-2$ and $\diver {\mathsf{Eu}}=\diver Y_i=0$, we have
$N'/\g\simeq\calQ'$.

\begin{proposition}\label{third}
One has $J=N^\perp\cap\ker\diver$.
There is a proper quotient $K_2\twoheadrightarrow\Pi^n J$ whose
radical layers, starting at the head, are
\[
 L_2,\qquad \Pi^n\calQ',\qquad L_1,\qquad
 \dim\calQ'=2^n+n+2.
\]

The reverse filtration is the socle series of $\Pi^n J$.
\end{proposition}
\begin{proof}
Put $B'=N+D(A)$. Since $N$ contains $W_{-1}$, perfection of
the pairing between $W_{-1}$ and $W_{m-1}$ gives
$(N^\perp)_{m-1}=0$. Also $N_{m-2}=0$ by $E_m=0$ and
\eqref{normform}, and $\calH_{m-2}=0$ since $M_m=0$.
By \eqref{decomp} and \eqref{pair},
\begin{align*}
 (N^\perp)_{m-1}&=0,\qquad
 (N^\perp)_{m-2}\simeq\calP_{m-2}\simeq\Pi^n U_2,\\
 \diver (N^\perp)_{m-2}&\subseteq E_{m-2}=\F\Delta t,\qquad
 \Hom_{\g_0}(\calP_{m-2},\F\Delta t)=0,\\
 \g_{>0}(N^\perp)_{m-2}&=0,\qquad
 K_2\twoheadrightarrow\Pi^nJ,\qquad J\subseteq N^\perp\cap\ker\diver=(B')^\perp .
\end{align*}
Both $J^\perp$ and $B'$ are graded. If $J^\perp/B'\ne0$, choose a homogeneous $0\ne\bar Y\in(J^\perp/B')^V$.
For $\deg Y>0$ the paired-entry calculation after \eqref{derivdefect}
gives
\[
 [V,Y]\subseteq B'\ \Longrightarrow\
 H_{[a,Y]}\in\F H_{{\mathsf{Eu}}}\ (a\in V)
 \ \Longrightarrow\ H_Y=0
 \ \Longrightarrow\ Y\in D(A)+\sum_i\F Y_i\subseteq B' .
\]
Also
\[
 W_{-1}\subseteq B',\qquad
 (J^\perp)_0\subseteq ((N^\perp)_{m-2})^\perp\cap W_0=N_0 .
\]
This excludes every degree of $J^\perp/B'$, so $J=(B')^\perp$.
Since $N\subseteq N^\perp$, we have $J\cap N=N'$.
Under projection to $N^\perp/N$ the generators of $J$ map onto
$\calP_{m-2}$, whence
\[
 J/N'\simeq(J+N)/N=u(\g)\calP_{m-2}=\calP.
\]
The simple head of $K_2$ gives a unique maximal submodule in
its nonzero quotient $\Pi^nJ$. Hence $\rad J=N'$.
Next $N'/\g$ is nonzero and trivial, whereas
$\soc N'=\soc J=\g$ since $\g\subseteq N'\subseteq J\subseteq W$.
Thus $\rad N'$ is contained in $\g$ and cannot be zero, as that
would make $N'$ semisimple. We conclude that
\[
 \rad N'=\g,\qquad \soc(J/\g)=(J/\g)\cap\soc(W/\g)=N'/\g .
\]
Finally $B'=D(A)\oplus\F{\mathsf{Eu}}\oplus\bigoplus_i\F Y_i$
has dimension $d+n$. Therefore $\dim J=2nd-(d+n)<(2n^2-1)d
=\dim K_2$, proving that the quotient is proper.
\end{proof}

\section{Differential forms and the higher weights}\label{forms}
For the other weights we pass to dual modules. The differential
between consecutive spaces of forms gives both a submodule of its
target and a quotient of its source. We shall identify the two
end layers in this way and then determine the module between them.

\subsection{The quotient complex}
We use differential forms with parity reversed on the differentials.
All spaces of negative form degree are understood to be zero. Put
\[
 \Omega^\bullet=A\otimes\Lambda(u_1,\ldots,u_n)
                   \otimes\F[v_1,\ldots,v_n],\qquad
 u_i=\mathrm d x_i,\quad v_i=\mathrm d\xi_i,\qquad
 \mathrm d=\sum_i (u_i\xx i+v_i\dd i).
\]
Here $\mathrm d$ is odd, the $u_i$ are odd and the $v_i$ even.
All variables and differentials have total degree one. Form degree
counts the differentials only. For homogeneous $X$ write $x=|X|$.
Contraction $\iota_X$ has parity $x+1$, is zero on $A$ and
$\iota_X\mathrm d f=Xf$. The Lie derivative
$\mathcal L_X=[\iota_X,\mathrm d]$ satisfies
\begin{equation}\label{cartan}
 [\mathcal L_X,\mathrm d]=0,\qquad
 [\mathcal L_X,\iota_Y]=\iota_{[X,Y]} .
\end{equation}
Indeed $\Lie_X a=Xa$ and $\Lie_X\dif a=(-1)^x\dif(Xa)$.
Both sides of the second identity vanish on $A$, while on $\dif a$
the left hand side is
\[
 X(Ya)-(-1)^{x(|Y|+1)+x}Y(Xa)=[X,Y]a.
\]
Since $A$ and $\dif A$ generate the algebra of forms, this proves
\eqref{cartan}. For even $X$, $\Lie_X^p$ is a derivation. It agrees
with $\Lie_{X^{[p]}}$ on the same generators, so the action is restricted.

Put $\sigma=\sum_i u_iv_i$ and $\lambda=\sum_i x_i v_i$.
Then $\mathrm d\lambda=\sigma$ and
$\iota_{D(f)}\sigma=(-1)^{|f|}\mathrm d f$.
Consequently $\mathcal L_X\sigma=0$ for $X\in\g$ and we may use
\[
 B_k=\Omega^k/\sigma\Omega^{k-2}=A\otimes P_k,\qquad
 P_k=(B_k)_{\mathrm{constant\ coefficients}} .
\]
We write
\[
 U=u_1\cdots u_n,\quad \wh i=(-1)^{i-1}u_1\cdots\widehat{u_i}\cdots u_n .
\]
Here $B$ without an index denotes $\Delta A$. Multiplication by
$\sigma$ is odd and increases form degree by two. In taking tensor
products of the one-variable complexes the signs are determined by
parity. Each factor splits into its cohomology and two-term
contractible summands. For the $i$-th pair the map
$h\mapsto u_iv_ih$ from $\F[v_i]$ to $u_i\F[v_i]$ is injective,
with cokernel spanned by $u_i$. The only class surviving the
tensor product is represented by $U$ over $A$. Hence
\begin{equation}\label{koszul}
 \ker(\sigma:\Omega^k\to\Omega^{k+2})
   =\sigma\Omega^{k-2}\oplus[k=n]AU.
\end{equation}
For $\dif$ the arrows $x_i^a\mapsto a x_i^{a-1}u_i$,
$1\le a<p$, leave the classes of $1$ and $x_i^{p-1}u_i$.
The arrows $\xi_i v_i^a\mapsto v_i^{a+1}$ for $a\ge0$ leave only
$1$. Tensoring gives
\begin{equation}\label{ordinary}
 H^\bullet(\Omega,\mathrm d)=
 \Lambda([\alpha_1],\ldots,[\alpha_n]),\qquad
 \alpha_i=x_i^{p-1}u_i .
\end{equation}

For $0\le k\le p$ define
\begin{equation}\label{bar}
 \bb_k=B_k\Big/\Big([k=n]AU+[k=p]\sum_{i=1}^n A v_i^p\Big)
        = A\otimes\bp_k .
\end{equation}
The indicated summands have zero intersection with each other
and with $\sigma\Omega^{k-2}$ by their bidegrees in $u,v$.
We denote the projection $B_j\to\bb_j$ by $q_j$ and the projected
differential by $\bar d$. The complex stops at degree $p$.
All contractions below are performed on representatives in
$\Omega^\bullet$ before projection, since
$\iota_{D(f)}\sigma=(-1)^{|f|}\dif f$ need not be divisible by $\sigma$.

\begin{lemma}\label{dvol}
The quotients \eqref{bar} are $\g$-modules, and the odd maps
$\bar d:\bb_k\to\bb_{k+1}$, $k<p$, form a complex.
For $a\in A$ put $\delta a=\sum_i(\dd i a)\wh i$. Then
\begin{align}
 \dif(aU)&=(-1)^{|a|+1}\sigma\delta a,
 &\dif\delta a&\equiv(-1)^{|a|+1}(\Delta a)U\pmod\sigma,\label{deltaform}\\
 \Lie_X U&=\sigma\rho_X,\qquad \dif\rho_X\in\sigma\Omega^{n-3},
 &\Lie_X v_i^p&=0 .\label{linv}
\end{align}
\end{lemma}
\begin{proof}
For $i<j$ put $U_{ij}=(-1)^{i+j-3}u_1\cdots\widehat{u_i}
\cdots\widehat{u_j}\cdots u_n$. Then
\[
 u_i\wh j=\delta_{ij}U,\quad
 u_j U_{ij}=\wh i,\quad u_i U_{ij}=-\wh j,\quad
 \sigma U_{ij}=v_j\wh i-v_i\wh j .
\]
Consequently
\begin{align*}
 \sigma\delta a&=(-1)^{|a|+1}\sum_i v_i(\dd i a)U,\\
 \dif\delta a&=(-1)^{|a|+1}(\Delta a)U
     +\sum_{i<j}(\dd j\dd i a)(v_j\wh i-v_i\wh j).
\end{align*}
For $X=D(f)$, $\Lie_X u_i=-\dif(\dd i f)$, whence
\[
 \Lie_X U=-\sum_i\dif(\dd i f)\wh i=-\dif\delta f\in\sigma\Omega^{n-2}
 \quad(\Delta f=0).
\]
Thus $\sigma\dif\rho_X=-\dif\Lie_XU=0$. Apply \eqref{koszul} in
degree $n-1$. Finally,
\[
 \Lie_X v_i^p=p v_i^{p-1}\Lie_X v_i=0,\quad
 \dif(\sigma\eta)=-\sigma\dif\eta,\quad
 \dif(AU)\subseteq\sigma\Omega^{n-1},\quad\bar d^2=0 .
 \qedhere
\]
\end{proof}

\subsection{The inducing modules and the simple images}

Let $a_j=0$ for $j<0$. For $0\le j\le p$ put
\begin{equation}\label{arec}
 a_j=[s^j]\frac{(1+s)^n}{(1-s)^n}-a_{j-2}-[j=n]-n[j=p].
\end{equation}

\begin{lemma}\label{fibre}
For $0\le k\le p$, $\bp_k$ is simple over $\g_0$ and
$\dim\bp_k=a_k$. With $U_k=\Pi^k\bp_k^*$ one has
\begin{equation}\label{induced}
 \bb_k\simeq K(\Pi^n\bp_k),\qquad
 \Pi^k\bb_k^*\simeq K(U_k).
\end{equation}
For $k<p$ a highest vector of $U_k$ is the shifted coefficient
functional of $v_1^k$. For $k=p$ use $v_1^{p-1}v_2$.
\end{lemma}
\begin{proof}
Write $R_v=\F[v_1,\ldots,v_n]$, $K=\operatorname{Frac} R_v$. The odd
linear fields give
\[
 \Lie_{D(\xi_i\xi_j)}=C_{ij},\quad
 C_{ij}=v_i\partial_{u_j}-v_j\partial_{u_i},\qquad
 -\Lie_{D(x_i^2/2)}=T_i=u_i\partial_{v_i}.
\]
Let $0\ne H\le\bp_k$, $0\ne w=\sum_{a=0}^s w_a\in H$ with
$\deg_u w_a=a$, $[w_s]\ne0$. Choose polynomial representatives
for the $w_a$. If $s>0$, make the following change of basis over
$K$ on the exterior algebra of the $u_i$ before taking any quotient.
In particular no $v_i$ is inverted in the quotient by the powers.
In the basis $\sigma,u_2,\ldots,u_n$ we have
\[
 u_1=v_1^{-1}(\sigma-\sum_{j>1}v_j u_j),\qquad
 C_{1j}(\sigma)=0,\quad C_{1j}(u_l)=v_1\delta_{jl}\quad(j,l>1).
\]
For $J\subseteq\{2,\ldots,n\}$, $|J|=s$, put $C_J=\prod_{j\in J}C_{1j}$.
Then
\begin{align*}
 w_s&=\sigma\eta+\sum_{|J|=s}a_Ju_J,\qquad a_J\in K,\\
 C_J w&=C_J w_s=\pm v_1^s a_J\in R_v,\\
 (\forall J,\ a_J=0)&\Longrightarrow \sigma w_s=0
 \Longrightarrow w_s\in\sigma\Omega^{k-2}+[k=n]\F U
 \Longrightarrow [w_s]=0
\end{align*}
by \eqref{koszul}. In particular $s\le n-1$. Thus some $s$-fold contraction is nonzero in $R_v$.

For $s>0$ and $k=p$ apply the first $s-1$ contractions of this
product to $w$. The resulting polynomial is $b_0+\sum_i b_i u_i$,
where $b_0$ can come from $w_{s-1}$. Every last contraction kills
$b_0$. If all
last contractions vanished modulo powers, then
\begin{align*}
 F_{ij}&=C_{ij}\Big(\sum_a b_a u_a\Big)=v_i b_j-v_j b_i
          =\sum_a c_{ij,a}v_a^p,\\
 v_l F_{ij}-v_j F_{il}+v_i F_{jl}&=0\qquad(i,j,l\text{ distinct}),\\
 c_{ij,a}&=[v_l v_a^p](v_l F_{ij}-v_j F_{il}+v_i F_{jl})=0.
\end{align*}
Here $n\ge3$ permits $l\ne i,j$. This contradicts $F_{ij}\ne0$ for
some pair. Including $s=0$, we have
\[
 0\ne H\cap \mathcal V_k,\qquad
 \mathcal V_k=\Span\{v^\alpha:\alpha\in\mathcal A_k\},\qquad
 \mathcal A_k=\{\alpha:|\alpha|=k,\ 0\le\alpha_i<p\}.
\]

On pure $v$-monomials the linear Hamiltonian $D(x_j\xi_i)$ acts
as $E'_{ij}=v_i\partial_{v_j}$ for $i\ne j$. Thus $H\cap\mathcal V_k$
is stable under these operators. Put
$w(\alpha)=\sum_j j\alpha_j$. The nonzero images for fixed $i,j$ are distinct monomials.
\begin{align*}
 E'_{ij}v^\alpha&=\alpha_j v^{\alpha+e_i-e_j}
     &&(\alpha_i<p-1,\ \alpha_j>0),\\
 w(\alpha+e_i-e_j)&=w(\alpha)+i-j<w(\alpha)&& (i<j),\\
 v^\alpha\in\bigcap_{i<j}\ker E'_{ij}
 &\Longleftrightarrow
     (\alpha_j>0\Rightarrow \alpha_i=p-1\text{ for all }i<j),\\
 \mathcal V_k\cap\bigcap_{i<j}\ker E'_{ij}
 &=\F m_k,\qquad
 m_k=\begin{cases}v_1^k&k<p,\\v_1^{p-1}v_2&k=p.\end{cases}
\end{align*}
Choose a longest product of the $E'_{ij}$ with $i<j$ acting
nontrivially on a vector of $H\cap\mathcal V_k$. Such a product
exists because each step strictly decreases $w(\alpha)$. Its image
belongs to the common kernel, so $m_k\in H$. For $\alpha,\beta\in\mathcal A_k$,
$\alpha\ne\beta$, choose $\alpha_i<\beta_i$, $\alpha_j>\beta_j$. Then
\[
 \alpha'=\alpha+e_i-e_j\in\mathcal A_k,\quad
 \|\alpha'-\beta\|_1=\|\alpha-\beta\|_1-2,\qquad
 v^{\alpha'}=\alpha_j^{-1}E'_{ij}v^\alpha .
\]
Hence $\mathcal V_k\subseteq H$. For $|I|+|\alpha|=k$,
\begin{align*}
 \Big(\prod_{i\in I}T_i\Big)(v^\alpha\prod_{i\in I}v_i)
   &=\pm\prod_{i\in I}(\alpha_i+1)\,u_Iv^\alpha,\\
 \prod_{i\in I}(\alpha_i+1)=0
 &\Longrightarrow k=p,\ I=\{i\},\ \alpha=(p-1)e_i,\\
 u_i v_i^{p-1}&=-\sum_{j\ne i}u_jv_j v_i^{p-2}\pmod{\sigma}.
\end{align*}
All terms on the right in the last line already belong to $H$,
since $2u_jv_jv_i^{p-2}=T_j(v_j^2v_i^{p-2})$ for $j\ne i$.
Thus the exceptional monomial also lies in $H$ and $H=\bp_k$.

Let $\Omega^j_0$ be the constant forms. A basis element with
$i$ exterior variables has $k-i$ polynomial variables counted with
multiplicity. To count the relations, apply \eqref{koszul} in
degree $k-2$. Since $k-2<p$, only the volume class can occur in
the kernel besides the multiples of $\sigma$. Therefore
\begin{align*}
 \dim\Omega^k_0&=\sum_{i=0}^{\min(k,n)}\binom ni\binom{n+k-i-1}{k-i},\\
 \dim\sigma\Omega^{k-2}_0
 &=\dim P_{k-2}-[k-2=n]=a_{k-2},\\
 \dim\bp_k&=\dim\Omega^k_0-a_{k-2}-[k=n]-n[k=p]=a_k .
\end{align*}
The action of a field of principal degree $j$ raises coefficient
degree by $j$, both on coefficients and on each differential
by \eqref{cartan}. Thus $\g_{>0}$ kills the degree-$m$ coefficient
space and kills the dual of the constant coefficient space in
$\bb_k^*$. Translations kill each constant differential. With $w^*$
extended by zero on the positive coefficient degrees and $\partial^\nu=
\partial_x^\alpha\partial_{\xi_I}$,
\begin{align*}
 \g_{>0}(t\bp_k)&=0=\g_{>0}(\bp_k^*),\\
 \partial^\nu(t w)&=\pm\prod_i\frac{(p-1)!}{(p-1-\alpha_i)!}
             x^{(p-1)\one-\alpha}\xi_{I^c}w,\\
 \partial^\nu w^*&=\pm\alpha!\,(x^\alpha\xi_I)^*\otimes w^*,\\
 u(V)t\bp_k&=\bb_k,\qquad u(V)\bp_k^*=\bb_k^*,\\
 \dim K(\Pi^n\bp_k)&=d a_k=\dim\bb_k=\dim K(U_k).
\end{align*}
The inclusions $t\bp_k\hookrightarrow\bb_k$ and
$\bp_k^*\hookrightarrow\bb_k^*$ now induce surjections
$K(\Pi^n\bp_k)\to\bb_k$ and $K(U_k)\to\Pi^k\bb_k^*$, respectively.
The dimension equalities make both isomorphisms. To identify the
highest vector of the second inducing module, observe that neither
a multiple of $\sigma$ nor any of the extra relations in \eqref{bar}
has a nonzero coefficient at $m_k$. The functional $[m_k]$ is
therefore well defined. On the constant fibre,
\[
 [m_k]\Lie_{D(x_i x_j)}w=0,\qquad
 [m_k]\Lie_{D(x_i\xi_j)}w=[m_k]v_j\partial_{v_i}w_{0}=0\quad(i<j).
\]
The odd fields create a $u$. For $k=p$ the only possible even
predecessor is $v_1^p$, with zero derivative. Therefore
\[
 \operatorname{wt}(\Pi^k m_k^*)=
 \begin{cases}-k\eps_1& k<p,\\-(p-1)\eps_1-\eps_2&k=p,\end{cases}
 \qquad |\Pi^k m_k^*|\equiv k\pmod 2 .\qedhere
\]
\end{proof}

For $k=1$, $\iota_{(-)}\sigma$ identifies $V$ with $P_1$,
and the odd pairing on translations gives $U_1=\Pi P_1^*\simeq V$.
For $k=2$ the compatibility with the earlier $U_2$ will follow from
\eqref{phiker}. We write $L_p=L(U_p)$ for the terminal constituent.

We now turn from the action of $\g_0$ on constant forms to
the action of $\g$ on the image of the differential.
Write $I_k=\bar d\,\bb_{k-1}$ for $1\le k\le p$, and $I_0=0$.

\begin{proposition}\label{top3}
For $3\le k\le p$,
\[
 I_k=\soc\bb_k\ \text{is simple},\qquad
 L_k=\Pi^k I_k^*,\qquad \soc K_{k-1}=L_k .
\]
In particular $\rad\bb_{k-1}=\ker\bar d$.
\end{proposition}
\begin{proof}
Since $V$ differentiates just the coefficients,
$(\bb_k)^V=\bp_k$. Moreover every constant monomial of positive
form degree has a primitive with linear coefficients, since
\[
 \dif(x_iw')=u_iw',\qquad \dif(\xi_iw')=v_iw'
\]
for each constant monomial $w'$. Projecting these equalities gives
$\bp_k\subseteq I_k$, so $I_k^V=\bp_k$. If $0\ne H\le I_k$, the
nilpotent augmentation ideal of $u(V)$ gives $H^V\ne0$.
The space $H^V$ is $\g_0$-stable because $[\g_0,V]\subseteq V$.
Lemma~\ref{fibre} therefore gives
\[
 H^V=\bp_k,\qquad u(\g)\bp_k\subseteq H\subseteq I_k.
\]
It remains to prove the last inclusion is an equality for
$H=u(\g)\bp_k$. By \eqref{induced}, $t\bp_{k-1}$ is a simple
$\g_0$-module generating $\bb_{k-1}$. It suffices to show that
$u(\g)\bp_k$ meets its image under $\bar d$ nontrivially.
To prove generation by constants, choose
\begin{align*}
 f&=x_2^3 x_3\xi_1\prod_{i=4}^n x_i^{p-1},&
 g&=x_1^3 x_3^{p-2}\xi_2\prod_{i=4}^n\xi_i,&
 h&=x_1^{p-1}x_2^{p-2}\xi_3 .
\end{align*}
Explicit primitives in $M$ give
\[
 f=\Delta(x_3\xi_3 f/2),\qquad
 g=\Delta(x_3\xi_3 g/(p-1)),\qquad
 h=\Delta(x_2\xi_2 h/(p-1)).
\]
Set $X=D(f)$, $Y'=D(g)$, $Z'=D(h)$,
$w=v_1^{k-1}v_2$. In ordinary forms put
\[
 \beta=\iota_X\Lie_{Y'}\Lie_{Z'}w,\qquad
 \dif\beta=\Lie_X\Lie_{Y'}\Lie_{Z'}w .
\]
The coefficient degree is
\[
 \deg_A\beta=\deg f+\deg g+\deg h-5
 =5+(n-3)(p-1)+(p+n-1)+(2p-2)-5=np=m .
\]
The equality for $\dif\beta$ follows from \eqref{cartan}, since
$X$ is even and $\dif w=0$. We calculate the terms which can
survive the projection. Write $a_i=\xx i a$ and
$a_{ij}=\xx j\xx i a$ in this calculation, and let a subscript
$[j]$ denote the component of $u$-degree $j$. With coefficients
on the left we have
\[
 T_g=(\Lie_{Y'}v_1)_{[1]}=-\sum_jg_{1j}u_j,\qquad
 T_h=(\Lie_{Z'}v_1)_{[1]}=-\sum_jh_{1j}u_j .
\]
Each Lie derivative increases $u$-degree by at most one. To obtain
two $u$'s, the two Lie derivatives must act on distinct factors
of $w$, and the contraction must act on an unchanged $v$.
Since $\iota_X v_1=f_1=0$, that factor is $v_2$. Moving the odd
coefficient $f_2$ to the left cancels the sign of passing the odd
contraction through $T_gT_h$. It follows that
\[
 \beta_{[2]}=(k-1)(k-2)f_2 T_g T_h v_1^{k-3}.
\]
Now $g_{12}=0$ and $h$ is odd. Thus
\begin{align*}
 f_2&=3x_2^2x_3\xi_1\prod_{i\ge4}x_i^{p-1},\\
 g_{11}&=6x_1x_3^{p-2}\xi_2\prod_{i\ge4}\xi_i,\qquad
 h_{12}=(p-1)(p-2)x_1^{p-2}x_2^{p-3}\xi_3,\\
 [u_1u_2v_1^{k-3}]\beta
 &=-(k-1)(k-2)f_2g_{11}h_{12}\\
 &=(-1)^{n-2}18(k-1)(k-2)(p-1)(p-2)t .
\end{align*}
Only $u_3v_3$ in $\sigma$ can contribute to the following coefficient,
since every term in $\beta_{[2]}$ has $v$-part $v_1^{k-3}$.
Moving $u_3$ through $t$ gives the sign $(-1)^n$. Consequently
\begin{equation}\label{witness}
 [u_1u_2u_3v_3v_1^{k-3}](\sigma\beta)
 =18(k-1)(k-2)(p-1)(p-2)t\ne0 .
\end{equation}
Here $p>3$ and $1\le k-2<k-1\le p-1$.

We check separately that the differential survives projection.
Since $A_m=\F t$, write $\sigma\beta=t\eta$ for a constant form
$\eta$. By \eqref{witness}, $\eta_{[3]}\ne0$. In
$\sigma\dif\beta=-\dif(t\eta)$ the coefficient of the monomial
obtained from $t$ by omitting $\xi_j$ is $(-1)^j v_j\eta$.
In particular
\[
 (\sigma\dif\beta)_{[3]}\ne0,\qquad
 \sigma^2=0,\quad \sigma U=0,\quad
 \sigma\Big(\sum_i A v_i^p\Big)\subseteq \Omega^\bullet_{[1]} .
\]
Indeed multiplication by $v_j$ is injective on ordinary forms.
Thus $\dif\beta$ cannot belong to the kernel of the projection
$\Omega^k\to\bb_k$, even for $k=n=p$. Writing $\bar\beta$ for the
image of $\beta$, we obtain
\[
 0\ne\bar d\bar\beta\in
 (u(\g)\bp_k)\cap\bar d(t\bp_{k-1}).
\]
The space $\bar d(t\bp_{k-1})$ is a nonzero image of the simple module
$\Pi(t\bp_{k-1})$ under an even $\g_0$-map. Hence it lies in
$u(\g)\bp_k$. Applying $u(\g)$ to this inclusion gives
\[
 I_k=\bar d\big(u(\g)t\bp_{k-1}\big)
     =u(\g)\bar d(t\bp_{k-1})=u(\g)\bp_k .
\]
This proves simplicity. The differential is odd, so it induces
an even isomorphism $\bb_{k-1}/\ker\bar d\simeq\Pi I_k$.
By Proposition~\ref{rank} and \eqref{induced},
\begin{align*}
 \soc\bb_k&=I_k,& L(U_k)&=\Pi^k(\soc\bb_k)^*=\Pi^k I_k^*,\\
 \bb_{k-1}/\rad\bb_{k-1}&=\bb_{k-1}/\ker\bar d\simeq\Pi I_k,&
 \soc K_{k-1}&=\Pi^{k-1}(\Pi I_k)^*=L_k .
 \qedhere
\end{align*}
\end{proof}

\subsection{Kernels and quotients by exact forms}\label{kernels}
For the calculation of the kernels put
\begin{equation}\label{Hdef}
 \HH_j=\begin{cases}
  \displaystyle\bigoplus_{a=0}^j(\Pi^a\F)^{\oplus\binom na}&0\le j<n,\\
  0& j\ge n,
 \end{cases}
 \quad \FF_j=(\Pi\F)^{\oplus n[j=p-1]},\qquad h_j=\dim\HH_j.
\end{equation}
The action on these spaces is trivial.

We distinguish the cycles in $B_r$ from the kernels after projection.
Write $Z_r^{\mathrm f}=\ker(\dif:B_r\to B_{r+1})$ and
$Y_r=\dif B_{r-1}$. Define the ordinary forms
\[
 e_s=\sum_{\substack{I\subseteq[n]\\|I|=s}}
       \prod_{i\in I}(\xi_i u_i),\qquad
 e_0=1,\quad e_{-1}=0,\qquad \alpha_J=\prod_{j\in J}\alpha_j .
\]
In particular $e_s$ is even. Since the $\xi_i u_i$ commute and square
to zero,
\begin{equation}\label{descent}
 \dif(e_s\alpha_J)=\sigma e_{s-1}\alpha_J,\qquad
 s!\,e_s=e_1^s,\qquad e_1=\lambda-\dif\Big(\sum_i x_i\xi_i\Big).
\end{equation}
The first identity follows by expanding the sum. In particular
it still holds for $s=p$. We use $e_s=e_1^s/s!$ only for $s<p$.

\begin{lemma}\label{below}
For $0\le r<n$, $r<p$, the classes
$[e_{r-|J|}\alpha_J]$ with $|J|\le r$ give an isomorphism
$Z_r^{\mathrm f}/Y_r\simeq\HH_r$.
\end{lemma}
\begin{proof}
For $r=0$, $\ker\dif=\F$. Let $0<r<n$, $r<p$, and put
$H_r'=Z_r^{\mathrm f}/Y_r$. By \eqref{koszul},
\begin{align*}
 \dif\beta=\sigma\gamma
 &\Longrightarrow \sigma\dif\gamma=0
 \Longrightarrow \dif\gamma\in\sigma\Omega^{r-2},\\
 \beta'=\beta+\dif\eta+\sigma\zeta,\quad\dif\beta'=\sigma\gamma'
 &\Longrightarrow \sigma(\gamma'-\gamma+\dif\zeta)=0\\
 &\Longrightarrow \gamma'-\gamma+\dif\zeta\in\sigma\Omega^{r-3}.
\end{align*}
Thus $\partial_r:H_r'\to H_{r-1}'$, $[\beta]\mapsto[\gamma]$,
is well defined. Inductively \eqref{descent} gives
\begin{align*}
 \partial_r[e_{s+1}\alpha_J]&=[e_s\alpha_J]\quad(s+|J|=r-1),
 &\im\partial_r&=H'_{r-1},\\
 [\gamma]=0&\Longrightarrow\gamma=\dif\eta+\sigma\zeta
 \Longrightarrow\dif(\beta+\sigma\eta)=0,\\
 \ker\partial_r&=\Span\{[\alpha_J]:|J|=r\}
 &&\text{by \eqref{ordinary}} .
\end{align*}
Evaluation at $\xi=v=0$ maps these classes to independent
even-coordinate cohomology classes. Hence
\[
 0\longrightarrow\bigoplus_{|J|=r}\F[\alpha_J]\longrightarrow
 H'_r\xrightarrow{\partial_r}H'_{r-1}\longrightarrow0,\qquad
 \dim H'_r=\binom nr+h_{r-1}=h_r .
\]
For $X=D(f)$ and $R_x=\sum_i x_i\xx i$,
\begin{align}
 \Lie_X\lambda
 &=\iota_X\sigma+(-1)^x\dif\iota_X\lambda=\dif\ell_0,\qquad
 \ell_0=(-1)^x(R_x-1)f,\label{ell}\\
 \Lie_X\alpha_i&=(-1)^x\dif(x_i^{p-1}Xx_i)=\dif\ell_i,\qquad
 \ell_i=-Y_i f .\notag
\end{align}
In the algebra of forms modulo $\sigma$, the elements $e_1$,
$\lambda$ and the $\alpha_i$ are closed. Writing $q'=\sum_i x_i\xi_i$,
for $1\le s\le r<p$ we have in this algebra
\[
 s!e_s-\lambda^s
 =(e_1-\lambda)\sum_{j=0}^{s-1}e_1^{s-1-j}\lambda^j
 =-\dif\Big(q'\sum_{j=0}^{s-1}e_1^{s-1-j}\lambda^j\Big).
\]
Thus $[e_s]=[\lambda^s/s!]$. The product of an exact element with
a closed one is exact. By the derivation rule and \eqref{ell}, every
term of $\Lie_X(\lambda^s\alpha_J)$ is therefore exact. This gives
\[
 \g[e_s\alpha_J]=0,\qquad |e_s\alpha_J|\equiv|J|\pmod2,\qquad
 H'_r=\bigoplus_{|J|\le r}\F[e_{r-|J|}\alpha_J]\simeq\HH_r .
 \qedhere
\]
\end{proof}

\begin{lemma}\label{intersect}
For $n\le p$ the volume intersection and the space of relations are
\begin{equation}\label{volker}
 Y_n\cap AU=BU,\qquad
 \{a\in A:\delta a\in Y_{n-1}\}=B+\F z_\varnothing .
\end{equation}
Moreover, for $n\le r<p$,
\begin{equation}\label{above}
 Z_r^{\mathrm f}=Y_r+[r=n]AU .
\end{equation}
\end{lemma}
\begin{proof}
By \eqref{deltaform}, $BU=\dif\delta A\subseteq Y_n$ in $B_n$.
Conversely, \eqref{koszul} gives
\begin{align*}
 aU=\dif\beta+\sigma\gamma
 &\Longrightarrow (-1)^{|a|+1}\sigma\delta a=-\sigma\dif\gamma\\
 &\Longrightarrow\delta a\equiv(-1)^{|a|}\dif\gamma\pmod{\sigma}\\
 &\Longrightarrow (\Delta a)U\in\sigma\Omega^{n-2}\cap AU=0 .
\end{align*}
Thus $Y_n\cap AU\subseteq ZU$. Applying the same calculation to
$a=\Delta h$ and using $\dif\delta h\equiv(-1)^{|h|+1}aU$
gives $\delta B\subseteq Y_{n-1}$.
For $I=\{i_1<\cdots<i_s\}$, $J=I^c$,
\begin{align*}
 z_I U&=\pm\alpha_J\prod_{i\in I}(\xi_i u_i),\\
 \delta z_I&=\prod_{j\in J}x_j^{p-1}\sum_{a=1}^s
       (-1)^{a-1}\xi_{I\setminus\{i_a\}}\wh{i_a}
   =\pm\alpha_J\sum_{a=1}^s\prod_{i\in I\setminus\{i_a\}}(\xi_i u_i).
\end{align*}
The signs in the last sum agree by simultaneous reordering of both
odd lists. Indeed, moving the omitted index from position $a$ in
$I$ and from position $i_a$ in $[n]$ contributes
$(-1)^{a-1+i_a-1}$, while the corresponding shuffle changes by
$(-1)^{i_a-a}$. Hence
\begin{equation}\label{zrepr}
 z_I U=\pm e_s\alpha_J,\qquad\delta z_I=\pm e_{s-1}\alpha_J .
\end{equation}
By Lemma~\ref{below} and \eqref{homology},
\begin{align*}
 Z_{n-1}^{\mathrm f}/Y_{n-1}
 &=\bigoplus_{I\ne\varnothing}\F[\delta z_I],\\
 \delta a\in Y_{n-1}&\Longrightarrow \Delta a=0
 \Longrightarrow a=a_0+\sum_I c_I z_I,\quad a_0\in B,\\
 0=[\delta a]&=\sum_{I\ne\varnothing}c_I[\delta z_I]
 \Longrightarrow a\in B+\F z_\varnothing .
\end{align*}
Conversely $\delta z_\varnothing=0$, proving the second assertion
in \eqref{volker}. If $aU\in Y_n$, what precedes gives
$a=a_0+c_\varnothing z_\varnothing$ with $a_0\in B$.
As $a_0U\in Y_n$, evaluation at $\xi=v=0$ gives
\[
 [z_\varnothing U]=[\alpha_{[n]}]\ne0,\qquad
 aU\in Y_n\Longrightarrow\delta a\in Y_{n-1}
 \Longrightarrow c_\varnothing=0,\quad a\in B .
\]

Let $r=n<p$. By \eqref{koszul} and the intersection just proved,
\begin{align*}
 \dif\beta=\sigma\gamma
 &\Longrightarrow \sigma\dif\gamma=0
 \Longrightarrow \dif\gamma\equiv aU\pmod{\sigma},\quad a\in B,\\
 a=(-1)^{|h|+1}\Delta h
 &\Longrightarrow \dif\delta h\equiv aU\pmod{\sigma},\quad
 \dif((-1)^{|h|+1}hU)=\sigma\delta h,\\
 \gamma-\delta h&=\sum_{I\ne\varnothing}c_I\delta z_I+\dif\eta+\sigma\zeta
                    &&\text{by \eqref{zrepr}} .
\end{align*}
For $h'=(-1)^{|h|+1}h+\sum_{I\ne\varnothing}(-1)^{|I|+1}c_Iz_I$,
\begin{align*}
 \dif(\beta-h'U+\sigma\eta)
 &=\sigma(\gamma-\delta h-\sum c_I\delta z_I-\dif\eta)=0,\\
 \beta-h'U+\sigma\eta&\in\dif\Omega^{n-1}+\F\alpha_{[n]}
   \Longrightarrow Z_n^{\mathrm f}=Y_n+AU .
\end{align*}
For $n<r<p$ induction gives
\begin{align*}
 \dif\beta=\sigma\gamma
 &\Longrightarrow \dif\gamma\equiv0\pmod{\sigma}
 \Longrightarrow\gamma=\dif\eta+\sigma\zeta+[r-1=n]aU\\
 &\Longrightarrow \dif(\beta+\sigma\eta)=0
 \Longrightarrow [\beta]\in Y_r
 \qquad(H^r(\Omega,\dif)=0).
 \qedhere
\end{align*}
\end{proof}

We next determine which additional cycles arise when the target
is projected in degree $p$. The volume form can occur in the
same degree, so the two types of terms must be separated before
passing to the quotient.

\begin{lemma}\label{powers}
Inside $B_p$ one has
\[
 Y_p\cap\left([n=p]AU+\sum_i A v_i^p\right)
   =[n=p]BU\oplus\bigoplus_i\F v_i^p .
\]
The forms $\tau_i=\xi_i v_i^{p-1}$ satisfy
$\dif\tau_i=v_i^p$ and $\Lie_X\tau_i\in Y_{p-1}$ modulo $\sigma$.
\end{lemma}
\begin{proof}
Lift an element of the intersection to $\Omega^p$. By \eqref{deltaform},
\begin{align*}
 \dif\beta&=[n=p]aU+\sum_i a_i v_i^p+\sigma\gamma ,\\
 0&=[n=p]\dif(aU)+\sum_i(\dif a_i)v_i^p-\sigma\dif\gamma ,\\
 0&=\sum_i(\sigma\dif a_i)v_i^p .
\end{align*}
For $i\ne j$ the possible supports are disjoint since
\[
 p e_i+\alpha=p e_j+\beta',\quad |\alpha|,|\beta'|\le2
 \ \Longrightarrow\ \beta'_i=p+\alpha_i\ge p>2 .
\]
By \eqref{koszul} in degree one,
\[
 \sigma\dif a_i=0\Longrightarrow\dif a_i=0\Longrightarrow a_i\in\F.
\]
The remaining coefficients satisfy
\[
 \dif\tau_i=\dif(\xi_i v_i^{p-1})
     =v_i^p-\xi_i(p-1)v_i^{p-2}\dif v_i=v_i^p .
\]
Hence
\[
 \dif\Big(\beta-\sum_i a_i\tau_i\Big)
 \equiv[n=p]aU\pmod{\sigma},\qquad Y_p\cap AU=BU\quad(n=p).
\]
Conversely $BU=\dif\delta A$ in $B_n$. Finally
\[
 \Lie_X\tau_i=\iota_X(v_i^p)+(-1)^x\dif\iota_X\tau_i
 =p v_i^{p-1} X\xi_i+(-1)^x\dif\iota_X\tau_i
 =(-1)^x\dif\iota_X\tau_i .\qedhere
\]
\end{proof}

\begin{proposition}\label{middle}
For $2\le r<p$ write $R_r=\ker(\bar d:\bb_r\to\bb_{r+1})$
and $D_0=B+\F z_\varnothing$. There are even isomorphisms
\begin{equation}\label{core}
 R_r/I_r\simeq
 \begin{cases}
  \HH_r\oplus\FF_r,&r+1\ne n,\\
  \Pi^n(A/D_0)\oplus\FF_r,&r+1=n .
 \end{cases}
\end{equation}
In particular
$\dim(R_r/I_r)=h_r+[r+1=n]b+n[r+1=p]$.
\end{proposition}
\begin{proof}
Write $\mathcal J_j=\ker q_j$. We first keep track of both
projections in the differential. Since $r<p$, Lemma~\ref{dvol} gives
\[
 \mathcal J_r=[r=n]AU\subseteq Z_r^{\mathrm f},
 \qquad I_r=q_rY_r,\qquad
 q_r^{-1}(R_r)=\{b'\in B_r:\dif b'\in\mathcal J_{r+1}\}.
\]
Define an even map by
\[
 \partial:R_r/I_r\longrightarrow\Pi(Y_{r+1}\cap\mathcal J_{r+1}),
 \qquad [q_rb']\longmapsto\Pi\dif b'.
\]
Two choices of $b'$ differ by an element of $Y_r+\mathcal J_r$,
which is killed by $\dif$. Equivariance follows from
$\dif\Lie_X=(-1)^x\Lie_X\dif$ and the action on $\Pi$.
If $y=\dif b'\in\mathcal J_{r+1}$, then $q_rb'\in R_r$.
This proves surjectivity and gives an exact sequence
\begin{equation}\label{shortmiddle}
 0\longrightarrow Z_r^{\mathrm f}/(Y_r+\mathcal J_r)
 \longrightarrow R_r/I_r\xrightarrow{\ \partial\ }
 \Pi(Y_{r+1}\cap\mathcal J_{r+1})\longrightarrow0 .
\end{equation}
The left term is $\HH_r$ by Lemmas~\ref{below} and \ref{intersect}.
For $r=n<p$ the source projection has already removed $AU$.
For the right term, \eqref{volker} and Lemma~\ref{powers} give
\[
 Y_{r+1}\cap\mathcal J_{r+1}
 =[r+1=n]BU\ \oplus\ [r+1=p]\bigoplus_i\F v_i^p .
\]
When $r=p-1$, the assignment
\[
 \Pi v_i^p\longmapsto[q_r\tau_i],\qquad
 \partial[q_r\tau_i]=\Pi v_i^p,\qquad
 \Lie_X\tau_i=(-1)^x\dif\iota_X\tau_i
\]
is an even $\g$-linear section on the power summand. Its image
is $\FF_r$. Subtracting the lift of the power component of
$\partial$ gives a direct complement, the inverse image of the
volume summand. This also applies when $n=p$.

If $r+1\ne n$, the complement is precisely the left term of
\eqref{shortmiddle}. Suppose $r=n-1$. Then $\mathcal J_r=0$.
By \eqref{deltaform} and \eqref{zrepr},
\[
 \dif\delta A=BU,\qquad Z_r^{\mathrm f}=Y_r+\delta Z,\qquad
 \partial^{-1}(\Pi BU)=(Y_r+\delta A)/Y_r .
\]
Indeed one subtracts a suitable $\delta a$ from any lift of a
volume term to obtain a cycle. The kernel of $a\mapsto[\delta a]$
is $D_0$ by \eqref{volker}. It is a submodule since
$C\subseteq D_0\subseteq E$ and $E/C$ is trivial.

We verify the action on this complement using ordinary forms.
Put $t_a=|a|$. By \eqref{cartan} and \eqref{linv},
\[
 (-1)^{t_a}\Lie_X\delta a
 =\Lie_X\iota_{D(a)}U=\iota_{D(Xa)}U
                 +(-1)^{xt_a}\iota_{D(a)}(\sigma\rho_X).
\]
Since $\iota_{D(a)}\sigma=(-1)^{t_a}\dif a$,
\begin{align}
 \Lie_X\delta a
 &\equiv (-1)^x\delta(Xa)+(-1)^{x t_a}\dif a\,\rho_X
                          \pmod\sigma,\label{errorgeneral}\\
 \dif a\,\rho_X&=\dif(a\rho_X)-(-1)^{t_a}a\dif\rho_X
                         \equiv \dif(a\rho_X)\pmod\sigma.\notag
\end{align}
Consequently
\[
 \Pi^n(A/D_0)\longrightarrow (Y_r+\delta A)/Y_r,\qquad
 \Pi^n[a]\longmapsto (-1)^{(n+1)t_a}[\delta a]
\]
defines an even isomorphism $\varphi$ by \eqref{volker}. Indeed
\[
 \varphi(X\Pi^n[a])=(-1)^{nx+(n+1)(t_a+x)}[\delta(Xa)]
 =(-1)^{(n+1)t_a+x}[\delta(Xa)]=X\varphi(\Pi^n[a]).
\]
The copy of $\HH_{n-1}$ in \eqref{shortmiddle} corresponds under
$\varphi$ to $\Pi^n(Z/D_0)$. It is therefore included in the volume
term in \eqref{core}. Finally
\[
 \dim(A/D_0)=d-b-1=b+2^n-1=b+h_{n-1} .
 \qedhere
\]
\end{proof}

\subsection{The two filtrations for \texorpdfstring{$3\le r<p$}{higher weights}}\label{higher}
For layers written in their order from head to socle, use the
notation $\mathsf{rad}(D)$. Write $\mathsf{soc}(D)$ in the opposite
direction, from the bottom up. The filtrations themselves will always
be denoted by $\rad^i D,\soc^i D$.

\begin{lemma}\label{strip}
Suppose $D$ has simple head and simple socle $S$, and
$S\subseteq R=\rad D$. If $M'=R/S$, then the radical layers of $D$
are $D/R$, the radical layers of $M'$, and $S$ in that order.
The socle layers are $S$, the socle layers of $M'$, and $D/R$.
\end{lemma}
\begin{proof}
The end layers give
\[
 0\ne T\le D\Longrightarrow S\subseteq T,\qquad
 T\subsetneq D\Longrightarrow T\subseteq R .
\]
For $S\subsetneq H\subseteq R$ and $S\subseteq K\subsetneq R$,
\begin{align*}
 T\text{ maximal in }H&\Longrightarrow 0\ne T\supseteq S,\\
 T/K\le D/K\text{ simple}&\Longrightarrow
 T\ne D\quad(0\ne R/K\subsetneq D/K)\Longrightarrow T\subseteq R,\\
 \rad H/S&=\bigcap_{T\text{ maximal in }H}T/S=\rad(H/S),\\
 \soc(D/K)&=\sum_{\substack{T/K\text{ simple}\\ T\subseteq R}}T/K
             =\soc(R/K).
\end{align*}
Starting with $\rad D=R$ and $\soc D=S$, substitute
$H=\rad^{j+1}D$ and $K=\soc^{j+1}D$ at each step for $j<a$,
where $a=\LL(M')$. The first substitution is valid because
$\rad^j M'\ne0$ for $j<a$, and the second because
$\soc^j M'\ne M'$. If $M'=0$ then $R=S$ and no substitution is
needed. In either case, for $0\le j\le a$ we obtain
\[
 \rad^{j+1}D/S=\rad^j M',\qquad
 \soc^{j+1}D/S=\soc^j M',\qquad
 \rad^{a+1}D=S,\quad\soc^{a+1}D=R .\qedhere
\]
\end{proof}

Put $\LLL=\bigoplus_{\varnothing\ne I\subseteq[n]}\Pi^{|I|}\F\oplus\Pi\F$
with the trivial action and set $\ell_i=\dim L_i$.

\begin{theorem}\label{higherresult}
Let $3\le r<p$. If $r+1\ne n$, the radical layers of $K_r$ are
\begin{equation}\label{regular}
 L_r,\qquad \Pi^r(\HH_r\oplus\FF_r)^*,\qquad L_{r+1}.
\end{equation}
A zero middle entry is omitted. If $r+1=n$, the radical layers are
\begin{equation}\label{special}
 L_r,\qquad \Pi\LLL^*\oplus\Pi^r\FF_r^*,\qquad L_1,\qquad
 \Pi^{n+1}\F,\qquad L_{r+1}.
\end{equation}

The module $K_r$ is rigid unless $r=p-1$ and $n=p$. In this case
the socle layers are
\begin{equation}
 L_p,\quad \Pi^{n+1}\F\oplus\Pi^{p-1}\FF_{p-1}^*,\quad
 L_1,\quad\Pi\LLL^*,\quad L_{p-1}.\label{cross}
\end{equation}
In particular,
\begin{equation}\label{lengths}
 \LL(K_r)=
 \begin{cases}
  5 & r=n-1,\\
  2 & n\le r<p-1,\\
  3 & \text{otherwise}.
 \end{cases}
\end{equation}
\end{theorem}
\begin{proof}
For $D=\bb_r$, Proposition~\ref{top3} gives
\[
 S=I_r=\soc D,\qquad R=R_r=\rad D,\qquad D/R\simeq\Pi I_{r+1},
 \qquad S\subseteq R .
\]
Put $M'=R/S$. The inclusion $S\subseteq R$ follows from
$\bar d^2=0$. The annihilator in $D^*$ of $\soc D$ is the intersection
of the kernels of all simple quotients of $D^*$, since every such
quotient is dual to a simple submodule of $D$. Hence
$\rad D^*=(\soc D)^\perp$. Applying this to $D/\soc^iD$ and using
the dual assertion for $D^*$ gives, for $K_r=\Pi^rD^*$,
\[
 \rad^i K_r=\Pi^r(\soc^i D)^\perp,\qquad
 \soc^i K_r=\Pi^r(\rad^i D)^\perp .
\]
Let $\rho:R\to M'$ be the quotient map, and put $a=\LL(M')$,
with $\LL(0)=0$. By Lemma~\ref{strip} the Loewy length of $K_r$ is $a+2$.
For $1\le j\le a+1$ the two submodules to be compared are
\begin{align}
 \rad^j K_r&=\Pi^r\big(\rho^{-1}(\soc^{j-1} M')\big)^\perp,\notag\\
 \soc^{a+2-j} K_r&=\Pi^r\big(\rho^{-1}(\rad^{a+1-j} M')\big)^\perp .
 \label{liftseries}
\end{align}
Here annihilators are taken in $D^*$. Passing to successive
quotients gives
\begin{align*}
 \mathsf{rad}(K_r)&=(L_r,\ \Pi^r\mathsf{soc}(M')^*,\ L_{r+1}),\\
 \mathsf{soc}(K_r)&=(L_{r+1},\ \Pi^r\mathsf{rad}(M')^*,\ L_r).
\end{align*}
For $r+1\ne n$, \eqref{core} gives
\[
 M'=\HH_r\oplus\FF_r,\quad \rad M'=0,\quad\soc M'=M',\qquad
 M'=0\Longleftrightarrow n\le r<p-1 .
\]
If $M'=0$, both inverse images in \eqref{liftseries} equal $S$
for $j=1$. If $M'\ne0$ is semisimple, the two inverse images agree
at $j=1,2$ and are $S,R$, respectively. This proves \eqref{regular}
and rigidity in both cases.

Let $r=n-1$. Write $G=A/D_0$. By Theorem~\ref{lattice}, its unique
maximal submodule is $M/D_0$. All proper submodules of $M/D_0$ are
contained in $E/D_0$, and every graded subspace of $E/D_0$ is a
submodule. Hence
\begin{align*}
 G&=A/D_0,\qquad C\subseteq D_0\subseteq E,\qquad
 E/D_0=\bigoplus_{I\ne\varnothing}\F[z_I]\oplus\F[q]\simeq\LLL ,\\
 \rad G&=M/D_0=\soc^2 G,\qquad \rad^2G=E/D_0=\soc G,\\
 G/\rad G&=A/M=\Pi^n\F,\qquad \rad G/\rad^2G=M/E=\g .
\end{align*}
Substituting $M'=\Pi^n G\oplus\FF_r$ gives
\begin{align*}
 \mathsf{soc}(M')&=(\Pi^n\LLL\oplus\FF_r,\ \Pi^n\g,\ \F),\\
 \mathsf{rad}(M')&=(\F\oplus\FF_r,\ \Pi^n\g,\ \Pi^n\LLL).
\end{align*}
By \eqref{adjdual},
\begin{align*}
 \Pi^{r+n}\g^*&=\Pi\g^*=L_1,\qquad\Pi^r\F=\Pi^{n+1}\F,\\
 \mathsf{rad}(K_r)&=(L_r,\Pi\LLL^*\oplus\Pi^r\FF_r^*,L_1,\Pi^{n+1}\F,L_{r+1}),\\
 \mathsf{soc}(K_r)&=(L_{r+1},\Pi^{n+1}\F\oplus\Pi^r\FF_r^*,L_1,\Pi\LLL^*,L_r).
\end{align*}
It remains to compare the submodules in \eqref{liftseries}.
Here $a=3$. From the two filtrations of $G$,
\[
 \frac{\soc M'}{\rad^2 M'}\simeq\FF_r,\qquad
 \frac{\soc^2 M'}{\rad M'}\simeq\FF_r .
\]
For $B_1'\subseteq B_2'\subseteq M'$ we have
\[
 \frac{\rho^{-1}(B_1')^\perp}{\rho^{-1}(B_2')^\perp}
 \simeq\big(\rho^{-1}(B_2')/\rho^{-1}(B_1')\big)^*
 \simeq (B_2'/B_1')^* .
\]
Thus $\rad^jK_r\subseteq\soc^{5-j}K_r$ for $0\le j\le5$ and
\begin{equation}\label{gap}
 \frac{\soc^{5-j}K_r}{\rad^jK_r}\simeq
 \begin{cases}
   \Pi^r\FF_r^*&j=2,3,\\
   0&j=0,1,4,5 .
 \end{cases}
\end{equation}
Since $\FF_{n-1}\ne0$ exactly when $n=p$, this proves the
rigidity assertion and \eqref{cross}.
Finally
\[
 \dim L_{r+1}=d a_r-\dim I_r-\dim(R_r/I_r)
 =d a_r-\ell_r-h_r-[r+1=n]b-n[r+1=p].
 \qedhere
\]
\end{proof}

\section{Two-forms and the Loewy series of \texorpdfstring{$K_2$}{K2}}\label{exceptional}
\subsection{Exact two-forms}
Let $n\ge3$. Put $\cD=B_2$, $Y=I_2=\dif B_1$,
$\cZ=Z_2^{\mathrm f}$ and $\cE=R_2$. Then
\[
 \rad\cD=\cE,\qquad (\cD/\cE)^*=L_3,\qquad
 \dim\cE=\dim Y+h_2+[n=3]b .
\]
The last equality is \eqref{core}. In this section the letter $r$
on a map denotes the projection in \eqref{rmap}.

\begin{lemma}\label{b2dual}
As $\g$-supermodules,
\[
 \mathcal D^*\simeq K_2,\qquad Y\simeq\Pi(W/(N+D(A)))
                 \simeq\Pi^n J^* .
\]
In particular $\dim Y=(2n-1)d-n$. The radical and socle filtrations
of $Y$ coincide in reverse order. Write them as
$0\subset S_0\subset S_1\subset Y$, where
\[
 S_0\simeq L_2^*,\quad S_1/S_0\simeq\Pi^n(\calQ')^*,\quad
 Y/S_1\simeq\Pi\g .
\]
\end{lemma}

\begin{proof}
For $T'=\sum_i(a_i\xx i+b_i\dd i)$ contraction gives
\[
 \Phi(T')=\iota_{T'}\sigma=\sum_i(a_i v_i+b_i u_i),\qquad
 \Lie_X\Phi(T')=\iota_{[X,T']}\sigma=\Phi([X,T'])
\]
by \eqref{cartan} and $\Lie_X\sigma=0$. Thus $\Phi:W\to\Omega^1$
is an even isomorphism. In ordinary forms,
\[
 \dif\Phi(X)=a\sigma\ \Longrightarrow\
 (\dif a)\sigma=0\ \Longrightarrow\ a\in\F,\qquad
 \dif\Phi({\mathsf{Eu}})=2\sigma .
\]
Now $\Phi(Y_i)=\alpha_i$ and $\Phi(D(f))=(-1)^{|f|}\dif f$.
By \eqref{ordinary},
\begin{equation}\label{phiker}
 \ker(W\xrightarrow{\dif\Phi}B_2)=D(A)+\F {\mathsf{Eu}}+\sum_i\F Y_i
 =D(A)+N,\qquad P_2\simeq\Pi(W_0/N_0).
\end{equation}
Indeed
\[
 \ker(\dif\Phi|_{W_0})=N_0,\quad
 \dim\im(\dif\Phi|_{W_0})=2n^2-1=\dim P_2,\quad
 P_2^*=\Pi(W_0/N_0)^* .
\]
Hence $\cD^*=K_2$. By Proposition~\ref{third},
\begin{align*}
 Y&=\Pi(W/J^\perp)=\Pi^n J^*,&
 \dim Y&=2nd-((d-1)+1+n)=(2n-1)d-n,\\
 \soc Y&=\Pi^n(J/N')^*,&
 \rad Y&=\Pi^n(J/\g)^*,\\
 Y/\rad Y&=\Pi^n\g^*=\Pi\g,&
 \rad Y/\soc Y&=\Pi^n(N'/\g)^* .
\end{align*}
Thus $\rad^j Y=\Pi^n(\soc^j J)^\perp=\soc^{3-j}Y$.
\end{proof}

The odd projection
\begin{equation}\label{rmap}
 r:Y\longrightarrow\g,\qquad
 r(\mathrm d\Phi(T))=(-1)^{|T|}D(\Delta\diver T)
\end{equation}
is well defined. Indeed $\diver D(A)\subseteq Z$ and
$\diver N\subseteq\F$, so $\Delta\diver$ kills the kernel in
\eqref{phiker}. Also $\diver W=M$ and $D\Delta M=\g$.
Using $\Delta X=(-1)^xX\Delta$ and \eqref{ham} gives
\[
 r(\Lie_X\dif\Phi(T))=(-1)^{|T|}D\Delta(X\diver T)
      =(-1)^x[X,r(\dif\Phi(T))].
\]
The kernel corresponds to $\diver^{-1}(E)$ by \eqref{spaces},
hence is $S_1$ by \eqref{WR} and Lemma~\ref{b2dual}.

\begin{lemma}\label{middleforms}
For $T=\Span\{\alpha_i\alpha_j\ (i<j),\lambda\alpha_i,\lambda^2/2\}$,
one has $\cZ=Y\oplus T$ as vector spaces and $\g T\subseteq S_0$.
\end{lemma}
\begin{proof}
The classes of the displayed forms constitute the basis of
$\cZ/Y$ from Lemma~\ref{below}, since
$[e_1]=[\lambda]$ and $[e_2]=[\lambda^2/2]$ by \eqref{descent}.
This proves the first equality.
For $X=D(f)$ use \eqref{ell} to compute in $B_2$
\begin{align*}
 \Lie_X(\alpha_i\alpha_j)&=\dif(\ell_i\alpha_j-\ell_j\alpha_i),\\
 \Lie_X(\lambda\alpha_i)&=\dif(\ell_0\alpha_i+\ell_i\lambda),&
 \Lie_X(\lambda^2/2)&=\dif(\ell_0\lambda).
\end{align*}
Using $\Phi(R_x)=\lambda$, $\Phi(Y_i)=\alpha_i$ gives
\begin{align*}
 \Delta\ell_0&=(-1)^x((R_x-1)\Delta f+[\Delta,R_x]f)
             =(-1)^xR_x\Delta f=0,\\
 \Delta\ell_i&=-[\Delta,Y_i]f+Y_i\Delta f=0 .
\end{align*}
Thus
\[
 \Delta\ell_k=0,\qquad
 \diver(\ell_k R_x)=(R_x+n)\ell_k\in Z,\qquad
 \diver(\ell_kY_i)=(-1)^{|\ell_k|}Y_i\ell_k\in Z .
\]
Each primitive in the three preceding formulas is a sum of
$\Phi(\ell_kY_i)$ and $\Phi(\ell_kR_x)$ with scalar coefficients.
The displayed divergence identities place all these fields in
$\ker(\Delta\diver)$, so their images under $\dif\Phi$ lie in
$\ker r=S_1$. Since $\g$ is perfect and $S_1/S_0$ is trivial,
$[X,X']T$ lies in $\g S_1$ for all $X,X'\in\g$. Hence
\[
 r(\g T)=0,\qquad \g T\subseteq S_1,\qquad
 \g T=[\g,\g]T\subseteq\g S_1\subseteq S_0 .
 \qedhere
\]
\end{proof}

\begin{proposition}\label{fullthird}
For $n\ge4$ the radical and socle series of $\cD$ are
\[
 \cD\supset\cZ\supset S_1\supset S_0\supset0,\qquad
 0\subset S_0\subset S_1+T\subset\cZ\subset\cD .
\]
\end{proposition}
\begin{proof}
By \eqref{core}, $\cE=\cZ$. Since $Y\subseteq\cD$ and $\cD$
has simple socle, $\soc\cD=S_0$. Lemma~\ref{middleforms} gives
\[
 \cZ/S_0=(Y/S_0)\oplus((T+S_0)/S_0),\qquad
 (T+S_0)/S_0\simeq\HH_2 .
\]
The first summand has radical and socle both equal to $S_1/S_0$
by Lemma~\ref{b2dual}. The second summand is trivial. Taking the
radical and the socle of the direct sum separately gives
\[
 \rad(\cZ/S_0)=S_1/S_0,\qquad
 \soc(\cZ/S_0)=(S_1+T)/S_0,\qquad
 \cZ/(S_1+T)\simeq\Pi\g .
\]
By Lemma~\ref{strip},
\[
 \rad^2\cD=S_1,\quad \soc^2\cD=S_1+T,\qquad
 \soc^2\cD/\rad^2\cD\simeq\HH_2\ne0 .
\]

\end{proof}

For $n\ge4$, taking annihilators in $K_2=\cD^*$ gives
\[
 \rad^2K_2=(S_1+T)^\perp\subsetneq S_1^\perp=\soc^2 K_2,\qquad
 \soc^2 K_2/\rad^2 K_2\simeq((S_1+T)/S_1)^*\simeq\HH_2^* .
\]
This gives the last column of \eqref{layers} and \eqref{soc2exc}.
In every rank, \eqref{core} yields
\[
 \dim L_3=\dim\cD-\dim\cE
 =(2n^2-1)d-((2n-1)d-n)-h_2-[n=3]b .
\]

\subsection{The adjoint map and the two filtrations in rank three}
For the remainder of this section until Corollary~\ref{kernelstatement}
let $n=3$. By \eqref{core} and \eqref{volker} set
\begin{align}
 \cE&=Y+\delta A,& \cD_c&=Y+\delta M,&
 \cE_0&=Y+\delta Z+\F\delta q .\label{Efil}
\end{align}
These are submodules. In fact, under \eqref{core} the images of
$\cD_c$ and $\cE_0$ modulo $Y$ correspond to $\Pi^3(M/D_0)$ and
$\Pi^3(E/D_0)$, respectively, since $E=Z+\F q$.
Writing the coefficient to the right, define
\begin{equation}\label{piconv}
 \dif w=U\pi(w)\quad\text{in }B_3,\qquad
 \pi(\delta h)=\Delta h,\qquad
 \pi(\cE)=B,\quad\pi(\cD_c)=C,\quad\pi(\cE_0)=\F1 .
\end{equation}
The map is even since
$\dif\Lie_Xw=(-1)^x\Lie_X(U\pi(w))=U X\pi(w)$.
The common kernel of these three restrictions is $\cZ$.

We give a realization of the exceptional derivation in rank three
\cite[Remark~3.1]{BL} suited to the action on two-forms.
For $X=D(f)$ choose $H\in M$ with $f=\Delta H$. Let $b'$ be the
coefficient of $\xi_1\xi_2\xi_3$ in $H$. Then
$f_{(\xi\text{-degree }2)}=\sum_i(\xx i b')\widehat\xi_i$,
where $\widehat\xi_i=(-1)^{i-1}\xi_1\cdots\widehat{\xi_i}\cdots\xi_3$.
The alternating symbol $\epsilon_{ijk}$ is normalized by
$\epsilon_{123}=1$. As $f$ has exterior degree at most two,
\begin{equation}\label{volume}
 \Lie_X U=-\sum_{i,j}(\dd j\dd i f)v_j\wh i
 =-\sum_{j,k}(\xx k b')v_j u_j u_k=\sigma\dif b_X,
 \qquad b_X=-b' .
\end{equation}
Two choices of $b_X$ differ by a function $c$ of the even
variables with $\sigma\dif c=0$. By \eqref{koszul} in degree one
we have $\dif c=0$, hence $c\in\F$. Thus $D(b_X)$ is independent
of the choice. The coefficient of $\prod_i x_i^{p-1}$ in $b_X$
vanishes since $H\in M$. Every remaining monomial $x^\alpha$
admits a primitive in $M$,
\[
 x^\alpha=\Delta\left(\frac{x^{\alpha+e_i}\xi_i}{\alpha_i+1}\right)
 \qquad(\alpha_i<p-1).
\]
It follows that $b_X\in C$ and $\Theta(X)=D(b_X)\in\g$.
If $X$ is even we may take $H$ even, so $b'=0$. If $X$ is odd,
$b_X$ is even and $D(b_X)$ is odd. Thus $\Theta$ is even.
Since $\Lie_X$ supercommutes both with multiplication by $\sigma$
and with $\dif$, it commutes with their product. Applying
$[\Lie_X,\Lie_{X'}]$ to $U$ now gives
\[
 \sigma\dif b_{[X,X']}=\sigma\dif
 (X b_{X'}-(-1)^{|X||X'|}X'b_X).
\]
Injectivity of $\sigma$ in degree one gives
\begin{equation}\label{thetaid}
 \Theta([X,X'])=[\Theta(X),X']+[X,\Theta(X')] .
\end{equation}

\begin{lemma}\label{split}
The odd map $r$ in \eqref{rmap} extends to a surjective odd map
$\widetilde r:\mathcal D_c\to\g$ by the rule
\begin{equation}\label{tilder}
 \widetilde r(\delta h)=(-1)^{|h|}\Theta(D(\Delta h)),
                   \qquad h\in M .
\end{equation}
Writing $\mathcal R_0=\ker\widetilde r\cap\mathcal E_0$, we have
\[
 \mathcal D_c/\mathcal R_0\simeq\Pi\g\oplus\Pi\g,\qquad
 \mathcal R_0/S_0\simeq
 \Pi^3(\calQ')^*\oplus\HH_2\oplus\F.
\]
\end{lemma}

\begin{proof}
For homogeneous $h$ put
\[
 c_k=\tfrac12\sum_{i,j}\epsilon_{ijk}\dd i\dd j h,\qquad
 \dd i\dd j h=\sum_k\epsilon_{ijk}c_k,\qquad
 \dd j c_k=\delta_{jk}\dd1\dd2\dd3 h .
\]
Using $u_j u_k=\sum_i\epsilon_{ijk}\wh i$ gives
\begin{align*}
 \delta\Delta h&=\sum_{i,j,k}\epsilon_{ijk}(\xx j c_k)\wh i
               \equiv(-1)^{|h|}\dif\Big(\sum_k c_k u_k\Big)\pmod\sigma,\\
 \diver\Big(\sum_k c_k\dd k\Big)&=3(-1)^{|h|}\dd1\dd2\dd3 h
                   \in\ker\Delta .
\end{align*}
Thus
\begin{equation}\label{deltaB}
 r(\delta B)=0,\qquad \delta h\in Y
 \ \Longrightarrow\ h\in B+\F z_\varnothing
 \ \Longrightarrow\ \Delta h=0,\quad r(\delta h)=0 .
\end{equation}
By \eqref{volker}, $\delta z_\varnothing=0$ and
\[
 \delta M\cap Y=\delta B,\qquad
 (-1)^{|h|}\Theta(D\Delta h)=0=r(\delta h)\quad(\delta h\in Y).
\]
In particular the two prescriptions agree on the intersection
of $Y$ and $\delta M$, so their sum gives a well-defined linear map
on $\cD_c$. It is surjective because its restriction to $Y$ is $r$.
For equivariance it remains to work on $\delta M$. For $t_h=|h|$,
\eqref{errorgeneral} becomes
\begin{equation}\label{error}
 \mathcal L_X\delta h=(-1)^x\delta(Xh)+
             (-1)^{xt_h}\mathrm d h\,\mathrm d b_X.
\end{equation}
For $x=1$ we have
\begin{align*}
 \Phi(\Theta(X))&=\dif b_X,\qquad
 \dif h\,\dif b_X=\dif\Phi(h\Theta(X))\in Y,\\
 \diver(h\Theta(X))&=(-1)^{t_h}\Theta(X)h,\\
 r(\mathrm d h\,\mathrm d b_X)
 &=(-1)^{t_h+1}D\big(\Delta\diver(h\Theta(X))\big)
   =[\Theta(X),D(\Delta h)] .
\end{align*}
Putting $A_h=D(\Delta h)$ gives $A_{Xh}=(-1)^x[X,A_h]$.
Substitution in \eqref{error} yields, for odd $X$,
\begin{align*}
 \widetilde r(\mathcal L_X\delta h)
 &=(-1)^{t_h+1}\Theta([X,A_h])
      +(-1)^{t_h}[\Theta(X),A_h]\\
 &=-[X,\widetilde r(\delta h)] .
\end{align*}
For $x=0$,
\[
 b_X=0,\qquad
 \widetilde r(\Lie_X\delta h)
 =(-1)^{t_h}\Theta([X,A_h])=[X,\widetilde r(\delta h)].
\]
Define
\[
 \cD_c\longrightarrow(C/\F1)\oplus\Pi\g,\qquad
 w\longmapsto(\pi(w)+\F1,\Pi\widetilde r(w)).
\]
For a prescribed first coordinate choose $h\in M$ with
$\Delta h$ any representative in $C$. The vector $\delta h$
has the required first coordinate. Adding $y\in Y$ leaves that
coordinate unchanged and adjusts the second arbitrarily since
$\widetilde r(Y)=\g$. This proves surjectivity. For the kernel,
\[
 \ker(\pi\bmod\F1)\cap\cD_c=\cE_0=Y+\delta Z+\F\delta q .
\]
Now $\widetilde r$ vanishes on $\delta Z+\F\delta q$ since
$\Delta Z=0$ and $D\Delta q=D(1)=0$. Its kernel on $Y$ is $S_1$.
Thus
\begin{align*}
 \cR_0&=S_1+\delta Z+\F\delta q,\qquad \cR_0\cap Y=S_1,\\
 \g\cR_0&\subseteq\cR_0\cap Y=S_1
       &&\text{by }\cE_0/Y\simeq\Pi^3(E/D_0),\\
 \g\cR_0&=[\g,\g]\cR_0\subseteq\g S_1\subseteq S_0 .
\end{align*}
The classes $[\delta z_I]$, $I\ne\varnothing$, form a basis of
$\cZ/Y$ by \eqref{zrepr}. The extra class $[\delta q]$ is independent
of them modulo $Y$, since $\pi(\delta q)=1$ and $\pi(\cZ)=0$.
It is even. Using $\cR_0\cap Y=S_1$ gives
\[
 \cR_0/S_0=(S_1/S_0)\oplus\bigoplus_{I\ne\varnothing}\F[\delta z_I]
      \oplus\F[\delta q]\simeq\Pi^3(\calQ')^*\oplus\HH_2\oplus\F .
 \qedhere
\]
\end{proof}

We use the two quotient maps just constructed to identify the
radical series. A further point is needed. A simple quotient of
$\cE$ could, a priori, restrict nontrivially to $Y$. We rule this
out by examining the highest total degree.
\begin{proposition}\label{rank3series}
The radical filtration of $\mathcal D$ is
\[
 \mathcal D\supset\mathcal E\supset\mathcal D_c
     \supset\mathcal R_0\supset S_0\supset0 .
\]
Its reverse is the socle filtration.
\end{proposition}

\begin{proof}
By \eqref{core} and Theorem~\ref{lattice},
\begin{align}
 S_0&=\soc\cD,\qquad \cE=\rad\cD,\qquad
 G=\cE/Y\simeq\Pi^3(A/D_0),\notag\\
 \rad G&=\cD_c/Y,\qquad \rad^2G=\soc G=\cE_0/Y,\qquad G/\rad G=\F .
 \label{Gchain}
\end{align}
Write $Y\langle a\rangle$ and $\cE\langle a\rangle$ for the
parts of total degree $a$ in $Y$ and $\cE$, respectively. Take
$a=m+1$. By \eqref{phiker} and \eqref{piconv},
\begin{align*}
 \ker(\dif\Phi)\cap W_{m-1}&=0,\qquad
 Y\langle a\rangle=\dif\Phi(W_{m-1})\simeq\Pi W_{m-1},\\
 \pi(\delta t)&=\Delta t\notin C,\qquad
 \cE\langle a\rangle=Y\langle a\rangle+\F\delta t,\qquad\dim\cE\langle a\rangle=6+1,\\
 0\longrightarrow Y\langle a\rangle&\longrightarrow \cE\langle a\rangle
   \xrightarrow{\ \pi\bmod C\ }B/C=\F\longrightarrow0 .
\end{align*}
This $\g_0$-sequence cannot split. Indeed
\begin{align*}
 A_{m-1}&\simeq\Pi^3 V,\qquad
 (\dim A_{m-1},\dim P_2)=(6,17),\\
 (\cE\langle a\rangle)^{\g_0}&\subseteq(A_{m-1}\otimes P_2)^{\g_0}
 \simeq\ubar{\Hom}_{\g_0}(A_{m-1}^*,P_2)=0
\end{align*}
because the two simple modules have different dimensions even
after a parity change. A splitting would supply a nonzero invariant
lifting the generator of $B/C$, contradicting this vanishing.

Let $\nu:Y\to Y/S_1$ be the quotient. Its kernel is graded by
\eqref{rmap}, which is homogeneous for total degree. Since
translations generate $W$ from $W_{m-1}$ and $\dif\Phi$ intertwines
their action up to sign, $u(V)Y\langle a\rangle=Y$. Consequently
$\nu(Y\langle a\rangle)\ne0$. The source $Y\langle a\rangle$
is simple under $\g_0$, so the restriction is an isomorphism
\[
 \nu_a:Y\langle a\rangle\xrightarrow{\sim}(Y/S_1)_a .
\]
Suppose $\psi:\cE\twoheadrightarrow H$ is a simple quotient with
$\psi(Y)\ne0$. Then $\psi(Y)=H$ and $\psi|_Y$ factors through
the unique simple head $Y/S_1$. Projection onto total degree $a$
in $Y/S_1$ is $\g_0$-linear. It therefore gives a retraction
\begin{align*}
 \ker(\psi|_Y)&=S_1,\qquad
 \exists\ \theta:H\xrightarrow{\sim}Y/S_1,\quad \theta\psi|_Y=\nu,\\
 P_a&=\nu_a^{-1}\operatorname{pr}_a\theta\psi|_{\cE\langle a\rangle}
            \in\Hom_{\g_0}(\cE\langle a\rangle,Y\langle a\rangle),\qquad
 P_a|_{Y\langle a\rangle}=1_{Y\langle a\rangle},\\
 \cE\langle a\rangle&=Y\langle a\rangle\oplus\ker P_a,\qquad
 \ker P_a\simeq\F .
\end{align*}
This splits the preceding $\g_0$-sequence, a contradiction.
We used the grading of $Y/S_1$ to form the projection, so the
argument applies even to an ungraded quotient $\psi$. All maximal
submodules of $\cE$ thus contain $Y$. Taking their intersection
in the quotient by $Y$ gives
\[
 Y\subseteq\rad\cE,\quad
 \rad\cE/Y=\rad G=\cD_c/Y,\quad\rad\cE=\cD_c .
\]

By Lemma~\ref{split}, $\rad\cD_c\subseteq\cR_0$.
For any simple quotient $\psi:\cD_c\twoheadrightarrow H$,
\begin{align*}
 \psi(Y)=0&\Longrightarrow H\simeq\rad G/\rad^2 G=\Pi^3\g,
                      &\ker\psi&\supseteq Y,\\
 \psi(Y)\ne0&\Longrightarrow H\simeq Y/S_1=\Pi\g,
                      &\ker\psi&\supseteq S_1 .
\end{align*}
Thus $S_0\subseteq\ker\psi$ and $H^\g=0$. Consequently
\[
 \g\psi(\cR_0)\subseteq\psi(S_0)=0,\quad\psi(\cR_0)\subseteq H^\g=0,\qquad
 \rad\cD_c=\cR_0,\qquad 0\ne\rad\cR_0\subseteq S_0=\soc\cR_0 .
\]
Indeed $\cR_0/S_0$ is trivial, so $\rad\cR_0\subseteq S_0$.
If the radical were zero, then $\cR_0$ would be semisimple and
equal to $\soc\cR_0=S_0$, contradicting Lemma~\ref{split}.
Simplicity of $S_0$ now gives $\rad\cR_0=S_0$.

Projecting $\cE/S_0$ onto $G$ in \eqref{Gchain} yields
\[
 \soc(\cE/S_0)\subseteq\cE_0/S_0,\qquad
 \cE_0=Y+\cR_0,\qquad \cR_0\cap Y=S_1 .
\]
Choose a graded complement $T'$ of $S_1/S_0$ in the trivial
$\cR_0/S_0$. Then
\begin{align*}
 \cE_0/S_0&=(Y/S_0)\oplus T',\\
\soc(\cE/S_0)&=\soc(\cE_0/S_0)=(S_1/S_0)\oplus T'=\cR_0/S_0 .
\end{align*}
In $\cE/\cR_0$ the unique maximal submodule is
$\cD_c/\cR_0\simeq(\Pi\g)^{\oplus2}$. This is semisimple, so it is
contained in the socle. Conversely every simple submodule is proper
and is therefore contained in that maximal submodule. Thus
\[
 \soc(\cE/\cR_0)=\cD_c/\cR_0,\qquad
 \soc^2(\cE/S_0)=\cD_c/S_0 .
\]
The remaining quotient $\cE/\cD_c$ is simple. Lifting the three
socle layers of $\cE/S_0$ by Lemma~\ref{strip} yields
$\soc^j\cD=\rad^{5-j}\cD$ for $0\le j\le5$.
\end{proof}

Using $(\Pi\g)^*=L_1$ and $\HH_2^*=\HH_2$ in rank three, duality
gives the third column of \eqref{layers}.

\begin{corollary}\label{kernelstatement}
Let $\kappa:K_2\to\Pi^nJ$ be the quotient in
Proposition~\ref{third}, with the top identification chosen as
in Lemma~\ref{b2dual}. Its kernel is $(\mathcal D/Y)^*$. For
$n\ge4$ there is a nonsplit exact sequence
\[
 0\longrightarrow L_3\longrightarrow\ker\kappa
         \longrightarrow\HH_2^*\longrightarrow0.
\]
For $n=3$ there is a filtration of $\ker\kappa$ with successive
quotients from the bottom
\[
 L_3,\qquad\F,\qquad L_1,\qquad\F\oplus\HH_2^* .
\]
\end{corollary}

\begin{proof}
Dualizing $Y\subseteq\cD$ gives
\[
 0\longrightarrow(\cD/Y)^*\longrightarrow K_2
       \xrightarrow{\kappa}Y^*=\Pi^nJ\longrightarrow0 .
\]
For $n\ge4$,
\begin{align*}
 0&\to(\cD/\cZ)^*\to(\cD/Y)^*\to(\cZ/Y)^*\to0,\\
 (\cD/\cZ)^*&=L_3,\qquad (\cZ/Y)^*=\HH_2^*,\quad
 \soc(\ker\kappa)=\soc K_2=L_3 .
\end{align*}
A splitting would put $\HH_2^*\ne0$ in the socle of
$\ker\kappa$ alongside $L_3$, contradicting the simple socle
of $K_2$. For $n=3$, the filtration by $\cE_0,\cD_c,\cE$ gives
\[
 (\cE_0/Y,\cD_c/\cE_0,\cE/\cD_c,\cD/\cE)
 =(\HH_2\oplus\F,\Pi\g,\F,L_3^*).
\]
Reverse and dualize, using $(\Pi\g)^*=L_1$.
\end{proof}

\section{Submodule lattices and first extensions}\label{sext}
\subsection{Composition factors and submodule lattices}
Theorem~\ref{higherresult} gives the two series for $3\le r<p$.
For the first three weights use the trivial module
\begin{equation}\label{Qdef}
 \cR=\Pi^n\calQ'\oplus\HH_2^*\oplus\F^{\oplus[n=3]} .
\end{equation}
\begin{theorem}\label{main}
The radical layers of $K_0,K_1,K_2$ are
\begin{equation}\label{layers}
\begin{array}{c|cccc}
j& K_0 & K_1 & K_2\ (n=3)& K_2\ (n\ge4)\\ \hline
0 & \F & L_1 & L_2 & L_2\\
1 & L_1 & \Pi\calQ^* &\cR &\cR\\
2 & \Pi^n\calT & L_2\oplus\Pi L_1 & L_1^{\oplus2} & L_1\\
3 & \Pi L_1 & \Pi^n\calQ &\F &L_3\\
4 & \Pi^n\F & L_1 &L_3 & -
\end{array}
\end{equation}
The reverse order gives the socle layers except for $K_2$ with
$n\ge4$. In this case the socle layers are
\begin{equation}\label{soc2exc}
 L_3,\qquad L_1\oplus\HH_2^*,\qquad \Pi^n\calQ',\qquad L_2 .
\end{equation}
\end{theorem}
\begin{proof}
We first identify the parity shifts in the two models of
Section~\ref{sfun}. For the function module,
\[
 \Pi^n(M/E)\simeq L_1,\quad
 \Pi^n(E/C)\simeq\Pi^n\calT,\quad
 \Pi^n(C/\F1)\simeq\Pi L_1 .
\]
Together with $\Pi^n(A/M)\simeq\F$ these give the first column
by \eqref{K0} and \eqref{Aseries}. For the vector fields,
\begin{align*}
 \Pi^n(\g^\perp/N^\perp)&\simeq\Pi^{2n+1}(N/\g)^*=\Pi\calQ^*,\\
 \Pi^n(N^\perp/N)&\simeq\Pi^n\calP\oplus\Pi^n\calH
                        \simeq L_2\oplus\Pi L_1,\\
 \Pi^n(N/\g)&\simeq\Pi^n\calQ .
\end{align*}
The two end layers are $\Pi^n\g\simeq L_1$ by \eqref{WR} and
\eqref{wseries}. The two filtrations coincide in reverse order
in both models.

For $K_2=\cD^*$, dualize the socle layers of $\cD$ in order.
When $n=3$, Proposition~\ref{rank3series} and Lemma~\ref{split}
give the three interior quotients
\[
 (\cR_0/S_0)^*\simeq\cR,\qquad
 (\cD_c/\cR_0)^*\simeq L_1^{\oplus2},\qquad
 (\cE/\cD_c)^*\simeq\F.
\]
When $n\ge4$, Proposition~\ref{fullthird} gives instead
\[
 ((S_1+T)/S_0)^*\simeq\Pi^n\calQ'\oplus\HH_2^*,\qquad
 (\cZ/(S_1+T))^*\simeq L_1 .
\]
This proves \eqref{layers}. Finally the radical filtration of $\cD$
has $\cZ/S_1\simeq\Pi\g\oplus\HH_2$ in the second layer and
$S_1/S_0\simeq\Pi^n(\calQ')^*$ in the third. Dualizing these two
layers gives \eqref{soc2exc}.
\end{proof}

We record the dimensions in one place. By \eqref{PBW} and
Lemma~\ref{fibre}, $\dim K_r=d a_r$ for $0\le r<p$.
Subtracting the dimensions of the other layers from $\dim K_r$
in \eqref{layers}, \eqref{regular} and \eqref{special} gives
\begin{align}
 \ell_0&=1,\qquad \ell_1=b-2,\qquad
 \ell_2=(2n-\tfrac32)d-2^{n-1}-2n,\label{sizes}\\
 \ell_3&=(2n^2-1)d-((2n-1)d-n)-h_2-[n=3]b,\label{size3}\\
 \ell_{r+1}&=d a_r-\ell_r-h_r-[r+1=n]b-n[r+1=p]
                      \qquad(3\le r<p).\label{sizerec}
\end{align}

The modules $L_0,L_1,\ldots,L_p$ are pairwise nonisomorphic even up to parity.
In fact, by \eqref{highestinv} an isomorphism between $L_i$ and a
parity change of $L_j$ identifies their inducing modules up to the
same shift. Dualizing reduces the question to $\bp_i$ and $\bp_j$.
The proof of
Lemma~\ref{fibre} identifies the common kernel of the odd operators
$C_{ij}$ on $\bp_k$ with $\mathcal V_k$. Its dimension
\[
 t_k=\binom{n+k-1}{k}-n[k=p],\qquad
 t_k-t_{k-1}=\binom{n+k-2}{k}-n[k=p]>0\quad(1\le k\le p)
\]
distinguishes the dual inducing spaces up to parity. For the last
strict inequality at $k=p$, note that
$\binom{n+p-2}{p}\ge\binom{n+1}{3}>n$ for $n\ge3$ and $p>3$.
In addition,
$\mathcal V_k$ is purely even, so $\bp_k\not\simeq\Pi\bp_k$.
For the full family the composition lengths, counting both parities,
are therefore
\[
 \begin{array}{c|l}
 r&\operatorname{length} K_r\\\hline
 0&2^n+6\\
 1&2^{n+1}+2n+10\\
 2&3+\dim\calQ'+h_2+3[n=3]\\
 3\le r<p,\ r+1\ne n&2+h_r+n[r=p-1]\\
 3\le r<p,\ r+1=n&2^n+4+n[n=p]
 \end{array}
\]
The dimensions of individual simple modules are given by
\eqref{sizes}--\eqref{sizerec}. In the range $2\le r<p$ one also
obtains the unique maximal submodule from the annihilator formula
\[
 \rad K_r=\Pi^r(\soc\bb_r)^\perp,\qquad
 \soc\bb_r=
 \begin{cases}
 S_0 & r=2,\\
 I_r & r\ge3.
 \end{cases}
\]

Theorem~\ref{lattice} describes the submodules of $K_0\simeq\Pi^n A$.
For $1\le r<p$ put
\[
 H=\rad K_r/\soc K_r,\quad J_H=\rad H,\quad B_H=\rad^2H,\quad
 Z_H=J_H/B_H,\quad \pi:J_H\twoheadrightarrow Z_H .
\]
All subspaces below respect parity. No condition is imposed on
their principal degrees. For a $\g$-submodule $U\le Z_H$ put
\[
 J_U=\pi^{-1}(U),\qquad D_U=\g J_U,\qquad
 T_U=\{h\in H:\g h\subseteq J_U\}.
\]

\begin{theorem}\label{submodulesK}
The nonzero proper submodules of $K_r$ correspond bijectively to
the pairs
\[
 (U,B'),\qquad U\le Z_H,\qquad B'\subseteq T_U/D_U .
\]
Here $B'$ is an arbitrary $\Z/2\Z$-graded subspace. The choices of $U$ are
given by
\[
\begin{array}{c|c|l}
 &Z_H&U\\ \hline
 r=1&L_2\oplus\Pi L_1&0,\ L_2,\ \Pi L_1,\ Z_H\\
 r=2,\ n=3&L_1^{\oplus2}& L_1\otimes D,\quad D\subseteq\F^2\\
 r=2,\ n\ge4\ \text{or}\ r=n-1\ge3&L_1&0,\ Z_H\\
 r\ge3,\ r\ne n-1&0&0
\end{array}
\]
For $U\subseteq U'$ let $\theta_{UU'}:T_U/D_U\to T_{U'}/D_{U'}$
be induced by inclusion. The order relation is
\[
 (U,B')\le(U',B'')\quad\Longleftrightarrow\quad
 U\subseteq U'\quad\text{and}\quad\theta_{UU'}(B')\subseteq B'' .
\]
Write $N_i=N(U_i,B'_i)$ for the corresponding submodules and set
$U_-=U_1\cap U_2$, $U_+=U_1+U_2$. Then
\begin{align*}
 N_1\cap N_2
 &=N\big(U_-,\theta_{U_-U_1}^{-1}(B'_1)
                  \cap\theta_{U_-U_2}^{-1}(B'_2)\big),\\
 N_1+N_2
 &=N\big(U_+,\theta_{U_1U_+}(B'_1)+\theta_{U_2U_+}(B'_2)\big),\\
 \dim N_i&=\dim\soc K_r+\dim D_{U_i}+\dim B'_i .
\end{align*}
\end{theorem}
\begin{proof}
Let $\rho:\rad K_r\to H$ be the projection. Simplicity of both
end layers gives inverse correspondences
\[
 0\ne N\subsetneq K_r
 \ \Longrightarrow\ \soc K_r\subseteq N\subseteq\rad K_r,
 \qquad N\longmapsto\rho(N),\qquad B\longmapsto\rho^{-1}(B).
\]
By Lemma~\ref{strip}, \eqref{layers}, \eqref{regular} and
\eqref{special}, the layers of $H$ are obtained by deleting the
two ends. In particular,
\[
 \g H\subseteq J_H,\quad \g B_H=0,\quad
 \g Z_H=Z_H,\quad (Z_H/U)^\g=0 .
\]
In the repeated case $Z_H=L_1^{\oplus2}$, Schur's lemma gives
\[
 D=\Hom_\g(L_1,U)\subseteq\Hom_\g(L_1,Z_H)=\F^2,\qquad
 L_1\otimes D\xrightarrow{\ \sim\ }U,\quad w\otimes f\mapsto f(w).
\]
All other rows are multiplicity free. For $h\in T_U$ and homogeneous
$X,Y\in\g$ we have
\[
 [X,Y]h=X(Yh)-(-1)^{|X||Y|}Y(Xh)\in D_U .
\]
As $\g=[\g,\g]$, the definitions imply
\begin{align*}
 D_U\subseteq J_U\subseteq T_U,\qquad
 \g T_U&=D_U,\qquad \pi(D_U)=\g U=U,\\
 (T_U\cap J_H)/J_U&=(J_H/J_U)^\g=(Z_H/U)^\g=0 .
\end{align*}
For a submodule $B\le H$ take $U=\pi(B\cap J_H)$. Then
\begin{align*}
 J_U&=(B\cap J_H)+B_H,&D_U&=\g(B\cap J_H)\subseteq B,\\
 \g B&\subseteq B\cap J_H\subseteq J_U,& B&\subseteq T_U .
\end{align*}
Conversely, for any subspace $D_U\subseteq B\subseteq T_U$,
\[
 \g B\subseteq D_U\subseteq B,\qquad
 U=\pi(D_U)\subseteq\pi(B\cap J_H)
 \subseteq\pi(T_U\cap J_H)=U .
\]
Thus $U$ is unique and $B'=B/D_U$ is unrestricted.
If $B_1,B_2$ correspond to $(U_1,B'_1),(U_2,B'_2)$, then
\begin{align*}
 B_1\subseteq B_2 &\ \Longrightarrow\
   U_1\subseteq U_2,\quad D_{U_1}\subseteq D_{U_2},\quad
   T_{U_1}\subseteq T_{U_2},\\
 \theta_{U_1U_2}(B'_1)&=(B_1+D_{U_2})/D_{U_2}
      \subseteq B_2/D_{U_2}\ \Longleftrightarrow\ B_1\subseteq B_2
       \quad(U_1\subseteq U_2).
\end{align*}
Since both $J_{U_i}$ contain $B_H$, taking inverse images under
$\pi$ gives
\begin{align*}
 J_{U_-}&=J_{U_1}\cap J_{U_2},& T_{U_-}&=T_{U_1}\cap T_{U_2},\\
 J_{U_+}&=J_{U_1}+J_{U_2},&D_{U_+}&=D_{U_1}+D_{U_2}.
\end{align*}
Consequently
\[
 D_{U_-}\subseteq B_1\cap B_2\subseteq T_{U_-},\qquad
 D_{U_+}\subseteq B_1+B_2\subseteq T_{U_+}.
\]
Modulo $D_{U_-}$ the two conditions $b\in B_i$ are precisely
$\theta_{U_-U_i}(b+D_{U_-})\in B'_i$. Modulo $D_{U_+}$ the
image of $B_i$ equals $\theta_{U_iU_+}(B'_i)$. Pulling back by
$\rho$ proves both formulas. The dimension follows from
$N_i/\soc K_r\simeq B_i$ and $B_i/D_{U_i}=B'_i$.
\end{proof}

For the two nonrigid cases put $A'=B_H$. The decompositions
\[
 H\simeq
 \begin{cases}
     (\cZ/S_0)^*\simeq(Y/S_0)^*\oplus\HH_2^*,
                              &r=2,\ n\ge4,\\
     \Pi^r(R_r/I_r)^*\simeq\Pi(A/D_0)^*\oplus\Pi^r\FF_r^*,
                              &r=p-1,\ n=p
 \end{cases}
\]
follow from Proposition~\ref{fullthird} and \eqref{core},
respectively. With $H=X\oplus T$ in the indicated order we obtain
\[
\begin{array}{c|c|c|c|c}
 & X & A' & X/J_H & T\\ \hline
 r=2,\ n\ge4 &(Y/S_0)^*&0&\Pi^n\calQ'&\HH_2^*\\
 r=p-1,\ n=p &\Pi (A/D_0)^*&\Pi^{n+1}\F&\Pi\LLL^*&\Pi^r\FF_r^*
\end{array}
\]
In both rows $X^\g=A'$ and $J_H=\rad X$. Hence
\begin{align*}
 \g h\subseteq B_H&\ \Longrightarrow\
       \g h=[\g,\g]h\subseteq\g B_H=0,\\
 J_H/\rad J_H\simeq L_1
 &\ \Longrightarrow\ J_H=\g J_H+\rad J_H
 \ \Longrightarrow\ J_H=\g J_H .
\end{align*}
Thus the two choices of $U$ give
\[
 \begin{array}{c|cc|c}
 U&D_U&T_U&T_U/D_U\\ \hline
 0&0&A'\oplus T&A'\oplus T\\
 Z_H&J_H&H&(X/J_H)\oplus T
 \end{array}
 \qquad
 \theta_{0,Z_H}(a,t)=(0,t).
\]
Consequently a subspace $B'\subseteq A'\oplus T$ lies
below $B''\subseteq(X/J_H)\oplus T$ precisely when
$\operatorname{pr}_T B'\subseteq B''\cap T$.
In particular,
\[
 \im\theta_{0,Z_H}\simeq T\simeq
 \begin{cases}
   \soc^2K_2/\rad^2K_2,&r=2,\ n\ge4,\\
   \soc^{5-j}K_r/\rad^jK_r\quad(j=2,3),&r=p-1,\ n=p .
 \end{cases}
\]

For $K_0$, the interval $[\Pi^n C,\Pi^n E]$ of
Theorem~\ref{lattice} has the ordinary intersection and sum of
graded subspaces of $\Pi^n\calT$. All other elements are
comparable with the whole interval. A different interval occurs
for $n=3$ in $K_2$. Write
\[
 \tau:\rad^2 K_2\twoheadrightarrow
 \rad^2 K_2/\rad^3 K_2\simeq L_1\otimes\F^2 .
\]
By Schur's lemma the strict intermediate submodules are precisely
$N_D=\tau^{-1}(L_1\otimes D)$ for $D\in\mathbb P^1(\F)$. For
$D\ne D'$ we have
\[
 N_D\cap N_{D'}=\rad^3 K_2,\qquad N_D+N_{D'}=\rad^2 K_2 .
\]

\begin{latticecor}
For $0\le r<p$ the following conditions are equivalent:
\[
 \operatorname{Sub}_{\g} K_r\text{ is distributive}
 \ \Longleftrightarrow\
 \operatorname{Sub}_{\g} K_r\text{ is a chain}
 \ \Longleftrightarrow\ n\le r\le p-2 .
\]
\end{latticecor}
\begin{proof}
In the indicated range \eqref{regular} and \eqref{Hdef} give
$\rad K_r=\soc K_r\simeq L_{r+1}$. The lattice is the
three-element chain $0<\soc K_r<K_r$, hence distributive.

For all remaining indices a radical layer contains two copies
of a simple module of the same parity. Indeed, by \eqref{Tdef},
\eqref{Hdef}, \eqref{layers}, \eqref{regular} and \eqref{special},
the following trivial summands of radical layers each contain
at least $n$ copies of one parity:
\[
\begin{array}{c|cccccc}
 r&0&1&2&3\le r<n-1&r=n-1\ge3&r=p-1\ge n\\ \hline
 &\Pi^n\calT&\Pi\calQ^*&\HH_2^*&\Pi^r\HH_r^*&
       \Pi\LLL^*&\Pi^r\FF_r^*
\end{array}
\]
For a summand $S\otimes\F^2$ in such a layer, let $X,Y,Z$
be the submodules obtained from the lines spanned by
$e_1,e_2,e_1+e_2$, respectively. Then
\[
 X\cap(Y+Z)=X\ne0=(X\cap Y)+(X\cap Z).
\]
The inverse image under the layer projection preserves
intersections and sums, so the same distributive identity
fails in $\operatorname{Sub}_{\g}K_r$.
\end{proof}

\begin{example}
Let $p=5$. First take $n=3$. Then $d=1000$, $b=496$, $h_2=7$ and
$\dim\calQ'=13$. From \eqref{arec} we obtain
\[
 (a_0,a_1,a_2,a_3,a_4)=(1,6,17,31,49).
\]
In particular $a_3=38-6-1$ since we divide out the volume form.
Equations \eqref{sizes}--\eqref{sizerec} give
\[
 \ell_3=17000-4997-7-496=11500,\quad
 \ell_4=31000-\ell_3,\quad \ell_5=49000-\ell_4-3 .
\]
By Theorems~\ref{higherresult} and \ref{main}, all five modules
are rigid. The entries in the second column are the dimensions
of the radical layers from the head down.
\begin{center}
\begin{tabular}{@{}clrr@{}}
\toprule
 &Radical layers&Dimension&Composition length\\
\midrule
 $K_0$ & $1,\ 494,\ 10,\ 494,\ 1$&1000&16\\
 $K_1$ & $494,\ 14,\ (4490+494),\ 14,\ 494$&6000&32\\
 $K_2$ & $4490,\ 21,\ (494+494),\ 1,\ 11500$&17000&26\\
 $K_3$ & $11500,\ 19500$ &31000&2\\
 $K_4$ & $19500,\ 3,\ 29497$ &49000&5\\
\bottomrule
\end{tabular}
\end{center}
The two failures of rigidity can also be seen at $p=5$.
For $n=4$, $h_2=1+4+6=11$
and $\dim\calQ'=22$. By \eqref{layers} and \eqref{soc2exc}
the layer dimensions of $K_2$ are
\[
 \begin{aligned}
 \text{from the head}\quad &(64984,\ 33,\ 4990,\ 239993),\\
 \text{from the socle}\quad &(239993,\ 5001,\ 22,\ 64984).
 \end{aligned}
\]
The difference at the middle step comes from
$\soc^2K_2/\rad^2K_2\simeq\HH_2^*$.

For $n=5$, Lemma~\ref{powers} gives
\[
 Y_5\cap\Big(AU+\sum_i A v_i^5\Big)
 =BU\oplus\bigoplus_i\F v_i^5 .
\]
The second summand lifts by the classes of $\xi_i v_i^4$
in \eqref{shortmiddle}. In this case $\dim\LLL=32$ and
$\dim\FF_4=5$. Equations \eqref{special} and \eqref{cross}
give the layer dimensions of $K_4$ in the two orders
\[
 \begin{aligned}
 \text{from the head}\quad &(11999985,\ 37,\ 49982,\ 1,\ 28049995),\\
 \text{from the socle}\quad &(28049995,\ 6,\ 49982,\ 32,\ 11999985).
 \end{aligned}
\]
Here the two quotients $\soc^3K_4/\rad^2K_4$ and
$\soc^2K_4/\rad^3K_4$ are both isomorphic to $(\Pi\F)^{\oplus5}$
by \eqref{gap}.
\end{example}

\subsection{Outer derivations and first extensions}
For simple modules $S_1,S_2$ we take first cohomology with
coefficients in $\ubar{\Hom}_{\F}(S_1,S_2)$ with its usual
supercommutator action. We distinguish extension groups in the
restricted category from ordinary Lie superalgebra cohomology.
For the restricted cohomology of Lie superalgebras, see Yuan,
Chen and Cao \cite{YCC} and the modified construction in degrees
one and two of Bouarroudj and Ehret \cite{BE}. In what follows
we compare extensions directly. Forgetting the restricted
structure gives an injection
\[
 \ubar{\Ext}_{u(\g)}^1(S_1,S_2)
 \lhook\joinrel\longrightarrow
 H^1\big(\g,\ubar{\Hom}_{\F}(S_1,S_2)\big).
\]
Indeed a linear splitting of an extension writes its action in
upper triangular blocks. The off-diagonal block is a cocycle
by the bracket identity. A change of splitting adds a coboundary,
and an equivariant splitting is automatically $u(\g)$-linear.
Applying the same construction to a parity change of $S_2$
accounts for the odd part. We shall determine when the middle
term of an ordinary extension is automatically restricted for
the coefficients needed below.

\begin{theorem}\label{ext}
There are injections of superspaces
\begin{equation}\label{flagext}
 \Pi(E/C)\ \lhook\joinrel\longrightarrow\ N/\g
     \ \lhook\joinrel\longrightarrow\ H^1(\g,\g).
\end{equation}
The first image has dimension $2^n+2$. The second has dimension
$2^n+n+3$ and codimension $\delta_{n,3}$. More precisely,
\begin{align}
 \ubar{\Ext}^1_{u(\g)}(\F,\g)
 &\simeq H^1(\g,\g)\simeq\calQ\oplus\F^{\oplus\delta_{n,3}},
 \label{extfg}\\
 \ubar{\Ext}^1_{u(\g)}(\g,\F)
 &\simeq\Pi^{n+1} H^1(\g,\g),\qquad
 \ubar{\Ext}^1_{u(\g)}(\F,\F)=0 .
 \label{extgf}
\end{align}
The isomorphism on the right of \eqref{extfg} is as superspaces.
\end{theorem}

\begin{proof}
For $0\to\g\to N\to N/\g\to0$ the connecting map sends $\bar Y$ to
$[c_Y]$, where
\begin{align*}
 c_Y(X)&=(-1)^{|X||Y|}[X,Y]=-[Y,X],\\
 [c_Y]=0&\Longleftrightarrow\exists Z'\in\g,\ 
                   (\ad(Y-Z'))|_{\g}=0\\
 &\Longleftrightarrow Y\in\g+C_W(\g)=\g,\qquad
 C_W(\g)\subseteq C_W(V)^{\g_0}=V^{\g_0}=0 .
\end{align*}
For the last equality, a vector field commuting with all coordinate
derivatives has constant coefficients, hence lies in $V$. Commuting
also with $\g_0$ forces it to vanish because $V$ is simple and
nontrivial. Thus the connecting map is injective. From
\eqref{normform} and Lemma~\ref{middleA},
\begin{align*}
 \Pi(E/C)&\simeq D(E)/\g\subseteq N/\g\hookrightarrow H^1(\g,\g),\\
 (N/\g)/(D(E)/\g)&=\F\bar {\mathsf{Eu}}\oplus\bigoplus_i\F\bar Y_i,\\
 \dim(D(E)/\g)&=2^n+2,\qquad \dim(N/\g)=2^n+n+3 .
\end{align*}
By Bai and Liu \cite[Theorem~4.2 and Remark~4.5]{BL}, at height one,
\[
 \dim H^1(\g,\g)=\dim\Der_{\rm out}(\g)
 =n+2^n+3+[n=3]=\dim(N/\g)+[n=3] .
\]
For $n=3$ the extra class is represented by the even derivation
$\Theta$ of \eqref{thetaid}. To verify independence, suppose
$\Theta=(\ad T)|_\g$ for some $T\in N$. It vanishes on $V$ and on
$(\g_0)_{\bar0}=\sll_3$. Thus
\[
 T\in C_W(V)^{\sll_3}=V^{\sll_3}=0 .
\]
On the other hand, taking $H=x_1\xi_1\xi_2\xi_3$ in \eqref{volume}
gives $\Delta H=\xi_2\xi_3$ and
\[
 \Theta(D(\xi_2\xi_3))=D(-x_1)=-\dd1\ne0 .
\]
Since inner derivations already come from $N$, this proves
$H^1(\g,\g)\simeq (N/\g)\oplus\F[\Theta]$ in rank three.

For an ordinary extension $0\to U\to H\to\F\to0$ with $U$ restricted,
write $T_z=\rho_H(z)^p-\rho_H(z^{[p]})$, $z\in\g_{\bar0}$. Then
\begin{align*}
 [T_z,\rho_H(X)]&=\rho_H((\ad z)^pX-[z^{[p]},X])=0,\\
 T_zU&=0,\qquad T_zH\subseteq U,\qquad
 \rho_H(X)T_zH=T_z\rho_H(X)H\subseteq T_zU=0,\\
 T_zH&\subseteq U^\g,\qquad
 \g^\g=0,\quad(\g^*)^\g=(\g/[\g,\g])^*=0.
\end{align*}
Thus $T_z=0$ for $U=\g,\g^*$ and their parity changes. By \eqref{adjdual},
\begin{align*}
 \ubar{\Ext}^1_{u(\g)}(\F,\g)&=H^1(\g,\g),\\
 \ubar{\Ext}^1_{u(\g)}(\g,\F)&=\ubar{\Ext}^1_{u(\g)}(\F,\g^*)
       =\Pi^{n+1}H^1(\g,\g),\\
 \ubar{\Ext}^1_{u(\g)}(\F,\F)&\subseteq H^1(\g,\F)
       =(\g/[\g,\g])^*=0 .
 \qedhere
\end{align*}
\end{proof}

For the highest weight normalization of Section~\ref{sind}, these
formulas read
\[
 \ubar{\Ext}^1_{u(\g)}(\F,L_1)\simeq\Pi^n H^1(\g,\g),\qquad
 \ubar{\Ext}^1_{u(\g)}(L_1,\F)\simeq\Pi H^1(\g,\g).
\]
We can identify the classes contributed by $K_1$ explicitly.
By \eqref{K1} and \eqref{wseries} the invariant pairing gives
\[
 K_1/\rad^2K_1\simeq\Pi^n(W/N^\perp)\simeq\Pi N^* .
\]
Dualizing the normalizer sequence and applying $\Pi$ gives
\[
 0\longrightarrow\Pi(N/\g)^*\longrightarrow\Pi N^*
   \longrightarrow\Pi\g^*\simeq L_1\longrightarrow0 .
\]
For a homogeneous $\bar Y\in N/\g$, pushout by evaluation at
$\bar Y$ is dual, up to parity, to pullback of the normalizer
sequence along the inclusion of the line $\F\bar Y$.
That pullback represents $[c_Y]$. Thus this layer accounts precisely
for the normalizer subspace of the reverse extension group.
For $n=3$ the additional class of $\Theta$ lies outside it.

\subsection{Extensions of the simple heads by the trivial module}

Put $H_r=\rad K_r$ and let $D_r$ denote the sum of the trivial
constituents of $H_r/\rad H_r$, including their parity changes.
By \eqref{layers}, \eqref{regular} and \eqref{special},
\begin{equation}\label{trivsecond}
 D_r=\begin{cases}
 \cR,&r=2,\\
 \Pi^r(\HH_r\oplus\FF_r)^*,&r\ge3,\ r+1\ne n,\\
 \Pi\LLL^*\oplus\Pi^r\FF_r^*,&r\ge3,\ r+1=n .
 \end{cases}
\end{equation}
Let $\epsilon:K_r\twoheadrightarrow L_r$. Since $L_r$ is
nontrivial, the head sequence gives
\begin{align*}
 \ubar{\Hom}_{u(\g)}(K_r,\F)&=\ubar{\Hom}_{u(\g)}(L_r,\F)=0,\\
 \ubar{\Hom}_{u(\g)}(H_r,\F)
 &=\ubar{\Hom}_{u(\g)}(H_r/\rad H_r,\F)\simeq D_r^* .
\end{align*}
The resulting exact sequence is
\begin{equation}\label{obstruction}
 0\longrightarrow D_r^*\xrightarrow{\partial}
 \ubar{\Ext}_{u(\g)}^1(L_r,\F)\xrightarrow{\eta}
 \ubar{\Ext}_{u(\g)}^1(K_r,\F).
\end{equation}
Here $\eta=\epsilon^*$. We compute $\im\eta$ by restriction to
$\pp$ and projection to constant forms.

Write $\mathfrak l=\g_0$, $\mathfrak s=\mathfrak l_{\bar0}=\sll_n$,
and let $E_v$ be the natural $\mathfrak s$-module spanned by the $v_i$.
In the action on constant forms put
\begin{align*}
 C_{ij}&=v_i\partial_{u_j}-v_j\partial_{u_i},&
 T_i&=u_i\partial_{v_i},&
 T_{ij}&=u_i\partial_{v_j}+u_j\partial_{v_i},\\
 \mathfrak c&=\Span\{C_{ij}:i<j\},&
 \mathfrak t&=\Span\{T_i\}_i+\Span\{T_{ij}\}_{i<j}.
\end{align*}
As $\mathfrak s$-modules, with degrees given by the change in
the number of $u$'s, we have
\[
 \mathfrak l=\mathfrak c\oplus\mathfrak s\oplus\mathfrak t,\qquad
 \mathfrak c\simeq\Lambda^2 E_v,\quad
 \mathfrak t\simeq S^2 E_v^*,\qquad
 (\deg_u\mathfrak c,\deg_u\mathfrak s,\deg_u\mathfrak t)=(-1,0,1).
\]
Both odd summands are abelian.
We absorb the parity sign into the cochain by replacing a
homogeneous cocycle $\widetilde c$ of parity $e$ by
$c(X)=(-1)^{e|X|}\widetilde c(X)$. Thus for either parity we use
\begin{equation}\label{ccrule}
 c([X,Y])=Xc(Y)-(-1)^{|X||Y|}Yc(X),\qquad c_w(X)=Xw .
\end{equation}
A cochain of parity $e$ in this convention is obtained by acting
on a lift of the generator of $\Pi^e\F$.

\begin{lemma}\label{contractint}
Let $2\le r<p$, and let $P^{(a)}$ be the component of $\bp_r$
of $u$-degree $a$. The common kernel of $\mathfrak c$ is
$P^{(0)}=S^r E_v$. Suppose $a\ge1$ and $b:\mathfrak c\to P^{(a)}$
satisfies
\[
 Cb(C')+C'b(C)=0\qquad(C,C'\in\mathfrak c).
\]
Unless $a=r=n-2$, there is a unique $w\in P^{(a+1)}$ such that $b(C)=Cw$ for all $C$.
When $a=r=n-2$, the solution space of the displayed cocycle
equations is one-dimensional, spanned by $C\mapsto CU/\sigma$,
where division denotes the unique class modulo $\sigma$.
\end{lemma}

\begin{proof}
Let $R_v=\F[v_1,\ldots,v_n]$ and $R_l=R_v[v_l^{-1}]$.
By \eqref{koszul} and \eqref{bar}, the map
$\bp_r\hookrightarrow\Omega^{r+2}_0$, $[w]\mapsto\sigma w$,
is injective. Over $R_l$ we may therefore work modulo $\sigma$
in the coordinates
\[
 u_l=-v_l^{-1}\sum_{j\ne l}v_j u_j,\qquad
 Q_j=v_l^{-1}C_{lj},\qquad Q_j u_i=\delta_{ji}\quad(i,j\ne l).
\]
For $w=\sum_{I\subseteq[n]\setminus\{l\}}w_Iu_I$,
\[
 Q_jw=\sum_{I\ni j}\pm w_Iu_{I\setminus\{j\}},\qquad
 \bigcap_{j\ne l}\ker Q_j=R_l,\qquad
 (\bp_r)^{\mathfrak c}=P^{(0)} .
\]

Set $b_i=v_l^{-1}b(C_{li})$. To solve $Q_iw_l=b_i$, start
with $w_l=0$ and residuals $d_i=b_i-Q_iw_l$. At the $j$-th
step replace $w_l$ by $w_l'=w_l+u_jd_j$. Since
$Q_i d_j+Q_j d_i=0$ and $2Q_jd_j=0$, we obtain
\begin{align*}
 d_j'&=d_j-Q_j(u_jd_j)=u_jQ_jd_j=0,\\
 d_i'&=d_i-Q_i(u_jd_j)=d_i-u_jQ_jd_i\qquad(i\ne j).
\end{align*}
Thus a zero residual stays zero. After all $n-1$ steps,
$\deg_{u,v}w_l=(a+1,r-a-1)$ and, for every $C\in\mathfrak c$,
\[
 Q_j\big(b(C)-Cw_l\big)=-Cb_j+CQ_jw_l=0
 \quad\Longrightarrow\quad b(C)=Cw_l ,
\]
since the difference has $u$-degree $a>0$.

Over $\operatorname{Frac} R_v$, the difference $w_l-w_k$ is
$\mathfrak c$-invariant of positive $u$-degree, hence zero modulo
$\sigma$. The common form $\gamma=\sigma w_l$ has coefficients in
$\bigcap_l R_l=R_v$ since distinct $v_l$ are coprime. Now
\[
 \deg_{u,v}\gamma=(a+2,r-a),\qquad
 \sigma\gamma=0,\qquad \sigma b(C)=-C\gamma .
\]
For $a<r$, \eqref{koszul} gives
$\gamma=\sigma w$ with $w$ polynomial. Hence
$\sigma b(C)=\sigma Cw$, and injectivity gives $b(C)=Cw$.
Uniqueness follows from $(P^{(a+1)})^{\mathfrak c}=0$.

If $a>r$ the target is zero. For $a=r$ the same kernel formula gives
\[
 \gamma\in[r+2=n]\F U,\qquad
 \gamma=0\ \Longrightarrow\ \sigma b(C)=0\ \Longrightarrow\ b=0.
\]
When $r+2=n$, let $\sigma b_U(C)=CU$ as in \eqref{linv}. Then
\[
 \sigma\big(Cb_U(C')+C'b_U(C)\big)=-[C,C']U=0,\qquad
 b_U(C_{12})=-U_{12}\ne0 .
\]
This spans the exceptional line since $P^{(r+1)}=0$.
\end{proof}

\begin{lemma}\label{fibrecoh}
For $2\le r<p$ there is an isomorphism of superspaces
\begin{equation}\label{localfirst}
 H^1(\mathfrak l,\bp_r)\simeq
 [r=n-2]\Pi^{n-1}\F\ \oplus\
 [n=3,\ r=p-1](\Pi\F)^{\oplus3}.
\end{equation}
We use $[P,Q]=[P][Q]$ for two conditions.
\end{lemma}
\begin{proof}
Take a cocycle homogeneous of shift $s$ for the $u$-grading.
For $C\in\mathfrak c$, $A'\in\mathfrak s$ and $T\in\mathfrak t$,
\[
 (c(C),c(A'),c(T))\in P^{(s-1)}\times P^{(s)}\times P^{(s+1)} .
\]
If $s\ge1$ and $c|_{\mathfrak c}=0$, Lemma~\ref{contractint}
and \eqref{ccrule} give successively
\begin{align*}
 Cc(A')&=c([C,A'])+A'c(C)=0
     &&\Longrightarrow c(A')\in P^{(s)}\cap P^{(0)}=0,\\
 Cc(T)&=c([C,T])-Tc(C)=0
     &&\Longrightarrow c(T)\in P^{(s+1)}\cap P^{(0)}=0 .
\end{align*}
Thus for $s\ge1$ a class is determined by $c|_{\mathfrak c}$
modulo $C\mapsto Cw$, $w\in P^{(s)}$.

For $s\ge2$, apply Lemma~\ref{contractint} with $a=s-1$.
The only possible contribution has $s=r+1$ and $r=n-2$.
Define $c_U$ on all of $\g$ by
\begin{equation}\label{volcoc}
 \sigma c_U(X)=(-1)^{|X|}\Lie_X U .
\end{equation}
By \eqref{linv} and \eqref{koszul} this specifies a unique
class in $\bb_{n-2}$. Writing $x=|X|$, $y=|Y|$, we have
\begin{align*}
 \sigma\big(Xc_U(Y)-(-1)^{xy}Yc_U(X)\big)
 &=(-1)^{x+y}[\Lie_X,\Lie_Y]U=\sigma c_U([X,Y]),\\
 c_U(\mathfrak s+\mathfrak t)&=0,\qquad
 c_U(C_{12})=U_{12},\qquad |c_U|\equiv n-1\pmod2 .
\end{align*}
Since $P^{(r+1)}=0$, the restriction represents the exceptional class.

For $s<-1$ all three values vanish. For $s=-1$,
\[
 c|_{\mathfrak c+\mathfrak s}=0,\qquad
 c([A',T])=A'c(T),\qquad
 c|_{\mathfrak t}\in\Hom_{\mathfrak s}(S^2 E_v^*,S^r E_v)=0 .
\]
Indeed both modules are simple by Lemma~\ref{fibre} and duality.
For $v_i\partial_{v_j}$, $i<j$, their highest weights
$-2\eps_n$ and $r\eps_1$ take the values $0$ and $r$ on $h_1-h_2$.

Let $s=0$. Write $c(T_i)=\sum_j u_j b_j$ modulo $\sigma$.
For distinct $i,j,k$, coprimality gives
\begin{align*}
 0=c([C_{jk},T_i])&=C_{jk}c(T_i)=v_j b_k-v_k b_j,\\
 b_j&=v_j b\quad(j\ne i),&
 c(T_i)&=u_i(b_i-v_i b)=u_i f_i .
\end{align*}
The common polynomial $b$ exists since there are at least two
indices different from $i$. For $i\ne j$ we obtain
\begin{align*}
 0&=T_i c(T_j)+T_j c(T_i)
   =u_i u_j(\partial_{v_i} f_j-\partial_{v_j} f_i)\pmod\sigma,\\
 0&=[u_k u_i u_j]\,\sigma u_i u_j
          (\partial_{v_i} f_j-\partial_{v_j} f_i)
   =v_k(\partial_{v_i} f_j-\partial_{v_j} f_i).
\end{align*}
Here the coefficient is taken in the displayed order. Since
$\deg_v f_j=r-1$ and $0<r<p$,
\[
 w=\frac1r\sum_i v_i f_i,\qquad
 r\partial_{v_j}w=f_j+\sum_i v_i\partial_{v_i}f_j=r f_j .
\]
For $c'=c-c_w$ this yields
\begin{align*}
 c'(\mathfrak c)&=0,\qquad c'(T_i)=u_i(f_i-\partial_{v_i}w)=0,\\
 [C_{ij},T_i]&=u_i\partial_{u_j}-v_j\partial_{v_i}\quad(i\ne j),&
 c'([C_{ij},T_i])&=0 .
\end{align*}
These brackets generate $\mathfrak s$, so $c'(\mathfrak s)=0$.
Then $Cc'(T)=c'([C,T])-Tc'(C)=0$ and $c'(T)\in P^{(1)}\cap P^{(0)}=0$.

Finally let $s=1$. Write $b(C)=c(C)$ and $b_{ij}=b(C_{ij})$.
Define
\begin{equation}\label{wedgeobs}
 \beta_b:\Lambda^3 E_v\to S^{r+1}E_v,\qquad
 v_i\wedge v_j\wedge v_k\longmapsto
 v_i b_{jk}-v_j b_{ik}+v_k b_{ij}.
\end{equation}
For $\omega_b=\sum_{i<j}u_i u_j b_{ij}$, \eqref{koszul} gives
\begin{align*}
 \beta_b=0
 &\Longleftrightarrow \sigma\omega_b=0
 \Longleftrightarrow \omega_b=\sigma\sum_i u_i a_i\\
 &\Longleftrightarrow b_{ij}=v_i a_j-v_j a_i
        =C_{ij}\Big(\sum_l u_l a_l\Big)\quad(i<j).
\end{align*}
The operation $b\mapsto\beta_b$ is $\mathfrak s$-equivariant,
being alternation followed by symmetric multiplication. Thus
\[
 (A'\cdot b)(C)=A'b(C)-b([A',C])=Cc(A'),\qquad
 A'\cdot\beta_b=\beta_{A'\cdot b}=0 .
\]
The first paragraph therefore gives an injection
\[
 H^1(\mathfrak l,\bp_r)_{s=1}
 \lhook\joinrel\longrightarrow
 \Hom_{\mathfrak s}(\Lambda^3 E_v,S^{r+1}E_v),\qquad [c]\mapsto\beta_b ,
\]
where the right side is viewed as a vector space.

Put $W_p=\sum_i\F v_i^p$. The exterior cube is simple since the
matrix units connect its distinct monomial weight spaces. The
highest weights of the following simple modules, evaluated at
$h_1-h_2$, are
\[
 \begin{array}{c|ccc}
 &\Lambda^3 E_v&S^{r+1}E_v\ (r+1<p)& S^p E_v/W_p\\ \hline
 \text{highest weight}&\eps_1+\eps_2+\eps_3&(r+1)\eps_1&-\eps_1+\eps_2\\
 \text{value}&0&r+1&-2
 \end{array}
\]
by Lemma~\ref{fibre}. Consequently
\[
 \im\beta_b\subseteq[r=p-1]W_p,\qquad
 \mathfrak s W_p=0,\qquad
 \dim\Hom_{\mathfrak s}(\Lambda^3 E_v,W_p)=3[n=3].
\]

For $n=3$, $r=p-1$, use the three cyclic permutations $(i,j,k)$
of $(1,2,3)$ to define $b=b^{(i)}$ by
\[
 (b_{jk},b_{ki},b_{ij})=(v_i^{p-1},0,0),\qquad
 \beta_b(v_1\wedge v_2\wedge v_3)=v_i^p .
\]
Since $\beta_{A'\cdot b}=A'\cdot\beta_b=0$, the kernel
calculation above gives a unique $c(A')\in P^{(1)}$ with
$Cc(A')=(A'\cdot b)(C)$. To extend $c$ to $\mathfrak t$, set
$b_T(C)=c([C,T])-Tb(C)$. Then
\begin{align*}
 Cb_T(C')&=[C',T]b(C)-b([[C',T],C])-[C,T]b(C')+TCb(C'),\\
 Cb_T(C')+C'b_T(C)
 &=-b([[C',T],C]+[[C,T],C'])\\
 &\quad+T\big(Cb(C')+C'b(C)\big)=0
\end{align*}
by Jacobi and $b(C)\in P^{(0)}$. Lemma~\ref{contractint}
with $a=1<r$ gives a unique $c(T)\in P^{(2)}$ with $Cc(T)=b_T(C)$.

Write $F(X,Y)=Xc(Y)-(-1)^{|X||Y|}Yc(X)-c([X,Y])$.
Using $F(\mathfrak c,\mathfrak l)=0$ and Jacobi, we find
\[
 CF(X,Y)=F([C,X],Y)+(-1)^{|X|}F(X,[C,Y]).
\]
For $(X,Y)$ in $\mathfrak s\times\mathfrak s$,
$\mathfrak s\times\mathfrak t$ and $\mathfrak t\times\mathfrak t$,
in that order, the right side vanishes by the preceding step. Hence
\[
 F(\mathfrak s,\mathfrak s)\subseteq(P^{(1)})^{\mathfrak c}=0,\quad
 F(\mathfrak s,\mathfrak t)\subseteq(P^{(2)})^{\mathfrak c}=0,\quad
 F(\mathfrak t,\mathfrak t)\subseteq(P^{(3)})^{\mathfrak c}=0 .
\]
The three odd cocycles are independent modulo coboundaries since
their images under \eqref{wedgeobs} are $v_1^p,v_2^p,v_3^p$.
This proves \eqref{localfirst}.
\end{proof}

We now determine the abelianization of $\mathfrak n=\g_{>0}$.

\begin{lemma}\label{positivevanish}
The positive subalgebra $\mathfrak n$ satisfies
$\g_j=[\g_1,\g_{j-1}]$ for $j\ge2$. Moreover, for $2\le r<p$,
\[
 \ubar{\Hom}_{\mathfrak l}
   (\mathfrak n/[\mathfrak n,\mathfrak n],\bp_r)=0 .
\]
\end{lemma}
\begin{proof}
Fix $j\ge1$ with $\g_j\ne0$ and set $d'=j+2$, $e=m-d'-2$.
Then $1\le e$ and $d'+2<m$. Since $\ker D=\F1$, \eqref{parts}
gives
\begin{align*}
 \g_j&=D\Delta A_{d'+2}\simeq A_{d'+2}/(\ker\Delta)_{d'+2},\\
 \big((\ker\Delta)_{d'+2}\big)^\perp
    &=\Delta A_{m-d'}=(\im\Delta)_e .
\end{align*}
The induced perfect pairing is
\begin{equation}\label{positivepair}
 \langle D\Delta h,z\rangle_j=\int h z,\qquad
 h\in A_{d'+2},\quad z\in(\im\Delta)_e .
\end{equation}
For $X\in\mathfrak l$, integration by parts yields
\[
 \langle[X,D\Delta h],z\rangle_j
 =(-1)^{|X|}\int (Xh)z
 =-(-1)^{|X|(1+|h|)}\langle D\Delta h,Xz\rangle_j .
\]

Let $j\ge2$. Take homogeneous $f\in C_3$, $G\in A_{d'+1}$ and
$z\in(\im\Delta)_e$, so that $\Delta f=\Delta z=0$. By \eqref{bv} and \eqref{parts},
\begin{align*}
 [D(f),D(\Delta G)]&=(-1)^{|f|}D\Delta(f\Delta G),\\
 \int(f\Delta G)z
 &=(-1)^{|f|(|G|+1)+|G|}\int G\Delta(fz)
   =(-1)^{(|f|+1)|G|}\int G D(f)z .
\end{align*}
Since $D(f)z\in A_{e+1}$ and $e+1+d'+1=m$, we obtain
\[
 Z_j:=[\g_1,\g_{j-1}]^\perp
 =\{z\in(\im\Delta)_e:\ D(f)z=0\ \text{for all }f\in C_3\}.
\]
The space $Z_j$ is $\mathfrak l$-stable and graded by $\xi$-degree:
for homogeneous $f$ of $\xi$-degree $q$, $D(f)$ shifts that
degree by $q-1$. If $Z_j\ne0$, take $0\ne z\in Z_j$ of least
$\xi$-degree. Then $\mathfrak t z=0$, so
\begin{align*}
 x_i\dd j z&=-x_j\dd i z,\\
 x_jx_k\dd i z&=-x_ix_k\dd j z=x_ix_j\dd k z=-x_jx_k\dd i z=0 .
\end{align*}
Put $N=n(p-1)$ and $\pi=(p-1)\one$. For each nonzero
coefficient of $x^\alpha\xi_I$ in $z$ we have $|\alpha|\le N-1$
since $z\in\im\Delta$. Moreover,
\[
 i\in I,\quad |\pi-\alpha|\ge2
 \ \Longrightarrow\ \exists j,k:\ e_j+e_k\le\pi-\alpha
 \ \Longrightarrow\ x_jx_k\dd i z\ne0 .
\]
The last implication uses the distinct images of surviving monomials.
Thus $I\ne\varnothing$ forces $|\alpha|=N-1$.

If $z$ is purely polynomial and $e\le N-2$, apply a longest
nonzero product of $x_i\partial_{x_j}$, $i<j$, as in
Lemma~\ref{fibre}. In fixed degree their common kernel is the line
spanned by the monomial with exponents
\[
 \alpha=(\underbrace{p-1,\ldots,p-1}_{q},s,0,\ldots,0),
 \qquad e=q(p-1)+s,\quad 0\le s<p-1 .
\]
We may replace $z$ by $x^\alpha$. Since $\alpha_1>0$ and
$\alpha_n\le p-3$,
\[
 x_n^2\xi_1=\Delta(x_2\xi_2x_n^2\xi_1)\in C_3,\qquad
 D(x_n^2\xi_1)z=-\alpha_1x^{\alpha-e_1+2e_n}\ne0 ,
\]
contrary to $z\in Z_j$.

It remains to treat $x$-degree $N-1$. The only possible primitives
have $x$-degree $N$, and
\begin{align*}
 z&\in\Span\{z'_I=\Delta(x^\pi\xi_I):|I|=e-N+2\},\\
 1&\le |I|=n-j-2\le n-4,\qquad
 \operatorname{wt}z'_I=\sum_{i\in I}\eps_i .
\end{align*}
These weights are distinct for fixed $|I|$. By $\h$-stability take
$z=z'_I$, and choose $l\in I$ and distinct $a,b,c\notin I$.
Then
\begin{align*}
 f&=\xi_a\xi_b\xi_c=\Delta(x_l\xi_l \xi_a\xi_b\xi_c)\in C_3,\\
 z'_I&=(p-1)\sum_{i\in I}\pm x^{\pi-e_i}\xi_{I\setminus\{i\}},\\
 [x^{\pi-e_l-e_a}\xi_b\xi_c\xi_{I\setminus\{l\}}]D(f)z'_I
 &=\pm(p-1)^2\ne0 .
\end{align*}
Only the $i=l$ summand acted on by $-\xi_b\xi_c\xx a$
contributes. Thus $Z_j=0$, proving the bracket equality.

Consequently $\mathfrak n/[\mathfrak n,\mathfrak n]\simeq\g_1$.
A nonzero homogeneous $\mathfrak l$-map $\phi:\g_1\to\bp_r$
would be onto. Since $\mathfrak t$ raises $u$-degree, we get
\[
 \g_1/[\mathfrak t,\g_1]\twoheadrightarrow
 P^{(0)}=S^r E_v,\qquad
 S^r E_v^*\lhook\joinrel\longrightarrow
 \big((\im\Delta)_{m-5}\big)^{\mathfrak t}
\]
as $\mathfrak s$-modules, using \eqref{positivepair} and $r! \ne0$.
The image $z$ of $x_1^r$ satisfies
\[
 \operatorname{wt}z=-r\eps_1,\qquad
 (x_i\partial_{x_j}-\xi_j\partial_{\xi_i})z=0\quad(i<j).
\]
The preceding $\mathfrak t$-calculation leaves only two possibilities.
For positive $\xi$-degree we would have
\[
 |I|\ge2,\quad \sum_{i\in I}\eps_i=-r\eps_1
 \Longrightarrow I=[n]\ \text{or}\ [n]\setminus\{1\}
 \Longrightarrow r\equiv0\ \text{or}\ 1\pmod p .
\]
For a purely polynomial highest monomial we would have
\[
 \alpha_2=\cdots=\alpha_n,\quad
 \big(\alpha_j>0\Rightarrow\alpha_i=p-1\text{ for }i<j\big)
 \Longrightarrow \alpha=\pi\ \text{or}\ \alpha=r e_1 .
\]
The first has weight zero and the second has degree $r<m-5$.
Both cases contradict $2\le r<p$ and $z\ne0$.
\end{proof}

\begin{theorem}\label{bound}
For $2\le r<p$ there is a short exact sequence of superspaces
\begin{equation}\label{exactext}
 0\to D_r^*\xrightarrow{\partial}\ubar{\Ext}_{u(\g)}^1(L_r,\F)
 \xrightarrow{\eta}
 [r=n-2]\Pi\F\oplus[n=3,\ r=p-1](\Pi\F)^{\oplus3}\to0 .
\end{equation}
With $h_r=[r<n]\sum_{i=0}^r\binom ni$ as in \eqref{Hdef},
the total dimension is
\begin{equation}\label{dimfirst}
 \dim\ubar{\Ext}_{u(\g)}^1(L_r,\F)=
 \begin{cases}
 2^n+n+2+h_2+[n=3]+[n=4],&r=2,\\
 \begin{aligned}
 &h_r+[r=n-1]+n[r=p-1]\\
 &\quad{}+[r=n-2]+3[n=3,\ r=p-1],
 \end{aligned}&3\le r<p .
 \end{cases}
\end{equation}
These dimensions also equal $\dim H^1(\g,L_r^*)$.
For $r=2$ the reverse group satisfies
\[
 \ubar{\Ext}_{u(\g)}^1(\F,L_2)\simeq
 \Pi^{n+1}\ubar{\Ext}_{u(\g)}^1(L_2,\F).
\]
\end{theorem}
\begin{proof}
Write $\mathcal U=u(\g)$, $\mathcal U_{\pp}=u(\pp)$
and let $P_\bullet\to U_r$ be a projective $\mathcal U_{\pp}$-resolution.
By \eqref{factorization}, $\mathcal U$ is free over $\mathcal U_{\pp}$
on the right. Thus $\mathcal U\otimes_{\mathcal U_{\pp}}P_\bullet\to K_r$
is a projective resolution, and adjunction gives
\begin{align*}
 \ubar{\Hom}_{\mathcal U}(\mathcal U\otimes_{\mathcal U_{\pp}}P_\bullet,\F)
 &\xrightarrow{\sim}\ubar{\Hom}_{\mathcal U_{\pp}}(P_\bullet,\F),
 & f&\longmapsto f(1\otimes-),\\
 \ubar{\Ext}^1_{\mathcal U}(K_r,\F)
 &\simeq\ubar{\Ext}^1_{\mathcal U_{\pp}}(U_r,\F)
 \simeq\Pi^r\ubar{\Ext}^1_{\mathcal U_{\pp}}(\F,\bp_r).
\end{align*}
The last isomorphism uses $U_r^*=\Pi^r\bp_r$.

For a cocycle $c:\pp\to\bp_r$, use $\mathfrak n\bp_r=0$ in
\eqref{ccrule}. For $A'\in\mathfrak l$, $X,Y\in\mathfrak n$,
\[
 c([X,Y])=0,\qquad c([A',X])=A'c(X),\qquad c_w(X)=0 .
\]
Thus $c|_{\mathfrak n}=0$ by Lemma~\ref{positivevanish}.
Restriction and inflation along $\pp\twoheadrightarrow\mathfrak l$
are inverse on cohomology. For an extension $H$ of a trivial line
by $\bp_r$, the operator of Theorem~\ref{ext} satisfies
\[
 T_z H\subseteq(\bp_r)^\pp=(\bp_r)^{\mathfrak l}=0
 \qquad(z\in\pp_{\bar0}).
\]
Consequently all such extensions are restricted, and
\begin{equation}\label{shapiro}
 \ubar{\Ext}^1_{\mathcal U}(K_r,\F)
 \simeq\Pi^r H^1(\pp,\bp_r)
 \xrightarrow[\mathrm{res}]{\sim}\Pi^r H^1(\mathfrak l,\bp_r).
\end{equation}

Put $S=\soc\bb_r$ and let $\pi_0:\bb_r\to\bp_r$ denote
constant projection. Under \eqref{induced}, the dual maps are
\[
 (K_r\twoheadrightarrow L_r)^*=\Pi^r(S\hookrightarrow\bb_r),
 \qquad (U_r\hookrightarrow K_r)^*=\Pi^r\pi_0 .
\]
Since $S^\g=(\bb_r)^\g=0$, the same argument with $T_z$ applies
to both duals. Removing $\Pi^r$, the composite of $\eta$ with
\eqref{shapiro} is
\begin{equation*}
 H^1(\g,S)\longrightarrow H^1(\g,\bb_r)
 \xrightarrow{\sim}H^1(\mathfrak l,\bp_r),\qquad
 [c]\longmapsto[c]\longmapsto[\pi_0 c|_{\mathfrak l}] .
\end{equation*}
We lift the two summands of \eqref{localfirst} through this composite.
For any trivial quotient $q:M\to M'$ we use
\[
 c\in Z^1(\g,M)\quad\Longrightarrow\quad
 (qc)([X,Y])=X(qc)(Y)-(-1)^{|X||Y|}Y(qc)(X)=0
 \quad\Longrightarrow\quad qc=0 ,
\]
as $[\g,\g]=\g$.

Suppose $r=n-2$. Equations \eqref{linv} and \eqref{volcoc} give
\begin{align*}
 c_U(X)&=(-1)^{|X|}[\rho_X],&
 \bar d c_U(X)&=(-1)^{|X|}[\dif\rho_X]=0,\\
 c_U(\g)&\subseteq R_r,&
 \pi_0 c_U|_{\mathfrak l}&=c_U|_{\mathfrak l}.
\end{align*}
If $r\ge3$, then $R_r/I_r=\HH_r\oplus\FF_r$ is trivial by
\eqref{core}, so $c_U(\g)\subseteq I_r=S$.

For $n=4$, $r=2$, Proposition~\ref{fullthird} and
Lemma~\ref{b2dual} give
\[
 R_2=\cZ,\qquad \cZ/Y\simeq\HH_2,\qquad
 Y/S_1\simeq\Pi\g,\qquad S_1/S_0\simeq\Pi^n(\calQ')^* .
\]
Hence $c_U(\g)\subseteq Y$. Denote the odd projection in
\eqref{rmap} by $\nu$. For $X\in\g_j$ choose a homogeneous
primitive $c_U(X)=\dif\Phi(T)$ when the value is nonzero. Then
\begin{gather*}
 \Phi(T)\in A_{j+1}\otimes P_1,\qquad
 \diver T\in A_j,\qquad \Delta\diver T\in A_{j-2},\\
 b(X)=(-1)^{|X|}\nu(c_U(X))
      =(-1)^{|X|+|T|}D(\Delta\diver T)\in\g_{j-4}.
\end{gather*}
Set $b(X)=0$ when $c_U(X)=0$. The sign compensates for
$\nu X=(-1)^{|X|}X\nu$, so $b$ satisfies \eqref{ccrule}.
Since $\g_i=0$ for $i<-1$, Lemma~\ref{positivevanish} yields
\[
 b(V+\mathfrak l+\g_1)=0,\qquad
 b(\g_j)=b([\g_1,\g_{j-1}])=0\quad(j\ge2)
\]
by induction. Thus $c_U(\g)\subseteq\ker\nu=S_1$, and the trivial
quotient $S_1/S_0$ gives $c_U(\g)\subseteq S_0=S$.

Let $n=3$ and $r=p-1$. For each $i=1,2,3$, choose
$[c]\in H^1(\g,\bb_{p-1})$ corresponding under \eqref{shapiro}
to the class with obstruction $v_i^p$ in \eqref{wedgeobs}.
For $X\in\g_j$, $Y\in\g_k$, let $\pi_j$ denote projection
to coefficient degree $j$ and put $c_0(X)=\pi_jc(X)$. Then
\begin{align*}
 c_0([X,Y])&=\pi_{j+k}\big(Xc(Y)-(-1)^{|X||Y|}Yc(X)\big)\\
            &=Xc_0(Y)-(-1)^{|X||Y|}Yc_0(X),\\
 c_0(V)&=0,\qquad c_0|_{\mathfrak l}=\pi_0 c|_{\mathfrak l}.
\end{align*}
Since $\bar d X=(-1)^{|X|}X\bar d$, the map
$b(X)=(-1)^{|X|}\bar d c_0(X)$ is a cocycle satisfying
\[
 b(V+\mathfrak l)=0,\qquad b(\g_1)\subseteq\bp_p,\qquad
 b([A',X])=A'b(X)\quad(A'\in\mathfrak l,\ X\in\g_1).
\]
For $n=3$ the recurrence \eqref{arec} reads
\begin{align*}
 [s^j](1+s)^3/(1-s)^3&=4j^2+2 \qquad(j\ge1),\\
 a_2&=17,\qquad a_3=31,\\
 a_j&=4j^2+2-a_{j-2}-3[j=p]
     =2j^2+4j+1-3[j=p]\quad(4\le j\le p).
\end{align*}
Simplicity of $\bp_p$ and Lemma~\ref{positivevanish} now give
\[
 \dim\g_1\le\dim A_3=38<2p^2+4p-2=\dim\bp_p
 \ \Longrightarrow\ b(\g_1)=0
 \ \Longrightarrow\ b(\g)=0 .
\]
Hence $c_0(\g)\subseteq R_{p-1}$, and the quotient
$R_{p-1}/I_{p-1}\simeq\FF_{p-1}$ is trivial. Thus all three
classes lift to $I_{p-1}=S$.

We have proved surjectivity of $\eta$. By \eqref{localfirst},
\begin{align*}
 \im\eta&\simeq [r=n-2]\Pi^{r+n-1}\F
       \oplus [n=3,\ r=p-1](\Pi^{r+1}\F)^{\oplus3},\\
 \dim\ker\eta&=\dim D_r=
 \begin{cases}
 2^n+n+2+h_2+[n=3],&r=2,\\
 h_r+[r=n-1]+n[r=p-1],&3\le r<p .
 \end{cases}
\end{align*}
Here $\dim\LLL=2^n=h_{n-1}+1$ in \eqref{trivsecond}.
The exponents $r+n-1$ and $r+1$ are odd on the respective
supports. This proves \eqref{exactext} and \eqref{dimfirst}.
Finally $(L_r^*)^\g=0$ and Proposition~\ref{central} give
\begin{align*}
 \ubar{\Ext}^1_{\mathcal U}(L_r,\F)
 &\simeq\ubar{\Ext}^1_{\mathcal U}(\F,L_r^*)\simeq H^1(\g,L_r^*),\\
 L_2^*&\simeq\Pi^n\calP^*\simeq\Pi^{n+1}L_2,\\
 \ubar{\Ext}^1_{\mathcal U}(\F,L_2)
 &\simeq\ubar{\Ext}^1_{\mathcal U}(L_2^*,\F)
 \simeq\Pi^{n+1}\ubar{\Ext}^1_{\mathcal U}(L_2,\F).\qedhere
\end{align*}
\end{proof}

For example, in rank three $h_2=7$ and $h_r=0$ for $r\ge3$.
Thus \eqref{dimfirst} becomes
\[
 \dim H^1(\g,L_r^*)=
 \begin{cases}
  21 & r=2,\\
  0 & 3\le r<p-1,\\
  6 & r=p-1 .
 \end{cases}
\]
At $r=p-1$ the summand
$D_{p-1}^*=(\Pi\F)^{\oplus3}$ comes from the power classes
in Lemma~\ref{powers}, and a further three odd classes come
from \eqref{wedgeobs}. For $n=4$ and $r=2$ the corresponding
dimension is $16+4+2+11+1=34$, with the last class from
\eqref{volcoc}.

\subsection{Extensions between consecutive simple heads}

For $n\le r<p-1$ the Kac module sequence and its parity-shifted
dual are, by \eqref{regular} and \eqref{induced},
\[
 \begin{aligned}
 0&\longrightarrow L_{r+1}\longrightarrow K_r\longrightarrow L_r\longrightarrow0,\\
 0&\longrightarrow I_r\longrightarrow\bb_r
    \xrightarrow{\ \Pi\bar d\ }\Pi I_{r+1}\longrightarrow0 .
 \end{aligned}
\]
The first sequence is nonsplit since $\soc K_r=L_{r+1}$.
The connecting class of its dual has degree one. We use
Proposition~\ref{adjacent} to separate the other degrees,
evaluate three ranks in \eqref{endpointranks} and reduce the
remaining terms to individual weight spaces in
Theorem~\ref{consecutivedim}. For the coefficient grading put
\begin{align*}
 S&=I_r,& T&=\Pi I_{r+1},& E&=\Pi^e T\quad(e=0,1),\\
 B'&=\bb_r,& B''&=\Pi\bb_{r+1},& Q(w)&=\Pi\bar d w,\quad Q:B'\to B'',\\
 P&=\bp_r,& P'&=\Pi\bp_{r+1},& E_j&=\Pi^{e+1}\bar d(A_{j+1}\otimes P).
\end{align*}
Thus $\ker Q=S$, $\im Q=T$ and $E_j=0$ for $j\notin[0,m-1]$.
The action maps
\begin{equation}\label{cubicrelations}
 a_k:\g_1\otimes E_{k-1}\longrightarrow E_k,\qquad
 Y\otimes t'\longmapsto Yt',\qquad B(k)=\ker a_k
 \quad(k\ge1)
\end{equation}
are onto. Indeed $E_0=\Pi^{e+1}\bp_{r+1}$ by the linear
primitives in Proposition~\ref{top3}. Since $VE_0=0$ and $E$
is simple, PBW and Lemma~\ref{positivevanish} give
\[
 E=u(\mathfrak n)u(\mathfrak l)u(V)E_0=u(\mathfrak n)E_0,\qquad
 E_k=\Span\{Y_1\cdots Y_k w:Y_i\in\g_1,\ w\in E_0\}
     =\g_1 E_{k-1}.
\]
Fix even linear sections $s_k$ of $a_k$ and $t_j$ of the
bracket maps $\g_1\otimes\g_{j-1}\to\g_j$ for $j\ge2$.
Write $f_X(w)=f(X\otimes w)$ and $\Hom_{\bar0}$ for even
linear maps. The column spaces are parametrized by
\[
 \mathcal A_0=\Hom_{\bar0}(\mathfrak l\otimes E_0,P),
 \qquad
 \mathcal A_k=\Hom_{\bar0}(B(k),P)\quad(1\le k\le m).
\]
For $\lambda\in\mathcal A_k$, construct $f_X:E\to P$,
$X\in\pp$, supported on $\g_j\otimes E_{k-j}$.
If $k=0$, take $f|_{\mathfrak l}=\lambda$, $f|_{\mathfrak n}=0$.
If $k\ge1$, first set
\begin{equation}\label{normalf}
 f|_{\g_1\otimes E_{k-1}}=\lambda(1-s_k a_k).
\end{equation}
For $X\in\mathfrak l$ and $s_k(t')=\sum Y\otimes w$ set
\begin{equation}\label{reconstructf}
 f_X(t')=\sum\big(f_{[X,Y]}(w)-Xf_Y(w)
                              +(-1)^{|X||Y|}f_Y(Xw)\big).
\end{equation}
For $j\ge2$, $X\in\g_j$ and $t_j(X)=\sum Y\otimes Z'$, put
\[
 f_X(t')=\sum\big(f_Y(Z't')-(-1)^{|Y||Z'|} f_{Z'}(Yt')\big).
\]
These rules are linear in $\lambda$. They need only be applied
up to $j=k$.

Let $\mathcal M_k$ have two blocks. For the first we use the
action on $\ubar{\Hom}_{\F}(E,P)$, with $\mathfrak n P=0$.
The entries are the coordinates of
\begin{equation}\label{residual}
 X f_Y-(-1)^{|X||Y|}Y f_X - f_{[X,Y]}
 \qquad(X\in\mathfrak l+\g_1,\ Y\in\pp),
\end{equation}
where $(X f_Y)(w)=X(f_Y(w))-(-1)^{|X||Y|}f_Y(Xw)$.
Let $z$ run through the $2n$ coordinates and write $a_z=\partial_z$.
The second block is the restriction to $B(k+1)$ of the map
$\g_1\otimes E_k\to P'$ given by
\begin{equation}\label{jetd}
 Y\otimes w\ \longmapsto\
 \Pi\sum_z (\dif z)
 \big(f_{[a_z,Y]}(w)+(-1)^{|a_z||Y|}f_Y(a_z w)\big).
\end{equation}
Products are taken in the quotient of constant forms in degree
$r+1$. This specifies $\mathcal M_k$ using \eqref{ham},
\eqref{cartan} and ordinary linear algebra.

\begin{proposition}\label{adjacent}
For $n\le r<p-1$ and $e=0,1$ one has
\begin{equation}\label{adjrank}
 \begin{aligned}
 \dim\Ext^1_{u(\g)}(L_r,\Pi^e L_{r+1})
   &=[e=0]-\dim\Hom_{\bar0}(E_0,P)\\
   &\quad+\sum_{k=0}^{m}
       \big(\dim\mathcal A_k-\rk_{\F}\mathcal M_k\big).
 \end{aligned}
\end{equation}
The homogeneous component of degree $1$ on the dual sequence
is one-dimensional for $e=0$ and zero for $e=1$. All further
contributions have degrees $-k$, $0\le k\le m$.
\end{proposition}

\begin{proof}
By Proposition~\ref{top3}, duality gives
\begin{align*}
 \Ext^1_{u(\g)}(L_r,\Pi^e L_{r+1})
 &\simeq\Ext^1_{u(\g)}(\Pi^{e+r+1} I_{r+1},\Pi^r I_r)
 \simeq\Ext^1_{u(\g)}(E,S).
\end{align*}
Write $\Ext^1$ for restricted extensions in this proof.
By \eqref{core} the two quotients of $B''/T$ are
$\Pi(R_{r+1}/I_{r+1})$ and $I_{r+2}$. The first is trivial,
and $I_{r+2}$ is distinct from both parities of $I_{r+1}$,
also when $r+2=p$, by the argument after \eqref{sizerec}. Thus
\[
 \Hom_\g(E,B')=\Hom_\g(E,S)=0,\qquad
 \Hom_\g(E,B''/T)=0,\qquad \dim\Hom_\g(E,T)=[e=0] .
\]
Factor $Q$ as $B'\xrightarrow{q}T\xrightarrow{i}B''$.
The two exact sequences yield
\begin{align*}
 0&\longrightarrow\Ext^1(E,T)\xrightarrow{i_*}\Ext^1(E,B''),\\
 0&\longrightarrow\Hom_\g(E,T)\xrightarrow{\partial}\Ext^1(E,S)
 \longrightarrow\Ext^1(E,B')\xrightarrow{q_*}\Ext^1(E,T).
\end{align*}
Since $\ker Q_*=\ker(i_*q_*)=\ker q_*$, we get
\begin{equation}\label{adjker}
 0\to\Hom_\g(E,T)\to\Ext^1(E,S)\to
 \ker\big(\Ext^1(E,B')\xrightarrow{Q_*}\Ext^1(E,B'')\big)\to0 .
\end{equation}
For $e=0$ choose an even linear section $s:T_j\to B'_{j+1}$ of
$q$ in each degree. The connecting class is given by
\[
 \partial(1_T)=[X\mapsto Xs-sX],\qquad
 (Xs-sX)T_j\subseteq S_{j+i+1}\quad(X\in\g_i).
\]
This is the degree-one contribution of the dual Kac module sequence.

We reduce the kernel in \eqref{adjker} to constant coefficients.
Let $D=B'$ or $B''$, let $P_D$ be its constant part, and write
$\pi_D:D\to P_D$ for projection. Set $R=u(V)$ and
$\partial_{\alpha,I}=\partial_x^\alpha\partial_{\xi_I}$.
For $w\in P_D$ the map $\Psi_D$ below satisfies
\begin{align*}
 \Psi_D:D&\longrightarrow\ubar{\Hom}_{\F}(R,P_D),&
 \Psi_D(b)(c)&=\pi_D(cb),\\
 \pi_D\big(\partial_{\alpha,I}(x^\beta\xi_J w)\big)
 &=\pm\delta_{\alpha\beta}\delta_{IJ}\alpha!\,w,&
 \Psi_D(ab)(c)&=\Psi_D(b)(ca).
\end{align*}
Here products with $w$ are read inside the parity shift for $B''$.
Since $\alpha!\ne0$, $\Psi_D$ is bijective. For any $R$-module $M'$
we obtain inverse maps
\[
 \begin{aligned}
 \Hom_R(M',D)&\longrightarrow\Hom_{\bar0}(M',P_D),&
 h&\longmapsto\pi_D h,\\
 \Hom_{\bar0}(M',P_D)&\longrightarrow\Hom_R(M',D),&
 b&\longmapsto\big[w\mapsto\Psi_D^{-1}(c\mapsto b(cw))\big].
 \end{aligned}
\]
The right-hand functor in the first line is exact. Hence $D$ is
injective over $R$, and an extension of $E$ by $D$ has a
$V$-linear section. In this splitting the action and the
off-diagonal part of the bracket are
\begin{align*}
 \rho(X)&=\begin{pmatrix}X_D&F_X\\0&X_E\end{pmatrix},
    \qquad F_a=0\quad(a\in V),\\
 F_{[X,Y]}&=X_DF_Y-(-1)^{|X||Y|}F_YX_E
        -(-1)^{|X||Y|}Y_DF_X+F_XY_E .
\end{align*}
Taking $X=a\in V$ gives
\begin{equation}\label{cocpartial}
 a(F_Y(w))=F_{[a,Y]}(w)+(-1)^{|a||Y|}F_Y(aw).
\end{equation}
Taking $X,Y\in\pp$ and applying $\pi_D$ gives a cocycle
$f_X=\pi_D F_X$, since $\pi_D X=X\pi_D$ on $\pp$.

Conversely, identify $\g/V$ with $\pp$ as superspaces and take
$M'=(\g/V)\otimes E$ in the inverse map above. The unique
$V$-linear lift of $f$ satisfies
\[
 F_X(w)=\Psi_D^{-1}\big(c\mapsto f(c\cdot(\bar X\otimes w))\big),
 \qquad c\in R,\quad\bar X=X+V .
\]
To check the bracket, put $\mathcal R(X,Y)=[\rho(X),\rho(Y)]
-\rho([X,Y])$. By \eqref{cocpartial} and Jacobi,
\[
 \mathcal R(a,-)=0,\quad
 [\rho(a),\mathcal R(X,Y)]
 =\mathcal R([a,X],Y)+(-1)^{|a||X|}\mathcal R(X,[a,Y])
 \quad(a\in V).
\]
Thus its only possible nonzero block $\mathcal R_{12}$ is
$R$-linear on $(\g/V)^{\otimes2}\otimes E$. For $X,Y\in\pp$,
\[
 \pi_D\mathcal R_{12}(X,Y)=X f_Y-(-1)^{|X||Y|}Y f_X-f_{[X,Y]}=0 .
\]
The inverse map gives $\mathcal R_{12}=0$. When $D=B'$ the
resulting extension is restricted, since
\[
 T_z=\rho(z)^p-\rho(z^{[p]})
 =\begin{pmatrix}0&t_z\\0&0\end{pmatrix},\qquad
 [T_z,\rho(X)]=0\ \Longrightarrow\ t_z\in\Hom_\g(E,B')=0 .
\]
For $D=B''$ we only test splitting of the restricted pushout.
Changing a $V$-linear section by $h:E\to D$ gives
\[
 F_X'=F_X+X_Dh-hX_E,\qquad
 f_X'=f_X+(\delta b)_X,\qquad
 (\delta b)_X=Xb-bX,\quad b=\pi_D h .
\]
All even $b:E\to P_D$ occur by the inverse formula.

Take $D=B'$ and split $f$ into components supported on
$\g_j\otimes E_{k-j}$. The lift of such a component has degree
$-k$. Indeed, for $c\in R_{-d}$, $X\in\g_j$ and $w\in E_l$,
\[
 \pi_D(cF_X(w))=f(c\cdot(\bar X\otimes w))=0
 \quad\text{unless }j+l-d=k .
\]
Since $\pp$ is generated by $\mathfrak l+\g_1$, for $k>m$ the
identities $E_k=E_{k-1}=0$ force $f=0$.

For $k\ge1$, write $f_1=f|_{\g_1\otimes E_{k-1}}$. Since
$\mathfrak n P=0$, the unique normalization $f'_1s_k=0$ is
\[
 (\delta b)|_{\g_1\otimes E_{k-1}}=-b a_k,\qquad
 b=f_1s_k,\qquad f'_1=f_1(1-s_ka_k)=\lambda(1-s_ka_k),
 \quad\lambda=f_1|_{B(k)} .
\]
For a normalized cocycle, $X\in\mathfrak l$, $Y\in\g_1$ and
$Z'\in\mathfrak n$, the bracket identity gives
\begin{align*}
 f_X(Yw)&=f_{[X,Y]}(w)-Xf_Y(w)+(-1)^{|X||Y|}f_Y(Xw),\\
 f_{[Y,Z']}(w)&=f_Y(Z'w)-(-1)^{|Y||Z'|}f_{Z'}(Yw).
\end{align*}
These are precisely the recursions following \eqref{normalf}.
Conversely the first block \eqref{residual} tests all brackets.
For the block action on $P\oplus E$ with off-diagonal block $f$,
put $\mathfrak a=\{X\in\pp:\mathcal R(X,\pp)=0\}$. For
$X,Y\in\mathfrak a$ and $Z\in\pp$, Jacobi gives
\[
 \mathcal R([X,Y],Z)=[\rho(X),\mathcal R(Y,Z)]
   -(-1)^{|X||Y|}\mathcal R(Y,[X,Z])=0 .
\]
Thus $\mathfrak a\supseteq\mathfrak l+\g_1$ implies $\mathfrak a=\pp$.
For $k=0$ the two inducing modules are distinct, whence
\[
 \ker(\delta|_{\Hom_{\bar0}(E_0,P)})
 =\Hom_{\mathfrak l}(\Pi^{e+1}\bp_{r+1},\bp_r)=0 .
\]

Finally write $g_Y=\pi_{B''} QF_Y$. Applying \eqref{cocpartial}
to $a_z=\partial_z$ gives, for $Y\in\g_1$ and $w\in E_k$,
\begin{align*}
 g_Y(w)&=\Pi\sum_z(\dif z)\,\pi_{B'}(a_z F_Y(w))\\
 &=\Pi\sum_z(\dif z)
       \big(f_{[a_z,Y]}(w)+(-1)^{|a_z||Y|}f_Y(a_z w)\big).
\end{align*}
Since $QF$ has degree $-(k+1)$, the normalization just proved
applies to $g_1'=g|_{\g_1\otimes E_k}$ with target $P'$. Thus
\[
 Q_*[F]=0
 \Longleftrightarrow g_1'(1-s_{k+1}a_{k+1})=0
 \Longleftrightarrow g_1'|_{B(k+1)}=0 .
\]
This is \eqref{jetd}. Combining the two blocks yields
\begin{align*}
 \dim(\ker Q_*)_{-k}
   &=\dim\ker\mathcal M_k-[k=0]\dim\Hom_{\bar0}(E_0,P),\\
 \dim\Ext^1(E,S)
   &=[e=0]+\sum_{k=0}^m\dim(\ker Q_*)_{-k}.
\end{align*}
Substituting $\dim\ker\mathcal M_k=\dim\mathcal A_k-\rk_\F\mathcal M_k$
proves \eqref{adjrank}.
\end{proof}

\begin{lemma}\label{leviadjacency}
Let $n\le r\le p-2$, $s=r+1$ and $W_v=E_v$. Then
\[
 \dim\Ext^1_{u(\mathfrak l)}(\Pi^{e+1}\bp_s,\bp_r)
       =[n=3][e=0].
\]
The same formula holds for ordinary extensions.
\end{lemma}
\begin{proof}
Write $P_j^{(a)}$ for the component of $\bp_j$ of $u$-degree $a$
and $V_j=S^j W_v$. We first give a presentation of $\bp_s$
over $\Lambda(\mathfrak t)$. Its generators are $V_s$ and its
relations are generated by
\[
 N=\ker(\mathfrak t\otimes V_s\longrightarrow P_s^{(1)}).
\]
Indeed, for $i\ne j$, the degree-one relations include
\[
 T_i v^\alpha=0\quad(\alpha_i=0),\qquad
 T_{ij}v^\alpha=
 \frac{\alpha_i}{\alpha_j+1}T_jv^{\alpha-e_i+e_j}
 +\frac{\alpha_j}{\alpha_i+1}T_iv^{\alpha-e_j+e_i}.
\]
Terms with zero numerator are omitted. All remaining denominators
are at most $s<p$. Anticommuting the off-diagonal factors to the
right reduces every word to a linear combination of
\[
 \left(\prod_{i\in I}(\beta_i+1)^{-1}\right)
 \left(\prod_{i\in I}T_i\right)v^{\beta+\one_I}
       \longmapsto u_Iv^\beta,\qquad |\beta|+|I|=s .
\]
Here the factors are ordered by increasing index. Before imposing
multiples of $\sigma$, these images form a basis of the ordinary
constant forms. The relations $\sigma V_{s-2}=0$ lie in degree one,
and applying the same ordered products to them gives
$\sigma u_Iv^\beta=0$ for $|I|+|\beta|=s-2$, since $T_i\sigma=0$.
As $n<s<p$, these are all the remaining relations.

Split an ordinary extension linearly. For $w\in\bp_s$, denote the
off-diagonal action on $\Pi^{e+1}w$ by $b_X(w)$. Decompose into
integer shifts $a$ so that
\[
 b_X(P_s^{(j)})\subseteq P_r^{(j+a+\deg_u X)},\qquad
 a\equiv e+1\pmod2 .
\]
For a fixed shift it suffices to lift $V_s$ equivariantly for
$\mathfrak c+\mathfrak s$ and check the relations $N$. In fact,
if $j_0$ is such a lift on the shifted generators, then
\[
 b_N:\Pi^{e+1}N\longrightarrow P_r^{(a+1)},\qquad
 \sum T\otimes w\longmapsto\sum Tj_0(w)
\]
is $\mathfrak s$-linear and $\mathfrak c b_N=0$. For $C\in\mathfrak c$
this follows from
\[
 \sum CTj_0(w)=\sum[C,T]j_0(w)=j_0\Big(\sum[C,T]w\Big)=0 .
\]
The last equality holds since $C V_s=0$ and $\sum Tw=0$.
The generator shift contributes the same factor $(-1)^{e+1}$
to each term of $\sum Tw=0$.
By Lemma~\ref{contractint}, $b_N=0$ unless $a=-1$.
Once the relations vanish, the presentation extends $j_0$
to a $\mathfrak t$-linear section. Commuting $\mathfrak s$ and
$\mathfrak c$ past successive factors $T$ proves equivariance
for $\mathfrak l$, since $[\mathfrak s,\mathfrak t]\subseteq\mathfrak t$
and $[\mathfrak c,\mathfrak t]\subseteq\mathfrak s$.

We will use the integral weights
$\operatorname{wt}(v_i)=e_i$, $\operatorname{wt}(u_i)=-e_i$.
For an $\mathfrak s$-map each component of weight shift
$\gamma\in\Z^n$ is again an $\mathfrak s$-map, since each matrix
unit has a fixed shift. A nonzero component with simple target
$V_j$ is onto. Commutation with $h_i-h_{i+1}$ gives
$\gamma_i\equiv\gamma_{i+1}\pmod p$.

If $a<0$ the lift on $V_s$ is automatic. When $a=-1$, the map
$b_N$ is the restriction of the $\mathfrak s$-map
$\mathfrak t\otimes V_s\to V_r$ given by $b_T$.
For a nonzero component, lifting $v_i^r$ and $v_l^r$ with
$l\ne i$ gives respectively
\[
 \gamma_i\ge r-s=-1,\qquad\gamma_i\le2,\qquad
 \sum_i\gamma_i=r-(s-2)=1 .
\]
As $p>3$, all entries would be equal, which is impossible.

For $a=0$ the lift on $V_s$ is killed by $\mathfrak c$.
To split the $\mathfrak s$-action, put
$F_{ij}=E_{ij}-\delta_{ij}1_n/n\in\sll_n$, with $E_{ij}$ the
matrix units. The elements $Z_d=\tr((F_{ij})^d)$, $d=2,3$, are
central in $U(\mathfrak s)$. In the commutator with $F_{ab}$ the
successive terms cancel by
$[F_{ab},F_{ij}]=\delta_{bi}F_{aj}-\delta_{aj}F_{ib}$.
On $V_j$, write $D_{il}=v_i\partial_{v_l}$. Then
\begin{align*}
 \sum_l D_{il}D_{lb}&=(j+n-1)D_{ib},&
 F_{il}&=D_{il}-\delta_{il}j/n,\\
 Z_2|_{V_j}&=z_2(j)1,& z_2(j)&=(n-1)j(j+n)/n,\\
 Z_3|_{V_j}&=z_3(j)1,& z_3(j)&=(j+n-1-2j/n)z_2(j).
\end{align*}
Equality of both scalars for $j=r,s$ would give
$(1-2/n)z_2(r)=0$, and hence $r+n=s+n=0$ in $\F$.
Since $3\le n\le p-2$ and $0<r<s<p$, this is impossible.
For $d$ separating the two scalars, the operator
$(Z_d-z_d(r))/(z_d(s)-z_d(r))$ on the degree-zero extension
kills the submodule and induces the identity on $V_s$.
Its image gives the required lift.

Suppose $a>0$. On $V_s$ the equations for $\mathfrak c$ are
\[
 C b_{C'}(w)+C'b_C(w)=0 .
\]
For $a\ge2$, Lemma~\ref{contractint} removes $b_C$ on $V_s$
by a change of lift, since $r\ge n$. Once $b_C(V_s)=0$,
\[
 C b_X(w)=0\quad(X\in\mathfrak s),\qquad
 b_X(w)\in P_r^{(a)}\cap V_r=0 .
\]
For $a=1$, applying \eqref{wedgeobs} pointwise leaves exactly
the obstruction
\[
 \beta:\Lambda^3 W_v\otimes V_s\longrightarrow V_s,\qquad
 (v_i\wedge v_j\wedge v_l)\otimes w\longmapsto
 v_i b_{C_{jl}}(w)-v_j b_{C_{il}}(w)+v_l b_{C_{ij}}(w).
\]
Indeed $X b_C(w)-b_C(Xw)-b_{[X,C]}(w)=C b_X(w)$ for
$X\in\mathfrak s$, so $\beta$ is $\mathfrak s$-linear. If
$\beta=0$, the kernel calculation following \eqref{wedgeobs}
removes $b_C(V_s)$ as above. A nonzero component of $\beta$
would have
\[
 -1\le\gamma_i\le0,\qquad \sum_i\gamma_i=-3.
\]
Thus $n=3$, and $\dim\Hom_{\mathfrak s}(\Lambda^3 W_v\otimes V_s,V_s)=1$
in this case. The shift $a=1$ requires $e=0$.

We construct this class. For $n=3$ put $C_i=C_{jl}$ for cyclic
$(i,j,l)$ and write $\Omega^s_0$ for ordinary constant forms.
Use the identification
\[
 J:S^{r-1}W_v\xrightarrow{\sim}P_r^{(2)},\qquad
 J(v_i b)=\wh i b,\qquad C_i J(b')=u_i b'.
\]
Indeed $v_j\wh i-v_i\wh j=\sigma U_{ij}$ gives precisely the
relations, with inverse $\wh i b\mapsto v_i b$.
On $\Pi\Omega^s_0$ define
\[
 b^0_{C_i}(w)=[\partial_{v_i}w],\qquad
 b^0_{\mathfrak s+\mathfrak t}(w)=0 .
\]
These maps satisfy the cocycle identity. The map
$C_i\mapsto\partial_{v_i}$ is $\mathfrak s$-equivariant by
$\Lambda^2 W_v\simeq W_v^*$, and
\[
 [T,\partial_{v_i}]=0,\qquad
 [C_i,\partial_{v_j}]+[C_j,\partial_{v_i}]=0
 \quad(T\in\mathfrak t).
\]
Choose an odd linear map $h:\Omega^s_0\to P_r$ of $u$-shift one
with $h(\sigma a)=-J(a_{[0]})$, where $a_{[0]}$ is the pure
$v$-part. This prescription is well defined by \eqref{koszul}.
Set
\[
 b_X(w)=b_X^0(w)+Xh(w)-(-1)^{|X|}h(Xw).
\]
For $X\in\mathfrak s+\mathfrak t$ one has $b_X(\sigma a)=0$
by equivariance of $J$ and $P_r^{(3)}=0$. For $C_i$ one gets
\[
 b_{C_i}(\sigma a)=u_i a-u_i a_{[0]}+J((C_i a)_{[0]})=0,
 \qquad J(C_i u_j b)=-u_i u_j b\quad(b\in\F[v]).
\]
Hence $b$ descends to $\Pi\bp_s$. Its obstruction is unchanged
by $h$ and on the volume element it is
$\sum v_i\partial_{v_i}w=s w\ne0$ for $0\ne w\in V_s$.
Finally, the $p$-defect of any ordinary extension factors through
$\Hom_{\mathfrak l}(\Pi^{e+1}\bp_s,\bp_r)=0$ as in
\eqref{adjker} and its proof. This proves the assertion.
\end{proof}

\begin{proposition}\label{zerojet}
For $n\le r\le p-2$ the matrix of degree zero in
Proposition~\ref{adjacent} has rank
\begin{equation}\label{zerojetvalue}
 \rk_\F\mathcal M_0=\dim\mathcal A_0-\dim\Hom_{\bar0}(E_0,P)
                    -[n=3][e=0].
\end{equation}
\end{proposition}
\begin{proof}
The first block for $k=0$ is precisely the ordinary cocycle test
on $\mathfrak l$. The coboundary map is injective and all its
values pass the second test. By Lemma~\ref{leviadjacency} we need
only check \eqref{jetd} on the class just constructed, with
$n=3$, $e=0$ and $s=r+1$.

For $Y\in\g_1$ put $y=|Y|$ and take $w\in\Omega^s_0$.
We suppress the final $\Pi$ in \eqref{jetd}. Write
$h_A(z w')=(-1)^{|z|}z h(w')$ on forms with linear coefficients.
Since $[a_z,Y]w=a_z(\Lie_Y w)$ and
$\bar d\,\Lie_Y h(w)=0$, the expression to be tested is
\begin{align}
 G(Y,w)&=\sum_z (\dif z)b_{[a_z,Y]}(w)\notag\\
 &=G^0(Y,w)-\bar d h_A((-1)^y\Lie_Y w),&
 G^0(Y,w)&=\sum_z(\dif z)b^0_{[a_z,Y]}(w).
 \label{secondtest}
\end{align}
We show that it depends only on the class of
$(-1)^y\Lie_Y w=\dif\iota_Y w$ in $\bb_s$.

Write $\widehat\xi_i=\xi_j\xi_l$ for cyclic $(i,j,l)$.
Define a linear map $H$ on $A_2\otimes\Omega^r_0$ by
\[
 H(\widehat\xi_i a)=u_i a,\qquad
 H(x_i\xi_j a)=\delta_{ij}J(a_{[0]}),\qquad
 H(x_i x_j a)=0 .
\]
Its values are in $\bp_s$, with $J:S^{s-1}W_v\to P_s^{(2)}$
now taken in degree $s$. For $Y=D(f)$ and $f\in C_3$,
decompose $f$ by exterior degree. Its degree-two part is
$\sum_{i,j}M_{ij}x_i\widehat\xi_j$ with $M_{ij}=M_{ji}$
by $\Delta f=0$. There is no degree-three part. The coefficients
of $x_l\xi_l$ in each quadratic $\partial_z f$ sum to zero,
since $\Delta\partial_z f=0$. Consequently
\begin{align*}
 \iota_Y w&=\sum_i\big((-1)^{|f|}(\dd i f)\partial_{u_i}w
                             +(\xx i f)\partial_{v_i}w\big),\\
 H(\iota_Y w)&=\sum_{i,j}M_{ij}u_j\partial_{v_i}w
             =\sum_{i,j}M_{ij}u_i\partial_{v_j}w=G^0(Y,w).
\end{align*}

We verify the required descent directly. Write
\[
 \alpha=\sum_i\widehat\xi_i a_i+\sum_{i,j}x_i\xi_j b_{ij}
                       +\sum_{i\le j}x_ix_j c_{ij},\qquad
 \dif\alpha=\sigma\eta,\qquad
 \eta=\sum_i(x_i d_i+\xi_i t_i).
\]
Let $\epsilon_{ijl}$ be the alternating symbol. Comparing the
coefficients of $\xi_l$ with $u$-degree zero gives
\[
 \sum_{i,j}\epsilon_{ijl}v_j(a_i)_{[0]}=0\quad(l=1,2,3)
 \ \Longrightarrow\ (a_i)_{[0]}=v_i a'
 \ \Longrightarrow\ \sum_i u_i(a_i)_{[0]}=0\pmod\sigma .
\]
Write $(a_i)_{[1]}=\sum_h u_h a_{ih}'$. At $\xi_l u_h$ we get
\begin{align*}
 \sum_{i,j}\epsilon_{ijl}v_j a_{ih}'-(b_{hl})_{[0]}
    &=-v_h(t_l)_{[0]},\\
 H(\alpha)&=J\left(\sum_{i,h,j}\epsilon_{ihj}v_j a_{ih}'
                              +\sum_l(b_{ll})_{[0]}\right)
            =J\left(\sum_l v_l(t_l)_{[0]}\right).
\end{align*}
Terms of $u$-degree three vanish in $\bp_s$.
On the other hand,
\[
 0=\sigma\dif\eta\ \Longrightarrow\
 0=\sigma\sum_l v_l(t_l)_{[0]}
 \ \Longrightarrow\ \sum_l v_l(t_l)_{[0]}=0 .
\]
Thus $H(\alpha)=0$. Also $\bar d h_A(\sigma\eta)=0$ since
the $x_i$-terms have three $u$'s after differentiation,
and the $\xi_l$-terms give $-J(\sum_l v_l(t_l)_{[0]})$.
Applying these identities to $\alpha=\sum\iota_Y w$ proves
\[
 \sum(-1)^y\Lie_Y w=0\ \text{in }\bb_s
 \quad\Longrightarrow\quad \sum G(Y,w)=0 .
\]
This is exactly \eqref{jetd} on $B(1)$. The nonzero obstruction
$s\,1_{V_s}$ therefore contributes one even class in degree zero,
proving \eqref{zerojetvalue}.
\end{proof}

\begin{lemma}\label{lastjet}
The matrix $\mathcal M_m$ has full column rank for both parities.
\end{lemma}
\begin{proof}
Put $\omega(a,w)=\Pi^{e+1}\bar d(a w)$ for $a\in A$ and $w\in P$.
Since $E_m=0$, the first block of $\mathcal M_m$ makes
\[
 \lambda:\g_1\otimes E_{m-1}\to P
\]
an $\mathfrak l$-map. Let $Y=D(x_1^3)$ and take
$Z=D(f)\in\g_1$ with $\dd1 f=0$. For $j\ne1$ put $a=t/x_j$.
The quadratic coefficients of $Y$ and the linear coefficients
of its action on constant forms are divisible by $x_1$.
Consequently $Y\omega(a,w)=0$. Since $[Y,Z]=0$, the cocycle identity
for $Y,Z$ gives
\[
 \lambda(Y\otimes Z\omega(a,w))=(-1)^{|Y||Z|}\lambda(Z\otimes Y\omega(a,w))=0 .
\]
The coefficient action satisfies $Za=0$ by \eqref{parts},
as $Za\in A_m$ and $\diver Z=0$. Moreover $az=0$ for every
coordinate $z\ne x_j$. Hence
\[
 Z\omega(a,w)=\pm\omega(t,D(\xx j f)w),\qquad
 \lambda\big(Y\otimes\omega(t,D(\xx j f)w)\big)=0.
\]
Take $f=x_jx_i^2$, and then $f=x_jx_i\xi_b$ with
$i\ne b$, $b\ne1$ and $j\notin\{1,b\}$. These $\Delta$-closed monomials are in
$C_3$ by \eqref{homology} and the degree bound on $\Delta t$.
Their derivatives give, up to nonzero scalars, $T_i$ and
$D(x_i\xi_b)$. On pure polynomials the latter acts by
$v_b\partial_{v_i}$. Thus
\begin{align*}
 \sum_i T_i P&=\bigoplus_{a>0}P_r^{(a)},\\
 \sum_{b\ne1,\ i\ne b}v_b\partial_{v_i}V_r
     &\supseteq\Span\{v^\alpha:|\alpha|=r,\ \alpha\ne r e_1\}.
\end{align*}
Here $V_r=S^r E_v$. The first equality follows by writing
$u_i u_I v^\alpha=T_i(u_I v^{\alpha+e_i})/(\alpha_i+1)$
for $i\notin I$. For the second inclusion apply
$v_b\partial_{v_1}$ to $v^{\alpha+e_1-e_b}$ with $\alpha_b>0$.
It remains to consider $w_0=\lambda(Y\otimes\omega(t,v_1^r))$.

The operators in $\mathfrak t$ and $D(x_i\xi_b)$, $b\ne1$, $i\ne b$,
commute with $Y$ and kill $t$. Their images on $v_1^r$ have just
been eliminated. Hence they kill $w_0$. In particular $w_0$ is
killed by $\mathfrak t$ and all $v_b\partial_{v_i}-u_i\partial_{u_b}$
with $b$ preceding $i$ in the order $2,3,\ldots,n,1$.
The common kernel in $P$ is a line by the proof of
Lemma~\ref{labelunique}, with decreasing auxiliary degrees on the $x_i$ in the order
$1,n,n-1,\ldots,2$. Explicitly,
\[
 w_*=\wh2 v_2^{r-n+1}\ne0,\qquad
 \sigma w_*=U v_2^{r-n+2},\qquad
 D(x_2\xi_3)(\sigma w_*)=(r-n+2)U v_3 v_2^{r-n+1}\ne0 .
\]
Indeed the chosen positive operators kill $\sigma w_*$, and
multiplication by $\sigma$ is injective on $P$ by \eqref{koszul}.
The coefficients satisfy $2\le r-n+2<p$. Thus
$w_0\in\F w_*\cap\ker D(x_2\xi_3)=0$.

Finally $\g_1$ is generated over $\mathfrak l$ by $Y$.
The even matrix units first generate all polynomial cubics.
To obtain $D\Delta(x^\alpha\xi_I)$ with $|\alpha|+|I|=5$
and $|I|\ge2$, take distinct $i,j\in I$. By \eqref{ham},
\[
 [D(\xi_i\xi_j),D\Delta(x^{\alpha+e_i}\xi_{I\setminus\{j\}})]
      =\pm(\alpha_i+1)D\Delta(x^\alpha\xi_I).
\]
The other term contains $\xi_i^2$, and $\alpha_i+1\le4<p$.
Induction on $|I|$ proves the assertion. The subspace
$\{X:\lambda(X\otimes E_{m-1})=0\}$ is $\mathfrak l$-stable
and contains $Y$, so $\lambda=0$.
\end{proof}

To give a formula for the remaining degrees we use the integral
weights of Lemma~\ref{leviadjacency}, assigning $x_i$ weight $-e_i$
and $\xi_i$ weight $e_i$. Then $D,\Delta,\bar d$ have weight zero.
Choose the sections $s_k,t_j$ to preserve integral weight. This is
possible since both surjections preserve it. We continue to use
$B(k)$ for the kernel in \eqref{cubicrelations}.

\begin{lemma}\label{weightsurv}
For $1\le k<m$ let $\Gamma_{k,e}$ consist of the integer tuples
$\gamma_1\le\cdots\le\gamma_n$ satisfying
\begin{equation}\label{gammabounds}
 \begin{gathered}
 -2\le\gamma_i\le 3+\min(k-1,p-1),\qquad
 \gamma_i\equiv\gamma_j\pmod p,\\
 h=\tfrac12\left(k+3-\sum_i\gamma_i\right)\in\Z,\qquad
 h\equiv e+1\pmod2,\\
 \max(1,k-n(p-1))\le h\le\min(k,n)+\min(3,n-1).
 \end{gathered}
\end{equation}
Only permutations of these shifts can contribute to
$\ker\mathcal M_k$. In particular $\mathcal M_1$ has full column
rank for $e=0$.
\end{lemma}
\begin{proof}
For a solution the bracket identity on $\mathfrak l\times\g_1$
gives, for $b=\sum Y\otimes w\in B(k)$,
\[
 \lambda(Xb)-X\lambda(b)=f_X\Big(\sum Yw\Big)=0 .
\]
A nonzero component of integral shift $\gamma$ is therefore onto
$P$, by simplicity. The equations separate by shift, and the
Cartan relations give the congruences in \eqref{gammabounds}.
To lift $v_i^r$, use $E_{k-1}=\Pi^{e+1}\bar d(A_k\otimes P)$.
The largest possible $i$-th source weight is $1+1+r$.
To lift $u_i v_j^{r-1}$, $j\ne i$, use instead
$E_{k-1}\subseteq\Pi^{e+1}(A_{k-1}\otimes\bp_{r+1})$.
The smallest possible $i$-th source weight is
$-3-\min(k-1,p-1)-1$. This proves both bounds on $\gamma_i$.

Take an input from $D(f)\otimes\Pi^{e+1}\bar d(gw)$, with
$\deg_\xi f=b$, $\deg_\xi g=c$, $\deg_u w=a$. If its output has
$u$-degree $l$, weight and parity give
\begin{align*}
 \sum_i\gamma_i&=r-2l-(2b-3)-(2c-k)-(r-2a),\\
 h&=b+c+l-a,\qquad l\equiv b+1+e+c+a\pmod2 .
\end{align*}
Taking $l=0$ gives the upper bound, since $C_3=\Delta A_5$.
For the lower bound write the input using
$A_{k-1}\otimes\bp_{r+1}$, with the corresponding degrees $c',a'$.
For $l=n-1$ we have
\[
 h=1+b+c'+n-1-a'\ge 1+\max(0,k-1-n(p-1)).
\]
Both output degrees occur in $P$. Coordinate permutations preserve
the action and the differential, so permuted shifts have equal
multiplicities. Indeed, $\lambda=f_1|_{B(k)}$ is unchanged
by a coboundary. Permuting coordinates and then normalizing with
the chosen sections therefore induces an isomorphism on solutions.

If $k=1$ and $e=0$, then $h=1$ or $3$ and
$\sum_i\gamma_i=2$ or $-2$. For $p\ge7$ all entries in $[-2,3]$
must coincide, which is impossible for $n\ge3$. For $p=5$ we have
$n=3$ and the only mixed tuples have entries $-2,3$ with sum
$-1$ or $4$. This proves the last assertion.
\end{proof}

The ranks in the preceding three results can be expressed in terms of
the numbers $a_j$ of \eqref{arec}. Write $\mathcal M_k^{(e)}$
when the parity needs to be displayed. Put
\[
 s=r+1,\qquad \delta=[n\text{ odd}],\qquad \eta=[n=3],
 \qquad g_1=a_3=[z^3]\frac{(1+z)^n}{(1-z)^n}-2n-\eta .
\]
Then the three evaluations are
\begin{equation}\label{endpointranks}
 \begin{aligned}
 \rk_\F\mathcal M_0^{(e)}
   &=(n^2-1)a_r a_s+(-1)^e\delta-[e=0]\eta,\\
 2\rk_\F\mathcal M_1^{(0)}
   &=a_r\big((g_1-2n)a_s+a_{s+1}+n[s=p-1]\big)+(1+\eta)\delta,\\
 2\rk_\F\mathcal M_m^{(e)}
   &=g_1 a_r^2+(-1)^e\eta .
 \end{aligned}
\end{equation}
Indeed, set $\operatorname{sdim}D=\dim D_{\bar0}-\dim D_{\bar1}$
and $\delta_j=\operatorname{sdim}\bp_j$. Since multiplication
by $\sigma$ is odd and
$\sum_j z^j\operatorname{sdim}\Omega^j_0=(1-z)^n/(1-z)^n=1$,
\eqref{koszul} gives
\begin{align*}
 \delta_j&=[j=0]+\delta_{j-2}-(-1)^n[j=n]-n[j=p],\\
 \delta_j&=\delta-n[j=p]\qquad(n\le j\le p),
\end{align*}
where $\delta_j=0$ for $j<0$. By \eqref{homology} the map
$\Delta:A_3\to A_1$ is onto and its kernel modulo $C_3$
is spanned by $\xi_1\xi_2\xi_3$ when $n=3$, and zero otherwise.
Thus $(\dim\g_1,\operatorname{sdim}\g_1)=(g_1,-\eta)$.
The top coefficient space of $\bb_r$ maps injectively under
$\bar d$ by simplicity of $tP$ over $\mathfrak l$ and
Proposition~\ref{top3}. In coefficient degree one the only
possible middle classes for $\bb_s$ are the $\tau_i$ of
Lemma~\ref{powers}, all odd. Consequently
\[
 \begin{array}{c|cc}
 D&\dim D&\operatorname{sdim}D\\ \hline
 \mathfrak l&2n^2-1&-1\\
 E_0&a_s&(-1)^{e+1}\delta\\
 E_1&2na_s-a_{s+1}-n[s=p-1]&(-1)^{e+1}\delta\\
 E_{m-1}&a_r&(-1)^{e+n}\delta
 \end{array}
\]
since $(\bb_s)_1/(I_s)_1$ has factors
$\Pi\bp_{s+1}$ and $[s=p-1](\Pi\F)^{\oplus n}$.
Substitute these pairs into \eqref{cubicrelations} and
\[
 2\dim\Hom_{\bar0}(D,P)
     =a_r\dim D+\delta\operatorname{sdim}D
\]
and apply Proposition~\ref{zerojet} and
Lemmas~\ref{lastjet}--\ref{weightsurv} to obtain
\eqref{endpointranks}. For example, when $(n,p,r)=(3,5,3)$,
$(a_3,a_4,a_5)=(31,49,68)$ and
\[
 \begin{aligned}
  (\rk_\F\mathcal M_0^{(0)},\rk_\F\mathcal M_0^{(1)})
    &=(12152,12151),&
 \rk_\F\mathcal M_1^{(0)}&=20089,\\
  (\rk_\F\mathcal M_{15}^{(0)},\rk_\F\mathcal M_{15}^{(1)})
    &=(14896,14895).
 \end{aligned}
\]

For each remaining shift we recover $\lambda$ from the single
coordinate $[v_1^r]\lambda$. This gives a finite dimension formula
and a recursion on one weight space of $B(k)$ at a time. All the following choices can be made over $\F_p$,
since the bracket, the actions, the differential and the quotients
in \eqref{bar} are defined over this field.

Fix $1\le k<m$ and $\gamma\in\Gamma_{k,e}$. Put
\[
 W_{k,\gamma}=B(k)_{\bar0,\,r e_1-\gamma},\qquad
 b_{k,\gamma}=\dim W_{k,\gamma},\qquad
 \pi_\gamma:B(k)\longrightarrow W_{k,\gamma}
\]
for the indicated parity and integral weight projection. In
particular, writing $c(D,\mu)=\dim D_{\bar0,\mu}$, we have
\[
 b_{k,\gamma}=c(\g_1\otimes E_{k-1},r e_1-\gamma)
                      -c(E_k,r e_1-\gamma).
\]
Let $\chi=[v_1^r]$ on $P$. Choose homogeneous words $R_i$ in
the matrix units and odd generators of $\mathfrak l$ such that
$\chi_i=\chi R_i$ form a basis of $P^*$, starting with $R_1=1$.
Here $\chi R$ means $w\mapsto\chi(Rw)$. Such a list is obtained
by taking independent functionals in order of word length.
The common annihilator of all words is a proper submodule of
the simple module $P$, hence zero. If the span stops growing it
is stable under the generators, so lengths at most $\dim P-1$
suffice. Let $p_i$ be the dual basis and put
\[
 X_{ij}=\chi_i(Xp_j),\qquad
 d_{\nu z i}=\chi'_\nu\big(\Pi((\dif z)p_i)\big)
\]
for any homogeneous coordinate basis $\chi'_\nu$ of $(P')^*$.

We give three lists of vectors in $W_{k,\gamma}$, using
homogeneous basis inputs throughout. Write $D_k=\g_1\otimes E_{k-1}$, $N_k=1-s_k a_k$.
For $Y\in\g_1$ set $U(Y,w)=Y\otimes w$.
For $X\in\g_j$, $2\le j\le k$, and $t_j(X)=\sum Y\otimes Z$,
define recursively on $w\in E_{k-j}$
\begin{equation}\label{wordreduction}
 U(X,w)=\sum\big(Y\otimes Zw-(-1)^{|Y||Z|}U(Z,Yw)\big).
\end{equation}
Induction gives $a_k U(X,w)=Xw$. In the lists below $R_i$ acts diagonally
on the tensor product. In \eqref{rowtwo} take
$Y\in\g_1$, $Z\in\g_j$, $w\in E_{k-j-1}$ for $1\le j<k$.
For $b'=\sum Y\otimes w\in B(k+1)$ use
\[
 H_z(b')=\sum\left([a_z,Y]\cdot s_k(w)
                    +(-1)^{|a_z||Y|}Y\otimes a_z w\right).
\]
The three lists are
\begin{align}
 &\pi_\gamma\left(R_i Xb-\sum_j X_{ij}R_j b\right),
       && X\in\mathfrak l,\quad b\in B(k), \label{rowone}\\
 &\pi_\gamma R_i\big(Y\otimes Zw-(-1)^{|Y||Z|}U(Z,Yw)
                         -U([Y,Z],w)\big),
       && 1\le j<k, \label{rowtwo}\\
 &\pi_\gamma\sum_{z,i}d_{\nu z i}R_i H_z(b'),
       && b'\in B(k+1). \label{rowthree}
\end{align}
By the bracket identity the argument of $R_i$ in
\eqref{rowtwo} lies in $B(k)$. Also
$a_k H_z(b')=a_z\sum Yw=0$.

Write the vectors in \eqref{rowone}--\eqref{rowthree} as
$v_1',\ldots,v_N'$ in any basis of $W_{k,\gamma}$ and put
$b=b_{k,\gamma}$. For $v_i'=(v_{ij}')_{j=1}^b$ form the polynomial
\begin{equation}\label{productcount}
 \mathcal P_{k,\gamma}=
 \prod_{i=1}^{N}\left(1+y_i
             \left(\sum_{j=1}^b v_{ij}' x_j'\right)^{p-1}\right)
 \quad\text{in }\quad
 \frac{\F_p[y_1,\ldots,y_N,x_1',\ldots,x_b']}
      {((x_1')^p,\ldots,(x_b')^p)} .
\end{equation}
Use total degree in the $y_i$ and set
$c_{k,\gamma}=b_{k,\gamma}-\deg_y\mathcal P_{k,\gamma}$.
If $b=0$ this gives $c_{k,\gamma}=0$. The following scalar
recursion avoids expanding the product. Start with $d_i=v_i'$
and run through $j=1,\ldots,b$. At step $j$ put
\begin{equation}\label{scalarcount}
 \begin{aligned}
 \epsilon_j&=\prod_{i=1}^N(1-d_{ij}^{\,p-1}),\\
 u&=\sum_{i=1}^N
   \left(\prod_{\ell<i}(1-d_{\ell j}^{\,p-1})\right)d_{ij}^{\,p-2}d_i,
    & d_i&\longleftarrow d_i-d_{ij}u\quad(1\le i\le N).
 \end{aligned}
\end{equation}
Use the values before the update on the right. Then
$c_{k,\gamma}=\sum_{j=1}^b[\epsilon_j=1]$, as proved below.
Thus the unevaluated terms still require finite elimination, now
on a single integral weight space for each orbit of shifts.

\begin{theorem}\label{consecutivedim}
Suppose $n\le r\le p-2$ and $e=0,1$. Put
$m_a(\gamma)=\#\{i:\gamma_i=a\}$ and
$w(\gamma)=n!/\prod_{a\in\Z}m_a(\gamma)!$. With
\eqref{gammabounds} and \eqref{productcount}, one has
\begin{equation}\label{adjeval}
 \dim\Ext^1_{u(\g)}(L_r,\Pi^e L_{r+1})
   =[e=0](1+[n=3])+
     \sum_{k=1}^{m-1}\ \sum_{\gamma\in\Gamma_{k,e}}
                          w(\gamma)c_{k,\gamma}.
\end{equation}
More precisely, the two terms in the first summand have degrees
$1$ and $0$ on the dual sequence. For $1\le k<m$,
\[
 \rk_\F\mathcal M_k=\dim\mathcal A_k-
       \sum_{\gamma\in\Gamma_{k,e}}w(\gamma)c_{k,\gamma}.
\]
In particular the even group has dimension at least two when
$n=3$, and the even component of degree $-1$ always vanishes.
\end{theorem}
\begin{proof}
We first identify the parameters of a solution of shift $\gamma$.
An even $\mathfrak l$-map $\lambda:B(k)\to P$ of this shift
satisfies
\[
 \phi=\chi\lambda|_{W_{k,\gamma}},\qquad
 \chi_i\lambda(b)=\chi\lambda(R_i b)=\phi(\pi_\gamma R_i b).
\]
Conversely for any $\phi\in W_{k,\gamma}^*$ the formula
\[
 \lambda(b)=\sum_i p_i\,\phi(\pi_\gamma R_i b)
\]
has the prescribed parity and shift, with $\chi\lambda=\phi\pi_\gamma$.
The condition $\chi_i\lambda(Xb)=\chi_i X\lambda(b)$ is exactly
annihilation of \eqref{rowone} by $\phi$.

For such a map define
\[
 f_Y(w)=\lambda N_k U(Y,w)\quad(Y\in\mathfrak n),\qquad
 f_X(w)=\lambda N_k(X\cdot s_k(w))\quad(X\in\mathfrak l)
\]
in total input degree $k$, and set all other components to zero.
To check the mixed brackets first, note that for $a\in D_k$,
\[
 \lambda N_k(Xa)-X\lambda N_k(a)
 =\lambda N_k(X\cdot s_k(a_k a)).
\]
For two elements of $\mathfrak l$ the same identity, applied to
$Y\cdot s_k(w)$ and $X\cdot s_k(w)$, gives
\[
 f_{[X,Y]}(w)=Xf_Y(w)+f_X(Yw)
      -(-1)^{|X||Y|}\big(Yf_X(w)+f_Y(Xw)\big).
\]
For $Y\in\g_1$ and $Z\in\mathfrak n$, the bracket equation amounts to
annihilating \eqref{rowtwo}, since $N_k$ is the identity on $B(k)$.
For the block action $\rho$ on $P\oplus E$, Jacobi makes
\[
 \{X\in\mathfrak n:[\rho(X),\rho(Z)]=\rho([X,Z])
                       \text{ for every } Z\in\mathfrak n\}
\]
a subalgebra. It contains $\g_1$, so Lemma~\ref{positivevanish}
gives all brackets in $\mathfrak n$. For $X\in\mathfrak l$,
$Y\in\g_1$ and $Z\in\g_{j-1}$, induction on $j$ gives
\begin{align*}
 [\rho(X),\rho([Y,Z])]
 &=[\rho([X,Y]),\rho(Z)]
  +(-1)^{|X||Y|}[\rho(Y),\rho([X,Z])]\\
 &=\rho([X,[Y,Z]]) .
\end{align*}
This proves the remaining mixed brackets.
Conversely, normalization and
\eqref{wordreduction} recover these formulas from any solution.
Finally, summing \eqref{jetd} over $b'=\sum Y\otimes w$ gives
\[
 \chi'_\nu\left(\Pi\sum_z(\dif z)\lambda H_z(b')\right)
       =\phi\left(\pi_\gamma\sum_{z,i}d_{\nu z i}R_i H_z(b')\right).
\]
This proves that the three lists impose exactly the required
conditions on a single scalar functional.

Let $q$ be the dimension of the span of the listed vectors in
$W_{k,\gamma}$. The allowed functionals have dimension $b-q$.
For any subset $I$ the coefficient of $\prod_{i\in I}y_i$ in
\eqref{productcount} is the product of the corresponding linear
forms raised to the power $p-1$. A linear change of the $x_j'$
preserves the ideal $((x_j')^p)_j$ by Frobenius. For independent
forms it transforms the product into
$(x'_1\cdots x'_{|I|})^{p-1}\ne0$. For dependent forms it uses
at most $|I|-1$ variables, in which the highest possible degree
is $(|I|-1)(p-1)$. Thus $\deg_y\mathcal P_{k,\gamma}=q$.
In \eqref{scalarcount}, if column $j$ is zero then
$\epsilon_j=1$ and $u=0$. Otherwise $u=d_i/d_{ij}$ for the
first $i$ with $d_{ij}\ne0$. At that step
\[
 \Span\{d_i\}=\F u\oplus\Span\{d_i-d_{ij}u\},
 \qquad (d_i-d_{ij}u)_j=0 .
\]
The final span is zero. Hence $q=\sum_j[\epsilon_j=0]$, proving
the recursion over the integers. There are $w(\gamma)$ distinct
permutations of $\gamma$. Summing their contributions by
Lemma~\ref{weightsurv} and substituting Proposition~\ref{zerojet}
and Lemma~\ref{lastjet} into \eqref{adjrank} gives \eqref{adjeval}.
\end{proof}

\section*{Funding}
\addcontentsline{toc}{section}{Funding and declarations}
This work was supported in part by the National Natural Science
Foundation of China (Grant Nos.~12271085 and 11801121) and the
Natural Science Foundation of Heilongjiang Province
(Grant No.~PL2024A007).

\section*{Data availability}
No datasets were generated or analysed during this study.

\section*{Conflict of interest}
The authors declare no competing interests.

\section*{Declaration of generative AI and AI-assisted technologies in the manuscript preparation process}
The authors used ChatGPT (OpenAI) to revise the exposition, check
normalizations, examples and references. The authors
are responsible for the mathematical statements and proofs in
this article.

\end{document}